\documentclass[11pt,a4paper,reqno]{amsart}
\usepackage[a4paper,hmargin=0.80in,vmargin=0.75in]{geometry}
\usepackage[T1]{fontenc}
\usepackage{lmodern,esint,enumitem,needspace}
\usepackage{comment,placeins}
\usepackage[dvipsnames]{xcolor}
\usepackage{amsmath,amssymb,mathtools,amsthm,booktabs,array,multirow,microtype}
\microtypesetup{expansion=true}
\usepackage[colorlinks=true,linkcolor=blue,citecolor=blue,urlcolor=blue,backref=page,linktoc=all,bookmarksdepth=3,pdfborder={0 0 0}]{hyperref}
\newcommand{\doi}[1]{\url{https://doi.org/#1}}
\hypersetup{pdftitle={Sharp characterizations of weak-type estimates and pointwise convergence for multilinear rough singular integral operators},pdfauthor={Xi Cen}}
\DeclareRobustCommand{\Thmref}[1]{\mbox{\hyperref[#1]{Theorem~\ref*{#1}}}}
\DeclareRobustCommand{\Lemref}[1]{\mbox{\hyperref[#1]{Lemma~\ref*{#1}}}}
\DeclareRobustCommand{\LemPart}[2]{\mbox{\hyperref[#1]{Lemma~\ref*{#1}\textup{(#2)}}}}
\DeclareRobustCommand{\Propref}[1]{\mbox{\hyperref[#1]{Proposition~\ref*{#1}}}}
\DeclareRobustCommand{\Corref}[1]{\mbox{\hyperref[#1]{Corollary~\ref*{#1}}}}
\DeclareRobustCommand{\OnePart}[1]{\mbox{\hyperlink{onepart-#1}{Corollary~\ref*{cor:one}\textup{(#1)}}}}
\DeclareRobustCommand{\PropPart}[2]{\mbox{\hyperref[#1]{Proposition~\ref*{#1}\textup{(#2)}}}}
\DeclareRobustCommand{\ThmPart}[2]{\mbox{\hyperref[#1]{Theorem~\ref*{#1}\textup{(#2)}}}}
\DeclareRobustCommand{\Probref}[1]{\mbox{\hyperref[#1]{Open Problem~\ref*{#1}}}}
\DeclareRobustCommand{\Remref}[1]{\mbox{\hyperref[#1]{Remark~\ref*{#1}}}}
\DeclareRobustCommand{\Secref}[1]{\mbox{\hyperref[#1]{Section~\ref*{#1}}}}
\DeclareRobustCommand{\Subsecref}[1]{\mbox{\hyperref[#1]{Subsection~\ref*{#1}}}}
\DeclareRobustCommand{\Subsubsecref}[1]{\mbox{\hyperref[#1]{Section~\ref*{#1}}}}
\renewcommand{\eqref}[1]{\hyperref[#1]{\textup{(\ref*{#1})}}}
\renewcommand*{\backref}[1]{}

\renewcommand*{\backrefalt}[4]{\ifnum#1>0\nobreak\hspace{0.4em}{\footnotesize\color{blue}#2}\fi}
\numberwithin{equation}{section}
\newtheorem{theorem}{Theorem}[section]
\newtheorem{lemma}[theorem]{Lemma}
\newtheorem{proposition}[theorem]{Proposition}
\newtheorem{corollary}[theorem]{Corollary}
\theoremstyle{definition}
\newtheorem{problem}{Open Problem}
\theoremstyle{definition}
\newtheorem{remark}[theorem]{Remark}

\makeatletter
\DeclareRobustCommand{\Fullcite}[2][]{%
  \hyper@linkstart{cite}{cite.#2}%
  \begingroup
    \def\hyper@@link[##1]##2##3##4{##4}%
    \if\relax\detokenize{#1}\relax\cite{#2}\else\cite[#1]{#2}\fi
  \endgroup
  \hyper@linkend}

\makeatother
\newcommand{\R}{\mathbb R}
\newcommand{\Z}{\mathbb Z}
\newcommand{\Sph}{\mathbb S}
\newcommand{\dd}{\,\mathrm d}
\newcommand{\one}{\mathbf 1}
\newcommand{\norm}[1]{\lVert #1\rVert}

\newcommand{\supp}{\operatorname{supp}}
\newcommand{\dist}{\operatorname{dist}}

\makeatletter
\g@addto@macro\normalsize{%
  \setlength{\abovedisplayskip}{3.5pt plus 1pt minus 1pt}%
  \setlength{\belowdisplayskip}{3.5pt plus 1pt minus 1pt}%
  \setlength{\abovedisplayshortskip}{2pt plus 1pt}%
  \setlength{\belowdisplayshortskip}{2.5pt plus 1pt minus 1pt}%
  \setlength{\jot}{2.5pt}%
}
\makeatother
\allowdisplaybreaks[3]
\title[Weak-type estimates and pointwise convergence]{Sharp characterizations of weak-type estimates and pointwise convergence for multilinear rough singular integral operators}
\author[X. Cen]{Xi Cen}
\address{Xi Cen, School of Science, China University of Mining and Technology-Beijing, Beijing 100083, \mbox{People's Republic of China}}
\email{xicenmath@gmail.com}
\date{}
\makeatletter
\renewcommand\l@section{\@tocline{1}{.25em}{0pt}{}{\bfseries}}
\renewcommand\l@subsection{\@tocline{2}{0pt}{1.5pc}{5pc}{}}
\renewcommand\l@subsubsection{\@tocline{3}{0pt}{3pc}{5.5pc}{}}
\renewcommand\subsection{\@startsection{subsection}{2}{\z@}%
  {.85\baselineskip plus .2\baselineskip minus .1\baselineskip}%
  {.22\baselineskip}%
  {\normalfont\bfseries}}
\renewcommand\subsubsection{\@startsection{subsubsection}{3}{\z@}%
  {.6\baselineskip plus .2\baselineskip minus .1\baselineskip}%
  {.14\baselineskip}%
  {\normalfont\bfseries}}
\makeatother
\newcommand{\TT}{T_\Omega^{**}}
\newcounter{keyquestion}

\theoremstyle{plain}
\newtheorem{externaltheorem}{Theorem}

\newcommand{\PaperContents}{%
\begingroup
\renewcommand{\Propref}[1]{Proposition~\ref*{##1}}
\renewcommand{\Thmref}[1]{Theorem~\ref*{##1}}
 \renewcommand{\Corref}[1]{Corollary~\ref*{##1}}
\renewcommand{\Lemref}[1]{Lemma~\ref*{##1}}
\renewcommand{\Remref}[1]{Remark~\ref*{##1}}
\renewcommand{\eqref}[1]{\textup{(\ref*{##1})}}
\tableofcontents
\endgroup}
\begin{document}
\begin{abstract}
We answer the higher-dimensional case of Honz\'ik's question~\Fullcite[arXiv, 2026]{Hon} for $p_1=1<p_2$, extending the author's one-dimensional result~\Fullcite[arXiv, 2026]{CenA}. Let $m,d\ge2$, $1\le p_1\le\cdots\le p_m\le\infty$, and $1/p=\sum_{i=1}^m1/p_i>0$. We characterize the pairs $(q,A)\in[1,\infty]\times\R$ for which
\[
 T_\Omega,\ T_\Omega^*,\ T_\Omega^{**}\colon
 \prod_{i=1}^m L^{p_i}(\R^d)\longrightarrow L^{p,\infty}(\R^d)
\]
are bounded for every integrable mean-zero $\Omega\in L^q(\log L)^A(\Sph^{md-1})$. Such pairs exist exactly when $p_2>1$. For $p_1=1<p_2$ the critical class is $L^{p_2'}$ if $p_2<\infty$ and $L\log L$ otherwise. For bilinear operators with $L^q$ kernels, $1<q<\infty$, we prove weak type on $1/p+1/q=2$ for $p_1,p_2>1$, answering the higher-dimensional case of the question of Dosidis and Slav\'ikov\'a~\Fullcite[Math. Ann., 2024]{DS}. For $(p_1,p_2)=(1,s)$ or $(s,1)$, we establish the sharp condition $s\ge q'$ and the optimal order $s'+q'$ of the weak-type constant in the question of Bhojak and Shrivastava~\Fullcite[arXiv, 2026]{BS}. We obtain sharp Orlicz bounds and answer a multilinear analogue of Seeger's principal value question~\Fullcite[Rev. Mat. Iberoam., 2014]{SeegerPV} on $L^1\times(L^\infty)^{m-1}$. For each class, a.e.\ convergence with independent radii is equivalent to the weak-type bound for $\TT$. For each kernel class, we construct a single kernel, independent of the spatial exponents, for which pointwise boundedness of dyadic truncations on a set of positive measure for every tuple of functions forces the same admissible range.
\end{abstract}
\maketitle
\PaperContents
\medskip

\section{Introduction}\label{sec:intro}
\subsection{Background and motivations}\label{sub:background}
How much angular integrability of a rough kernel is needed for a weak-type estimate when one of the functions belongs to $L^1(\R^d)$? Honz\'ik~\Fullcite[Theorem~1.1]{Hon} showed that the weak-type estimate can fail even for bounded kernels when $p_1=p_2=1$. He asked whether boundedness of $\Omega$ suffices when exactly one exponent equals $1$~\Fullcite[Section~5]{Hon}. We ask how the answer depends on the other exponents.

Let $m,d\in\mathbb N\coloneqq\{1,2,\ldots\}$ with $m\ge2$. For $\vec y\coloneqq(y_1,\ldots,y_m)\in(\R^d)^m$, let $|\vec y|\coloneqq(\sum_{i=1}^m|y_i|^2)^{1/2}$. Given a possibly complex-valued $\Omega\in L^1(\Sph^{md-1})$, define the homogeneous kernel of degree $-md$ by
\begin{equation}\label{eq:homogeneous}
 K_\Omega(\vec y)\coloneqq\frac{\Omega(\vec y/|\vec y|)}{|\vec y|^{md}},\qquad \vec y\in\R^{md}\setminus\{0\}.
\end{equation}
Let $\mathrm d\sigma$ denote standard surface measure on $\Sph^{md-1}$ and let $\mathrm d\nu\coloneqq\mathrm d\sigma/|\Sph^{md-1}|$ be the normalized surface measure. Write $\norm{\Omega}_q\coloneqq\norm{\Omega}_{L^q(\Sph^{md-1},\dd\nu)}$. Unless otherwise stated, we assume
\begin{equation}\label{eq:kernel}
 \int_{\Sph^{md-1}}\Omega(\theta)\dd\nu(\theta)=0.
\end{equation}

For $\vec f\coloneqq(f_1,\ldots,f_m)\in\mathcal S(\R^d)^m$ and $x\in\R^d$, define the radial truncation $T_{\Omega,\epsilon}$ and its maximal operator $T_\Omega^*$ by
\begin{align*}
 T_{\Omega,\epsilon}(\vec f)(x)&\coloneqq\int_{\{\vec y\in\R^{md}:\,|\vec y|>\epsilon\}}K_\Omega(\vec y)\prod_{i=1}^m f_i(x-y_i)\dd\vec y,\qquad \epsilon>0,\\
 T_\Omega^{*}(\vec f)(x)&\coloneqq\sup_{\epsilon>0}|T_{\Omega,\epsilon}(\vec f)(x)|.
\end{align*}
Here $\dd\vec y\coloneqq\dd y_1\cdots\dd y_m$. The integral converges absolutely for each $\epsilon>0$. Following Park~\Fullcite[Section~1]{P}, we define the multilinear rough singular integral operator $T_\Omega$ by the principal value $T_\Omega(\vec f)(x)\coloneqq\lim_{\epsilon\downarrow0}T_{\Omega,\epsilon}(\vec f)(x)$. For $0<\epsilon<R<\infty$ define the doubly truncated multilinear rough singular integral operator $T_{\Omega,\epsilon,R}$ and the maximal doubly truncated operator $\TT$ as follows. The two radii in the principal-value limit vary independently.
\begin{align}
 T_{\Omega,\epsilon,R}(\vec f)(x)&\coloneqq\int_{\{\vec y\in\R^{md}:\,\epsilon<|\vec y|<R\}}K_\Omega(\vec y)\prod_{i=1}^m f_i(x-y_i)\dd\vec y,\label{eq:ann}\\
 T_\Omega(\vec f)(x)&=\lim_{\substack{\epsilon\downarrow0\\R\uparrow\infty}}T_{\Omega,\epsilon,R}(\vec f)(x),\label{eq:pv}\\
 T_\Omega^{**}(\vec f)(x)&\coloneqq\sup_{0<\epsilon<R<\infty}|T_{\Omega,\epsilon,R}(\vec f)(x)|.\label{eq:max}
\end{align}
\begin{proof}[Proof of \eqref{eq:pv} for Schwartz functions]
Fix $x\in\R^d$. The product in \eqref{eq:ann} decays rapidly at infinity. For $|\vec y|<1$, the mean value theorem gives
\[
 \left|\prod_{i=1}^m f_i(x-y_i)-\prod_{i=1}^m f_i(x)\right|\lesssim_{\vec f}|\vec y|.
\]
By \eqref{eq:kernel} we may subtract $\prod_{i=1}^m f_i(x)$ on $\epsilon<|\vec y|<1$. The difference is integrable against $|K_\Omega|$ near zero since $\int_{\{\vec y\in\R^{md}:\,|\vec y|<1\}}|\vec y|\,|K_\Omega(\vec y)|\dd\vec y=|\Sph^{md-1}|\norm{\Omega}_1$.
\end{proof}

Letting $R\uparrow\infty$ in \eqref{eq:ann} recovers $T_{\Omega,\epsilon}$. Conversely, $T_{\Omega,\epsilon,R}=T_{\Omega,\epsilon}-T_{\Omega,R}$. Hence
\begin{equation}\label{eq:order}
 |T_\Omega(\vec f)|\le T_\Omega^*(\vec f)\le\TT(\vec f)\le2T_\Omega^*(\vec f).
\end{equation}
By \eqref{eq:order} it suffices to prove the upper bound for $\TT$ and to show failure for $T_\Omega$ outside the same range.

Permuting the functions $f_i$ and the corresponding blocks of $\Omega$ together preserves the estimates. We therefore order $\vec p\coloneqq(p_1,\ldots,p_m)$ and assume
\begin{equation}\label{eq:exps}
 1\le p_1\le p_2\le\cdots\le p_m\le\infty
 \qquad\text{and}\qquad
 \frac1p=\sum_{i=1}^m\frac1{p_i}>0 .
\end{equation}
We use $1/\infty=0$ and $1/u'\coloneqq1-1/u$ for $1\le u\le\infty$.

Suppose $p_1=1<p_2$. The boundary relation $1+1/p_2+1/q=2$ suggests $q=p_2'$ when $p_2<\infty$. As $p_2\uparrow\infty$, this power tends to $1$. Does $L^1(\Sph^{md-1})$ then suffice, or is the logarithm in $L\log L$ necessary? To decide this we vary both the power and the logarithmic exponent.

\Needspace{4\baselineskip}
\smallskip
\pdfbookmark[3]{Key Question 1}{weakquestion}
\noindent\refstepcounter{keyquestion}\label{q:main}\hypertarget{key-weak}{\textbf{Key Question~\thekeyquestion:}} Let $m,d\ge2$ and let $\vec p$ satisfy \eqref{eq:exps}. For each $L_\Omega\in\{T_\Omega,T_\Omega^*,\TT\}$, which pairs $(q,A)\in[1,\infty]\times\R$ guarantee the weak-type estimate
\[
 \norm{L_\Omega}_{\prod_{i=1}^m L^{p_i}(\R^d)\to L^{p,\infty}(\R^d)}<\infty
\]
for every $\Omega\in L^1(\Sph^{md-1},\dd\nu)\cap L^q(\log L)^A(\Sph^{md-1},\dd\nu)$ satisfying \eqref{eq:kernel}?

\smallskip
\pdfbookmark[3]{Key Question 2 (Pointwise convergence)}{convergencequestion}
\noindent\refstepcounter{keyquestion}\label{q:conv}\hypertarget{key-conv}{\textbf{Key Question~\thekeyquestion:}} Do the same pairs ensure that \eqref{eq:pv} holds a.e.\ for every such $\Omega$ and all $f_i\in L^{p_i}(\R^d)$? Conversely, does a.e.\ convergence for the entire class imply a weak-type estimate for $\TT$ controlled by $\norm{\Omega}_{L^q(\log L)^A}$?

For $1\le q<\infty$ and $A\in\R$, the Zygmund class $L^q(\log L)^A(\Sph^{md-1},\dd\nu)$ consists of measurable functions $h$ satisfying
\[
 \rho_{q,A}(h)\coloneqq\int_{\Sph^{md-1}} |h(\theta)|^q[\log(e+|h(\theta)|)]^A\dd\nu(\theta)<\infty .
\]
We set $L^\infty(\log L)^A=L^\infty$. We seek the least admissible $q$ and, at that power, the least $A$.

For $d\ge2$, the critical class depends on the full exponent vector $\vec p$. At $p=3/5$, \OnePart{i} gives $q=2$ for $(1,2,6)$ and $q=3/2$ for $(1,3,3)$. At $p=2/5$, bounded kernels can fail for $(1,1,2)$ by \Thmref{hon:failure}, whereas $L^4(\Sph^{3d-1})$ suffices for $(1,4/3,4/3)$.

\smallskip
\noindent\textbf{Why one logarithm occurs.}
For $m=1$ and $d\ge2$, Calder\'on and Zygmund~\Fullcite{CZ} (1956) proved strong $L^p$ bounds for $1<p<\infty$ under $L\log L$. Christ and Rubio de Francia~\Fullcite{CRF} (1988, $d=2$) and Seeger~\Fullcite{S} (1996, $d\ge2$) established the principal-value endpoint
\[
 \norm{T_\Omega}_{L^1(\R^d)\to L^{1,\infty}(\R^d)}\lesssim_d\norm{\Omega}_{L\log L(\Sph^{d-1})}.
\]
Tao~\Fullcite{Tao} (1999) extended this bound to homogeneous groups, with cancellation and $L\log L$ integrability on the unit annulus.
In 2025 Lai~\Fullcite[Theorem~1.1]{Lai} proved the Euclidean weak $(1,1)$ bound for $T_\Omega^*$. The Fourier transform explains the logarithm. For smooth even mean-zero $\Omega$ and $|\xi|=1$,
\[
 \widehat{\operatorname{p.v.}K_\Omega}(\xi)
 =\int_{\Sph^{d-1}}\Omega(\theta)\log\frac1{|\theta\cdot\xi|}\dd\sigma(\theta).
\]
For $m\ge2$ we modulate only $f_1$ in \eqref{eq:moment}. The resulting logarithmic singularity along $(\theta_1)_1=0$ forces $A\ge1$ when $q=1$ and $p\ge1$.

\smallskip
\noindent\textbf{The open strong-type region.}
Coifman and Meyer~\Fullcite{CM} (1975) studied bilinear kernels of bounded variation on the circle. For odd $\Omega$ on $\Sph^1$, rotations and slope-uniform bilinear Hilbert transform bounds~\Fullcite{GL}\Fullcite{MTT} give strong estimates for $2<p_1,p_2<\infty$, $1<p<2$. Diestel, Grafakos, Honz\'ik, Si, and Terwilleger~\Fullcite{DGHST} also allow mean-zero $L^1$ kernels with even part in $H^1(\Sph^1)$ in this range.

Grafakos, He, and Honz\'ik~\Fullcite{GHH} (2018) proved $L^2\times L^2\to L^1$ for $L^2$ kernels. Grafakos, He, and Slav\'ikov\'a~\Fullcite[Theorem~6.1]{GHSl} (2020) allowed $q>4/3$. He and Park~\Fullcite{HP} (2023) treated $1<p_1,p_2\le\infty$, $1/2<p<\infty$ and $q>\max\{4/3,p/(2p-1)\}$. Grafakos, He, Honz\'ik, and Park~\Fullcite[Theorem~1.2]{GHPInitial} (2023) obtained $(L^2)^m\to L^{2/m}$ for $q>2m/(m+1)$.

For $1<p_i<\infty$ the strong estimates depend on the sums of reciprocals over subsets of indices. In 2024 Grafakos, He, Honz\'ik, and Park~\Fullcite{GHHP} treated $q\ge2$, and Dosidis and Slav\'ikov\'a~\Fullcite[Theorem~2 and Proposition~3]{DS} treated $1<q<\infty$. For $\Omega\in L^q(\Sph^{md-1})$ the open region is given by
\begin{equation}\label{eq:open}
 \sum_{i\in I}\frac1{p_i}+\frac{|I|-1}{q}<|I|
 \qquad(\varnothing\ne I\subseteq\{1,\ldots,m\}).
\end{equation}
Already for $m=2$, equality in \eqref{eq:open} takes two forms up to permutation. The singleton $I=\{1\}$ gives $p_1=1$, and the pair $I=\{1,2\}$ gives $1/p+1/q=2$. In 2024 Dosidis and Slav\'ikov\'a~\Fullcite[Remark after Theorem~1]{DS} asked whether the weak-type estimate holds on the latter line for $p_1,p_2>1$ (\Probref{prob:boundary}).

\smallskip
\noindent\textbf{From $p_1=1<p_2$ to the bilinear boundary.}
In 2002 Grafakos and Torres~\Fullcite{GT} proved the endpoint bound $(L^1(\R^d))^m\to L^{1/m,\infty}(\R^d)$ for regular kernels. In 2014 Lu and Zhang~\Fullcite[Theorem~1.1]{LZ} obtained the same endpoint under a Dini condition on the kernel and a weak-type bound at one tuple of exponents.

In 2019 Grafakos, He, and Slav\'ikov\'a~\Fullcite{GHSFail} showed that for $m=2$ and $d=1$ the endpoint can fail for any prescribed finite $q\ge1$ with $\Omega\in L^q(\Sph^1)$. In October 2026 Honz\'ik~\Fullcite{Hon} gave a counterexample with bounded $\Omega$ for every $m\ge2$ and $d\ge1$ whenever $p_1=p_2=1$. This leaves precisely the case $p_1=1<p_2$ in \Probref{prob:single}.

In December 2026 the author~\Fullcite[Theorem~1.8]{CenA} treated this case on $\R$ for $\Omega\in L^\infty(\Sph^{m-1})$, allowing $L\log L(\Sph^{m-1})$ when $p=1$. For $p_2<\infty$, the boundary relation $1+1/p_2+1/q=2$ for $I=\{1,2\}$ gives $q=p_2'$. We extend the result from $\R$ to $\R^d$ and prove that this power suffices for $d\ge2$.

\Needspace{4\baselineskip}
The two questions meet at the bilinear endpoint: the one-$L^1$ bounds at $(1,q')$ and $(q',1)$ interpolate to
\[
 \left(\frac1{p_1},\frac1{p_2}\right)=(1-t)\left(1,\frac1{q'}\right)+t\left(\frac1{q'},1\right),\qquad 0<t<1,
\]
which exhausts the interior of $1/p+1/q=2$. At $q=2$, strong type can fail at $(4/3,4/3)$~\Fullcite[Proposition~3]{DS}, but we obtain $\TT\colon L^{4/3}\times L^{4/3}\to L^{2/3,\infty}$ for $d\ge2$.

For $m>2$ and $p<1$, the non-strict version of \eqref{eq:open} gives the convex decomposition \eqref{eq:convex} into one-$L^1$ vertices with the remaining reciprocal exponents at most $1/q'$. For example,
\[
 (1/2,1/2,1/2)=\tfrac13\big((1,1/4,1/4)+(1/4,1,1/4)+(1/4,1/4,1)\big).
\]
Thus at $(2,2,2)$ we reach $q=4/3$, compared with $q>3/2$ in~\Fullcite{GHPInitial} and $q>4/3$ for the maximal estimate in~\Fullcite[Theorem~1]{P}. At the same $p=2/3$, $(3/2,3/2,6)$ requires $q\ge3/2$ by the pair $I=\{1,2\}$.

\smallskip
\noindent\textbf{The limiting case $q=1$.}
For $p\ge1$ and $p_i>1$, the open region allows every $q>1$. At $q=1$, Haar~\Fullcite[Theorem~2]{Haar} (2025) obtained the sufficient logarithmic power $2-1/m$ for $p_i=m$. Dosidis, Park, and Slav\'ikov\'a~\Fullcite[Theorem~3]{DPS} (2026) proved bilinear strong type for
\[
 A\ge1+\max\{1/p_1,1/p_2,1/p'\},\qquad 1<p_1,p_2\le\infty,\quad 1\le p<\infty.
\]
Bhojak and Shrivastava~\Fullcite[Theorem~2.3]{BS} gave another proof for finite $p_i$. Dan and Xue~\Fullcite[Theorems~1.3 and~1.4]{DX} (2026) reached the sharp power $A=1$ for the bilinear principal value on the line when $1<p_1,p_2,p<\infty$. The author~\Fullcite[Theorem~1.1 and Corollary~1.4]{CenA} (2026) obtained the same threshold for arbitrary $m,d$, $p_i>1$, $1\le p<\infty$, including both maximal truncations. Here we include the single $L^1$ endpoint. For $p<1$, all logarithmic powers at $q=1$ can fail~\Fullcite[Corollary~1.2]{CenA}, and \Thmref{th:main} identifies the critical power $r>1$ with $A_*=0$ when $p_2>1$.

\smallskip
\noindent\textbf{Maximal truncations and almost everywhere convergence.}
Buri\'ankov\'a and Honz\'ik~\Fullcite{BH} studied $\min\{|y_1|,|y_2|\}>\epsilon$ for bounded $\Omega$ in 2019. This cutoff excludes small values of either block, while \eqref{eq:ann} restricts the joint radius. Wang, Xue, and Duan~\Fullcite{WXD} obtained sparse and weighted bounds in 2022. For radial truncations along $R=\epsilon^{-1}$, Grafakos, He, Honz\'ik, and Park~\Fullcite{GHHPConv} proved a.e.\ convergence for $p_i=2$, $q>2m/(m+1)$ in 2024. In 2025 Park~\Fullcite[Theorems~1 and~2]{P} proved maximal bounds and convergence along this path in \eqref{eq:open} for $1<q<\infty$ and $1<p_i<\infty$. His convergence theorem includes $q=\infty$, where the maximal bound follows by taking $q$ sufficiently large and finite.

Independent radii give a stronger convergence assertion than $R=\epsilon^{-1}$. In the converse of \hyperlink{key-conv}{Key Question~\ref*{q:conv}}, \Corref{cor:pvmax} recovers the bound over all $0<\epsilon<R$ from pointwise boundedness on a set of positive measure for a single kernel. \hyperref[tab:scope]{Table~\ref*{tab:scope}} compares the results.
\begin{table}[!tp]
\centering
\caption{Weak endpoints and pointwise convergence, from $m=1$ to $m\ge2$.}\label{tab:scope}
\footnotesize
\renewcommand{\arraystretch}{1.035}
\setlength{\tabcolsep}{3pt}
\begin{tabular*}{\linewidth}{@{\extracolsep{\fill}}>{\raggedright\arraybackslash}p{.234\linewidth}>{\raggedright\arraybackslash}p{.214\linewidth}>{\raggedright\arraybackslash}p{.252\linewidth}>{\raggedright\arraybackslash}p{.253\linewidth}@{}}
\toprule
Work & Kernel hypothesis & Dimension and exponents & Conclusion\\
\midrule
\multicolumn{4}{@{}l}{\textit{The linear case $m=1$. From strong type to weak type $(1,1)$}}\\[2pt]
Calder\'on--Zygmund \Fullcite{CZ} (1956)
 & $L\log L(\Sph^{d-1})$ & $d\ge2$ and $1<p<\infty$ & Strong type for $T_\Omega$ and $T_\Omega^*$\\[1pt]
Fefferman \Fullcite[Theorem~$2'$]{Fef} (1970)
 & Compact support, Fourier decay and integral smoothness & $d\ge1$ and $p=1$ & Weak $(1,1)$ for $f\mapsto K*f$\\[1pt]
Christ--Rubio de Francia \Fullcite{CRF} (1988)
 & $L\log L(\Sph^1)$ & $d=2$ and $p=1$ & Weak $(1,1)$ for $T_\Omega$\\[1pt]
Seeger \Fullcite{S} (1996)
 & $L\log L(\Sph^{d-1})$ & $d\ge2$ and $p=1$ & Weak $(1,1)$ for $T_\Omega$\\[1pt]
Tao \Fullcite{Tao} (1999)
 & Mean zero and $L\log L$ on the unit annulus & Homogeneous groups, $p=1$ & Weak $(1,1)$ for principal values\\[1pt]
Lai \Fullcite{Lai} (2025)
 & $L\log L(\Sph^{d-1})$ & $d\ge2$ and $p=1$ & Weak $(1,1)$ for $T_\Omega^*$\\
\midrule
\multicolumn{4}{@{}l}{\textit{Strong estimates and pointwise convergence for $m\ge2$ and $1<p_i<\infty$}}\\[2pt]
Grafakos--He--Honz\'ik \Fullcite{GHH} (2018)
 & $L^2(\Sph^{2d-1})$ & $m=2$ and $p_1=p_2=2$ & $T_\Omega$ into $L^1(\R^d)$\\[1pt]
Grafakos--He--Slav\'ikov\'a \Fullcite{GHSl} (2020)
 & $L^q(\Sph^{2d-1})$, $q>4/3$ & $m=2$ and $p_1=p_2=2$ & $T_\Omega$ into $L^1(\R^d)$\\[1pt]
Grafakos--He--Honz\'ik--Park \Fullcite{GHPInitial} (2023)
 & $L^q(\Sph^{md-1})$,\newline $q>2m/(m+1)$ & $p_1=\cdots=p_m=2$ & $T_\Omega$ into $L^{2/m}(\R^d)$\\[1pt]
Grafakos--He--Honz\'ik--Park \Fullcite{GHHP} (2024)
 & $L^q(\Sph^{md-1})$, $2\le q<\infty$ & Open range \eqref{eq:open} & Strong type for $T_\Omega$\\[1pt]
Dosidis--Slav\'ikov\'a \Fullcite{DS} (2024)
 & $L^q(\Sph^{md-1})$, $1<q<\infty$ & \eqref{eq:open} and its boundary & $T_\Omega$ strong in \eqref{eq:open}, possible failure at equality\\[1pt]
Grafakos--He--Honz\'ik--Park \Fullcite{GHHPConv} (2024)
 & $L^q(\Sph^{md-1})$,\newline $q>2m/(m+1)$ & $p_1=\cdots=p_m=2$ & A.e.\ convergence along $R=\epsilon^{-1}$\\[1pt]
Park \Fullcite{P} (2025)
 & $L^q(\Sph^{md-1})$, $1<q\le\infty$ & Open range \eqref{eq:open} & Strong type for $T_\Omega^*$ and a.e.\ convergence along $R=\epsilon^{-1}$\\
\midrule
\multicolumn{4}{@{}l}{\textit{Weak-type estimates for $m\ge2$ when at least one of the functions $f_1,\ldots,f_m$ is measured in $L^1(\R^d)$}}\\[2pt]
Grafakos--Torres \Fullcite{GT} (2002)
 & Calder\'on--Zygmund hypotheses & $p_1=\cdots=p_m=1$ & Weak type into $L^{1/m,\infty}(\R^d)$\\[1pt]
Lu--Zhang \Fullcite{LZ} (2014)
 & Dini kernel and an initial weak bound & $p_1=\cdots=p_m=1$ & Weak type into $L^{1/m,\infty}(\R^d)$\\[1pt]
Grafakos--He--Slav\'ikov\'a \Fullcite{GHSFail} (2019)
 & $L^q(\Sph^1)$, $1\le q<\infty$ & $d=1$, $m=2$, and $p_1=p_2=1$ & Weak type can fail\\[1pt]
Honz\'ik \Fullcite{Hon} (2026)
 & $L^\infty(\Sph^{md-1})$ & $d\ge1$ and $p_1=p_2=1$ & Weak type can fail\\[1pt]
Cen \Fullcite{CenA} (2026)
 & $L^\infty(\Sph^{m-1})$\newline $L\log L(\Sph^{m-1})$
 & $d=1$ and $1=p_1<p_2<\infty$\newline $d=1$ and $1=p_1<p_2=\infty$
 & Weak type for all three operators\\
\midrule
\multicolumn{4}{@{}l}{\textit{Results of this paper for $m,d\ge2$}}\\[2pt]
\Thmref{th:main}
 & $L^q(\log L)^A(\Sph^{md-1})$
 & $p_2>1$ and $p<\infty$ & Exact range of $(q,A)$ for weak type in \eqref{eq:iff}\\[1pt]
\Corref{cor:one}
 & $L^{p_2'}(\Sph^{md-1})$\newline $L\log L(\Sph^{md-1})$
 & $1=p_1<p_2<\infty$\newline $1=p_1<p_2=\infty$
 & Sharp weak type for all three operators\\[1pt]
\Thmref{th:conv}
 & $L^q(\log L)^A(\Sph^{md-1})$
 & $p_2>1$ and $(q,A)$ as in \eqref{eq:iff} & A.e.\ convergence with independent radii\\
\bottomrule
\end{tabular*}
\par\smallskip
\begin{minipage}{\linewidth}\footnotesize
For Euclidean homogeneous kernels assume $\Omega\in L^1(\Sph^{md-1})$ and \eqref{eq:kernel}. We use \eqref{eq:exps} for $m\ge2$. The three operators are $T_\Omega$, $T_\Omega^*$, and $\TT$. See \eqref{eq:r} for $(r,A_*)$ in \eqref{eq:iff}. At $q=\infty$ we use $L^\infty(\Sph^{md-1})$.
\end{minipage}
\end{table}

\smallskip
\noindent\textbf{Cancellation in higher dimensions.}
For $p<1$ the key is $p_1=1<p_2$. The proof on the line~\Fullcite[Section~4]{CenA} uses logarithmic coordinates. In higher dimensions, subtracting the kernel at a cube center would require angular regularity. Instead, motivated by Fefferman's use of kernel differences and Fourier decay~\Fullcite[Theorem~$2'$]{Fef}, we use the common dilation $\vec y=2^k\rho\vec v$ in \eqref{eq:rho}, with $1/2\le\rho\le2$. Homogeneity fixes $K_\Omega(\vec v)$ and leaves the translated product averaged in $\rho$. At $2^k=2^l\ell(Q)$, cancellation at low frequencies and the dilation average at high frequencies yield the gain $2^{-l/8}$ in \eqref{eq:dilation}.

\subsection{The questions and main results}\label{sub:main}
\pdfbookmark[3]{Inclusions of Zygmund classes (1.8a)}{zygmundscale}
For the two key questions, first compare the Zygmund classes. Let $1<q<\infty$, $\alpha>0$, and $\beta>1$. Then
\begin{align*}
 L^\infty(\Sph^{md-1})&\subsetneq L^q(\log L)^\alpha(\Sph^{md-1})
 \subsetneq L^q(\Sph^{md-1})\subsetneq L^q(\log L)^{-\alpha}(\Sph^{md-1})\\
 &\subsetneq L(\log L)^\beta(\Sph^{md-1})\subsetneq L\log L(\Sph^{md-1})\subsetneq L^1(\Sph^{md-1}).
 \tag{\theequation a}\label{eq:scale}
\end{align*}
For every $A\in\R$ and $0<\eta<q-1$ we also have
\[
 L^{q+\eta}(\Sph^{md-1})\subsetneq L^q(\log L)^A(\Sph^{md-1})\subsetneq L^{q-\eta}(\Sph^{md-1}).
\]
The inclusions are strict even under \eqref{eq:kernel} (see \Subsecref{sub:notation}). Thus the power $q$ must be determined before the critical logarithmic exponent.

\subsubsection{The weak-type criterion and two endpoint questions}
\begin{externaltheorem}[{Honz\'ik~\Fullcite[Theorem~1.1, p.~2 of v2]{Hon}}]\label{hon:failure}
Let $m\ge2$, $d\ge1$, $p_1=p_2=1$, $1\le p_i\le\infty$ for $3\le i\le m$, and $1/p=\sum_{i=1}^m1/p_i$. Then there exists an $\Omega\in L^\infty(\Sph^{md-1})$ satisfying \eqref{eq:kernel} such that
\[
 \norm{T_\Omega}_{\prod_{i=1}^m L^{p_i}(\R^d)\to L^{p,\infty}(\R^d)}=\infty .
\]
\end{externaltheorem}
If $p_1=p_2=1$, Honz\'ik's counterexample and \eqref{eq:order} rule out every class in \eqref{eq:scale} for all three operators. What happens if $p_1=1<p_2$?
\pdfbookmark[3]{Open Problem 1 (Honzik)}{singlequestion}
\begin{problem}[{Honz\'ik~\Fullcite[Section~5, p.~9 of v2]{Hon}}]\label{prob:single}
Let $m\ge2$, $d\ge1$, and let $\Omega\in L^\infty(\Sph^{md-1})$ satisfy \eqref{eq:kernel}. Suppose that
\[
 p_1=1,\qquad 1<p_i\le\infty\quad(2\le i\le m),\qquad\text{and}\qquad
 \frac1p=1+\sum_{i=2}^m\frac1{p_i}.
\]
Does the multilinear rough singular integral operator $T_\Omega$ satisfy
\[
 \norm{T_\Omega}_{L^1(\R^d)\times\prod_{i=2}^m L^{p_i}(\R^d)\to L^{p,\infty}(\R^d)}<\infty\,?
\]
\end{problem}
In \Probref{prob:single}, equality occurs in \eqref{eq:open} for the singleton $I=\{1\}$. A different obstruction arises on the joint boundary, where the inequality for $I=\{1,2\}$ becomes an equality even though both spatial exponents exceed one.
\pdfbookmark[3]{Open Problem 2 (Dosidis and Slavikova)}{boundaryquestion}
\begin{problem}[{Dosidis and Slav\'ikov\'a~\Fullcite[Remark after Theorem~1, p.~2 of arXiv v2]{DS}}]\label{prob:boundary}
Let $m=2$, $d\ge1$, $1<p_1,p_2,q<\infty$, and $1/p=1/p_1+1/p_2=2-1/q$. If $\Omega\in L^q(\Sph^{2d-1})$ satisfies \eqref{eq:kernel}, do we have
\begin{equation}\label{eq:bilinear}
 \norm{T_\Omega}_{L^{p_1}(\R^d)\times L^{p_2}(\R^d)\to L^{p,\infty}(\R^d)}
 \lesssim_{d,p_1,p_2,q}\norm{\Omega}_{L^q(\Sph^{2d-1})}\,?
\end{equation}
\end{problem}
Unlike the individual bound in \Probref{prob:single}, \Probref{prob:boundary} asks for a uniform estimate. For a kernel space $X$ on $(\Sph^{md-1},\dd\nu)$ and $L_\Omega\in\{T_\Omega,T_\Omega^*,\TT\}$, this reads
\begin{equation}\label{eq:weak}
 \sup_{\substack{\Omega\in L^1\cap X,\ \norm{\Omega}_X\le1\\ \int_{\Sph^{md-1}}\Omega\dd\nu=0}}
 \norm{L_\Omega}_{\prod_{i=1}^m L^{p_i}(\R^d)\to L^{p,\infty}(\R^d)}<\infty .
\end{equation}
By homogeneity, this supremum is the optimal coefficient of $\norm{\Omega}_X$ in the weak-type estimate.

For $L^q(\log L)^A(\Sph^{md-1},\dd\nu)$ with $1\le q<\infty$, we use the homogeneous gauge
\begin{equation}\label{eq:zyg}
 \norm{\Omega}_{L^q(\log L)^A}\coloneqq
 \inf\left\{\lambda>0:
 \int_{\Sph^{md-1}}\left(\frac{|\Omega(\theta)|}{\lambda}\right)^q
 \left[\log\left(e+\frac{|\Omega(\theta)|}{\lambda}\right)\right]^A\dd\nu(\theta)\le1\right\}.
\end{equation}
For $q=\infty$ we use $\norm{\Omega}_{L^\infty(\Sph^{md-1},\dd\nu)}$. When $q=1$ and $A<0$, membership in $L^q(\log L)^A$ alone need not imply integrability. The normalization in \Subsecref{sub:notation} uses only homogeneity and continuity in the scale parameter.

To find the least possible $q$, allow equality in \eqref{eq:open}. Under \eqref{eq:exps}, suppose $p_2>1$. Among sets of $j\ge2$ indices, the first $j$ give the strongest restriction, since
\[
 \max_{\substack{I\subseteq\{1,\ldots,m\}\\|I|=j}}
 \sum_{i\in I}\frac1{p_i}=\sum_{i=1}^j\frac1{p_i}<j .
\]
Singletons give only $p_i\ge1$. For $j\ge2$ we obtain $q\ge(j-1)/(j-\sum_{i=1}^j1/p_i)$. Set
\begin{equation}\label{eq:r}
 r\coloneqq\max\left\{1,\max_{2\le j\le m}\frac{j-1}{\,j-\sum_{i=1}^j 1/p_i\,}\right\}
 \qquad\text{and}\qquad A_*\coloneqq\begin{cases}1,&1\le p<\infty,\\0,&0<p<1.\end{cases}
\end{equation}
The non-strict inequalities amount to $q\ge r$, with $r=1$ exactly when $p\ge1$. We determine the logarithmic correction and optimal constants.
\Needspace{4\baselineskip}
\begin{theorem}\label{th:main}
Let $m,d\ge2$ and $(q,A)\in[1,\infty]\times\R$. Suppose that $\vec p=(p_1,\ldots,p_m)$ satisfies
\[
 1\le p_1\le p_2\le\cdots\le p_m\le\infty
 \qquad\text{and}\qquad
 \frac1p=\sum_{i=1}^m\frac1{p_i}>0 .
\]
Fix $L_\Omega\in\{T_\Omega,T_\Omega^*,\TT\}$ and consider all kernels
\[
 \Omega\in L^1(\Sph^{md-1},\dd\nu)\cap L^q(\log L)^A(\Sph^{md-1},\dd\nu)
 \quad\text{ satisfying }\eqref{eq:kernel}.
\]
Then $L_\Omega$ is bounded from $\prod_{i=1}^m L^{p_i}(\R^d)$ to $L^{p,\infty}(\R^d)$ for each such $\Omega$ if and only if the weak-type estimate
\begin{subequations}\label{eq:criterion}
\begin{equation}\label{eq:uniform}
 \norm{L_\Omega}_{\prod_{i=1}^m L^{p_i}(\R^d)\to L^{p,\infty}(\R^d)}
 \lesssim_{m,d,\vec p,q,A}\norm{\Omega}_{L^q(\log L)^A}
\end{equation}
holds with an implicit constant independent of $\Omega$.

If $p_2=1$, then \eqref{eq:uniform} fails for every $(q,A)$.

If $p_2>1$, then \eqref{eq:uniform} holds if and only if
\begin{equation}\label{eq:iff}
 q>r\ \text{with arbitrary }A\in\R
 \qquad\text{or}\qquad
 q=r\ \text{and}\ A\ge A_* .
\end{equation}
\end{subequations}
For $p_2>1$, the critical space is
\[
 L^r(\log L)^{A_*}(\Sph^{md-1},\dd\nu)=
 \begin{cases}
 L\log L(\Sph^{md-1},\dd\nu),&1\le p<\infty,\\
 L^r(\Sph^{md-1},\dd\nu),&0<p<1 .
 \end{cases}
\]
The optimal weak-type constant at this endpoint satisfies
\begin{equation}\label{eq:upper}
 \sup_{\substack{\norm{\Omega}_{L^r(\log L)^{A_*}}\le1\\ \int_{\Sph^{md-1}}\Omega\dd\nu=0}}
 \norm{L_\Omega}_{\prod_{i=1}^m L^{p_i}(\R^d)\to L^{p,\infty}(\R^d)}
 \eqsim_{m,d}
 \begin{cases}
 p,&1\le p<\infty,\\
 p_2'+r',&0<p<1 .
 \end{cases}
\end{equation}
\end{theorem}

\begin{remark}[Sharpness of the critical estimate]\label{rem:threshold}
Let $p_2>1$. By homogeneity, the upper bound in \eqref{eq:upper} holds for each mean-zero $\Omega$ in the critical space, with a factor $\norm{\Omega}_{L^r(\log L)^{A_*}}$. The lower estimates give the matching order for the suprema over the kernel classes in \eqref{eq:upper}. In the Zygmund scale, \eqref{eq:uniform} fails for all $A$ when $q<r$, and exactly for $A<A_*$ when $q=r$. These thresholds remain sharp even for real, even, block-permutation-invariant kernels (see \Propref{prop:lower}).
\end{remark}

\begin{remark}[The boundary of the strong-type range]\label{rem:boundary}
For $1<q<\infty$ and $A=0$, the weak-type estimate \eqref{eq:uniform} holds if and only if
\[
 \sum_{i\in I}\frac1{p_i}+\frac{|I|-1}{q}\le |I|
 \qquad(\varnothing\ne I\subseteq\{1,\ldots,m\}).
\]
Thus the finite-$q$ uniform weak-type region contains the boundary of the strong-type region in~\Fullcite[Theorem~2]{DS}. The assertion concerns the whole kernel class. Individual kernels may satisfy stronger estimates. For $p_1=1$, the two-element set $I=\{1,2\}$ gives $p_2\ge q'$ and this condition implies all the other subset inequalities (see \Probref{prob:sides} for $m=2$). For $q=\infty$ the inequalities are automatic, but \eqref{eq:uniform} holds if and only if $p_2>1$.
\end{remark}

\Needspace{4\baselineskip}
\Propref{prop:lower} yields a single kernel for which all three operators are unbounded whenever the uniform estimate fails. For \Probref{prob:single}, $r=p_2'$, attained at $j=2$. For \Probref{prob:boundary}, $q\ge r$ is $1/p+1/q\le2$ and at equality $p<1$, $A_*=0$. Thus \Thmref{th:main} gives the following.
\Needspace{4\baselineskip}
\begin{corollary}\label{cor:one}
Let $m,d\ge2$ and assume \eqref{eq:kernel}.\par
\noindent\hypertarget{onepart-i}{\textup{(i)}} Suppose $1=p_1<p_2\le\cdots\le p_m\le\infty$ and $1/p=1+\sum_{i=2}^m1/p_i$.\par
\begin{subequations}\label{eq:single}
\noindent If $p_2<\infty$ and $\Omega\in L^{p_2'}(\Sph^{md-1})$, then
\begin{equation}\label{eq:singlefinite}
 \norm{\TT}_{L^1(\R^d)\times\prod_{i=2}^m L^{p_i}(\R^d)\to L^{p,\infty}(\R^d)}
 \lesssim_{m,d,\vec p}\norm{\Omega}_{L^{p_2'}(\Sph^{md-1})}.
\end{equation}
If $p_2=\infty$ and $\Omega\in L\log L(\Sph^{md-1})$, then
\begin{equation}\label{eq:singleinfty}
 \norm{\TT}_{L^1(\R^d)\times(L^\infty(\R^d))^{m-1}\to L^{1,\infty}(\R^d)}
 \lesssim_{m,d}\norm{\Omega}_{L\log L(\Sph^{md-1})}.
\end{equation}
\end{subequations}
Both estimates hold with $T_\Omega$ or $T_\Omega^*$ in place of $\TT$.

\noindent\hypertarget{onepart-ii}{\textup{(ii)}} For $m=2$ and $1<p_1,p_2,q<\infty$, set $1/p=1/p_1+1/p_2$. Then estimate \eqref{eq:bilinear} holds for every $\Omega\in L^q(\Sph^{2d-1})$ satisfying \eqref{eq:kernel} if and only if $1/p+1/q\le2$. The same criterion holds for both maximal truncations.
\end{corollary}

\begin{remark}[Answers to Open Problems 1 and 2]\label{rem:answers}
\OnePart{i} answers \Probref{prob:single} for $d\ge2$. It extends the result on $\R$ in~\Fullcite[Theorem~1.8]{CenA} to $\R^d$ and allows $\Omega\in L^{p_2'}$ when $p_2<\infty$. In the Zygmund scale, the logarithmic powers $0$ in \eqref{eq:singlefinite} and $1$ in \eqref{eq:singleinfty} are both optimal. \OnePart{ii} answers \Probref{prob:boundary} for $d\ge2$ by including the line $1/p+1/q=2$. Both answers extend to the two maximal truncations.
\end{remark}

\Needspace{4\baselineskip}
\subsubsection{Optimal weak-type constants}
The preceding classification includes the side of the bilinear range on which one function belongs to $L^1(\R^d)$. On that side, the kernel exponent and the remaining spatial exponent both enter the best constant. This leads to the following question, whose admissible range is already identified by \Thmref{th:main}.
\pdfbookmark[3]{Open Problem 3 (Bhojak and Shrivastava)}{sidesquestion}
\begin{problem}[{Bhojak and Shrivastava~\Fullcite[Section~1, p.~2 of v4]{BS}, finite $q$}]\label{prob:sides}
Let $m=2$, $d\ge1$, and $1<q<\infty$. For which $1<s<\infty$ is $T_\Omega$ bounded from $L^1(\R^d)\times L^s(\R^d)$ to $L^{s/(s+1),\infty}(\R^d)$ for every $\Omega\in L^q(\Sph^{2d-1})$ satisfying \eqref{eq:kernel}?
\end{problem}
For $d\ge2$, \Remref{rem:boundary} gives the exact range $s\ge q'$ for both $(p_1,p_2)=(1,s)$ and $(s,1)$. To quantify the estimate on this range, we first determine the optimal dependence on an arbitrary Orlicz kernel space and then track both exponents in \eqref{eq:joint}.

Let $\Phi$ be a finite Young function positive on $(0,\infty)$. Write $\Phi(L)$ for the Orlicz space on $(\Sph^{md-1},\dd\nu)$ with the Luxemburg norm
\[
 \norm{\Omega}_{\Phi(L)}\coloneqq
 \inf\left\{\lambda>0:\int_{\Sph^{md-1}}\Phi\left(\frac{|\Omega(\theta)|}{\lambda}\right)\dd\nu(\theta)\le1\right\}.
\]
Convexity and positivity give $\Phi(x)\le(x/y)\Phi(y)<\Phi(y)$ for $0<x<y$. In particular, its inverse is well defined on $[0,\infty)$. For $p_2>1$, set
\begin{equation}\label{eq:ratio}
 \Psi(t)\coloneqq\begin{cases}t\log(e+t),&p\ge1,\\ t^r,&p<1\end{cases}
 \qquad\text{and}\qquad B_\Phi\coloneqq\sup_{u\ge1}\frac{\Phi^{-1}(u)}{\Psi^{-1}(u)} .
\end{equation}
Thus $\Psi(L)=L^r(\log L)^{A_*}$ with equal norms, and $B_\Psi=1$. For a set of measure $1/u$, the quotient in \eqref{eq:ratio} is the ratio of the $\Psi(L)$ and $\Phi(L)$ norms of its indicator. This scalar quotient also determines the optimal operator norm, as the next theorem shows.
\begin{theorem}\label{th:orlicz}
Let $m,d\ge2$, let $\vec p$ satisfy \eqref{eq:exps}, and let $\Phi$ be a finite Young function positive on $(0,\infty)$. Fix $L_\Omega\in\{T_\Omega,T_\Omega^*,\TT\}$. Then $L_\Omega$ is bounded from $\prod_{i=1}^m L^{p_i}(\R^d)$ to $L^{p,\infty}(\R^d)$ for every $\Omega\in \Phi(L)$ satisfying \eqref{eq:kernel} if and only if the supremum in \eqref{eq:weak} with $X=\Phi(L)$ is finite.

If $p_2=1$, this supremum is infinite for every such $\Phi$. If $p_2>1$, then
\begin{equation}\label{eq:two}
 \sup_{\substack{\norm{\Omega}_{\Phi(L)}\le1\\ \int_{\Sph^{md-1}}\Omega\dd\nu=0}}
 \norm{L_\Omega}_{\prod_{i=1}^m L^{p_i}(\R^d)\to L^{p,\infty}(\R^d)}
 \eqsim
 \begin{cases}
 pB_\Phi,&1\le p<\infty,\\
 B_\Phi,&0<p<1 .
 \end{cases}
\end{equation}
The comparison constants depend only on $m,d$ for $p\ge1$ and on $m,d,\vec p$ for $p<1$. For $p_2>1$, the supremum is finite if and only if, for some $c>0$ and all sufficiently large $t$,
\[
 \Phi(t)\ge c\Psi(t)=
 \begin{cases}
 c\,t\log(e+t),&1\le p<\infty,\\
 c\,t^r,&0<p<1 .
 \end{cases}
\]
\end{theorem}

\begin{remark}[Sharpness of the dependence on $\Phi$ and $p$]\label{rem:orlicz}
For $p_2>1$ and $B_\Phi<\infty$, the upper bound in \eqref{eq:two} applies to every mean-zero $\Omega\in\Phi(L)$ after multiplication by $\norm{\Omega}_{\Phi(L)}$. Its dependence on $B_\Phi$ remains sharp in both ranges even for real, even, block-permutation-invariant kernels. The choice $\Phi=\Psi$ gives $B_\Psi=1$ and recovers the linear growth in $p$ for $p\ge1$. When $p<1$, the comparison constants in \eqref{eq:two} may depend on $\vec p$, whereas \eqref{eq:upper} specifies their sharp joint dependence at $\Phi=\Psi$.
\end{remark}

For $p\ge1$, the product $pB_\Phi$ in \eqref{eq:two} comes from a single family of tests. We adapt the frequency separation used by Geiss, Montgomery-Smith, and Saksman~\Fullcite{GMSS} and Ba\~nuelos and Os\k{e}kowski~\Fullcite{BO} for linear multipliers. Modulating $f_1$ in two alternating directions gives $p$. The choice of angular support yields the ratio in \eqref{eq:ratio}.

\Needspace{4\baselineskip}
To track $s$ in \Probref{prob:sides}, we need the dependence on both $\vec p$ and $q$. For $m,d\ge2$ and $\vec p$ satisfying \eqref{eq:exps} with $p_2>1$, \Subsecref{sec:orlicz} proves, for all three operators,
\begin{equation}\label{eq:joint}
 \sup_{\substack{\norm{\Omega}_{L^q}\le1\\ \int_{\Sph^{md-1}}\Omega\dd\nu=0}}
 \norm{L_\Omega}_{\prod_{i=1}^m L^{p_i}(\R^d)\to L^{p,\infty}(\R^d)}
 \eqsim_{m,d}
 \begin{cases}
 pq',&1\le p<\infty\ \text{and}\ 1<q\le\infty,\\
 p_2'+q',&0<p<1\ \text{and}\ r\le q\le\infty.
 \end{cases}
\end{equation}
\begin{remark}[Sharpness of the dependence on the exponents]\label{rem:joint}
In \Probref{prob:sides} for $d\ge2$, \eqref{eq:joint} gives the sharp order $s'+q'$ for $s\ge q'$, hence $q+q'$ at $s=q'$. For $p\ge1$ and fixed $p_i>1$, the growth $(q-1)^{-1}$ as $q\downarrow1$ agrees with the strong bound in~\Fullcite[Remark~1.5]{CenA}. As $p$ and $q'$ vary, $p+q'$ cannot replace $pq'$. For $p<1$, both terms in $p_2'+q'$ are necessary.
\end{remark}

\Needspace{4\baselineskip}
\subsubsection{Pointwise convergence}
For $m=1$, Seeger~\Fullcite[Section~6.2]{SeegerPV} asked about a.e.\ convergence on $L^1$ for $L\log L$ kernels and gave a maximal formulation for $L^q$ kernels with $q>1$ and outer radius $1$~\Fullcite[Problem~12]{Madison}. Lai~\Fullcite[Theorem~1.1]{Lai} proved the $L\log L$ maximal bound.

For $m\ge2$, Park~\Fullcite[Theorem~2]{P} proved convergence along $R=\epsilon^{-1}$ in \eqref{eq:open} for finite $p_i$. For $p\ge1$ and all $p_i>1$, the author~\Fullcite[Theorem~1.1]{CenA} allowed independent radii.

For $1\le p_1,p_2\le2$, Gao and Grafakos~\Fullcite[Theorem~1]{GG} extended Stein's maximal principle~\Fullcite{Stein} to sequences of translation-invariant bounded bilinear operators on homogeneous spaces of compact abelian groups. We now compare the ranges of convergence and maximal weak type in \hyperlink{key-conv}{Key Question~\ref*{q:conv}}. Throughout this subsection the exceptional set may depend on $\Omega$ and the functions $f_i$.
\begin{theorem}\label{th:conv}
Let $m,d\ge2$ and let $\vec p$ satisfy \eqref{eq:exps}. All kernels below satisfy \eqref{eq:kernel}. In \textup{(i)--(iii)} take $p_2>1$ and $r,A_*$ as in \eqref{eq:r}.

\smallskip
\noindent\textup{(i) Critical kernels.} Suppose that
\[
 \Omega\in
 \begin{cases}
 L\log L(\Sph^{md-1},\dd\nu),&1\le p<\infty,\\
 L^r(\Sph^{md-1},\dd\nu),&0<p<1 .
 \end{cases}
\]
For every $\vec f\in\prod_{i=1}^m L^{p_i}(\R^d)$ and almost every $x\in\R^d$, the integral defining $T_{\Omega,\epsilon}(\vec f)(x)$ converges absolutely for every $\epsilon>0$, and
\begin{equation}\label{eq:limits}
 \lim_{\substack{\epsilon\downarrow0\\R\uparrow\infty}}
 T_{\Omega,\epsilon,R}(\vec f)(x)
 =\lim_{\epsilon\downarrow0}T_{\Omega,\epsilon}(\vec f)(x)=T_\Omega(\vec f)(x),
\end{equation}
where $\epsilon$ and $R$ vary independently. All three operators satisfy the weak-type estimate in \Remref{rem:threshold}.

\smallskip
\noindent\textup{(ii) Zygmund classes.} Fix $(q,A)\in[1,\infty]\times\R$. Then \eqref{eq:limits} holds a.e.\ for all $f_i\in L^{p_i}(\R^d)$ and every $\Omega\in L^1(\Sph^{md-1},\dd\nu)\cap L^q(\log L)^A(\Sph^{md-1},\dd\nu)$ if and only if
\[
 q>r\ \text{with arbitrary }A\in\R
 \qquad\text{or}\qquad
 q=r\ \text{and}\ A\ge A_* .
\]

\smallskip
\noindent\textup{(iii) Orlicz spaces.} Let $\Phi$ be a finite Young function positive on $(0,\infty)$. Then \eqref{eq:limits} holds a.e.\ for every $\Omega\in\Phi(L)$ on $(\Sph^{md-1},\dd\nu)$ and all $f_i\in L^{p_i}(\R^d)$ if and only if, for some $c,t_0>0$,
\[
 \Phi(t)\ge
 \begin{cases}
 c\,t\log(e+t),&1\le p<\infty,\\
 c\,t^r,&0<p<1
 \end{cases}
 \qquad(t\ge t_0).
\]
Fix any sequence $0<\epsilon_n<R_n<\infty$ with $(\epsilon_n,R_n)\to(0,\infty)$. In \textup{(ii)} and \textup{(iii)}, the criteria are unchanged if we require only a.e.\ boundedness of $T_{\Omega,\epsilon_n,R_n}(\vec f)$ in $n$. If $p_2=1$ or the corresponding criterion fails, the sequence is unbounded almost everywhere in $\R^d$ for some mean-zero kernel in the class and some $f_i\in L^{p_i}(\R^d)$.
\end{theorem}
The necessity in \Thmref{th:conv} has a stronger consequence: to recover the full weak-type estimate it suffices to test pointwise boundedness for one suitably chosen kernel.
\begin{corollary}[From pointwise convergence to maximal weak type]\label{cor:pvmax}
Let $m,d\ge2$ and let $\vec p$ satisfy \eqref{eq:exps} with $p_2>1$. On $(\Sph^{md-1},\dd\nu)$ let $X=L^q(\log L)^A$ or $X=\Phi(L)$ as in \ThmPart{th:conv}{ii} and \ThmPart{th:conv}{iii}. Then \eqref{eq:limits} holds a.e.\ for every mean-zero $\Omega\in L^1(\Sph^{md-1},\dd\nu)\cap X$ and all $f_i\in L^{p_i}(\R^d)$ if and only if
\[
 \norm{\TT}_{\prod_{i=1}^m L^{p_i}(\R^d)\to L^{p,\infty}(\R^d)}
 \lesssim_{m,d,\vec p,X}\norm{\Omega}_X
\]
for every such $\Omega$.

For each $X$ there is a real, even, mean-zero $\Omega_X\in L^1(\Sph^{md-1},\dd\nu)\cap X$, independent of $\vec p$, for which both assertions are equivalent to the following test. For every choice of $f_i\in L^{p_i}(\R^d)$ there is a measurable set $E\subseteq\R^d$ of positive measure on which each dyadic annular integral converges absolutely and
\[
 \sup_{n\ge1}|T_{\Omega_X,2^{-n},2^n}(f_1,\ldots,f_m)(x)|<\infty
 \qquad(x\in E).
\]
\end{corollary}
The next remark specifies the exceptional sets and the extent to which the truncation sequence can be prescribed.
\begin{remark}[Scope of the maximal estimate]\label{rem:path}
In \Corref{cor:pvmax}, $E$ may depend on the tuple of functions. The same $\Omega_X$ works for any prescribed sequence $0<\epsilon_n<R_n<\infty$ with $(\epsilon_n,R_n)\to(0,\infty)$, although the functions witnessing failure may depend on the sequence. On the line in \Probref{prob:boundary}, convergence holds for $d\ge2$, although strong type can fail~\Fullcite[Proposition~3]{DS}.
\end{remark}

We conclude the main results by determining the growth of the best constant in \eqref{eq:uniform} as $q\downarrow r$.
\begin{corollary}\label{cor:rate}
Let $m,d\ge2$ and let $\vec p$ satisfy \eqref{eq:exps} with $p_2>1$. Let $r$ and $A_*$ be as in \eqref{eq:r}. For every $A\in\R$, $r<q<\infty$, and $L_\Omega\in\{T_\Omega,T_\Omega^*,\TT\}$,
\begin{equation}\label{eq:rate}
 \sup_{\substack{\norm{\Omega}_{L^q(\log L)^A}\le1\\ \int_{\Sph^{md-1}}\Omega\dd\nu=0}}
 \norm{L_\Omega}_{\prod_{i=1}^m L^{p_i}(\R^d)\to L^{p,\infty}(\R^d)}
 \eqsim_{m,d,\vec p,A}
 \left(1+\frac1{q-r}\right)^{(A_*-A)_+/r}.
\end{equation}
The comparison also holds if the supremum is restricted to real, even, block-permutation-invariant kernels. If $1\le p<\infty$, then $r=A_*=1$, and the left side of \eqref{eq:rate} is comparable to $p(1+1/(q-1))^{(1-A)_+}$ with constants depending only on $m,d,A$.
\end{corollary}
The growth rate gives a quantitative form of the threshold at $q=r$.
\begin{remark}[Sharpness of the growth rate as $q\downarrow r$]\label{rem:rate}
Write $C_{q,A}$ for the supremum on the left of \eqref{eq:rate}, with the other exponents fixed, and use the same supremum at $q=r$. By \eqref{eq:iff} and \eqref{eq:rate},
\[
 \sup_{r<q<r+1}C_{q,A}<\infty\ \Longleftrightarrow\ A\ge A_*\ \Longleftrightarrow\ C_{r,A}<\infty.
\]
For $A<A_*$ the divergence has exact order $(q-r)^{-(A_*-A)/r}$, with the spatial exponents and $A$ fixed. This is a two-sided comparison for the supremum over kernels, up to multiplicative constants.
\end{remark}

\subsection{Organization}\label{sub:organization}
In \Secref{sec:plan} we prove the main results from \Propref{prop:bad}--\Propref{prop:lower}. The bad-function estimate in \Secref{sec:bad} and the one-finite-exponent estimates in \Secref{sec:good} yield the maximal and convergence bounds in \Secref{sec:upper}. The converse and sharpness are proved in \Secref{sec:lower}. Each of these four sections states the required lemmas before proving its proposition, with the longer auxiliary proofs following.

\Needspace{4\baselineskip}
\subsection{Notation}\label{sub:notation}
\begin{itemize}[leftmargin=*,itemsep=2pt]
\item \textit{Measures and indices.} Write $\vec f=(f_1,\ldots,f_m)$, $\vec g=(g_2,\ldots,g_m)$, and $t_+=\max(t,0)$. Norms of $f_i$ and $\Omega$ refer to $\R^d$ and $(\Sph^{md-1},\dd\nu)$, respectively. For $\vec y=\rho\theta$,
\[
 \frac{\dd \vec y}{|\vec y|^{md}}=|\Sph^{md-1}|\dd\nu(\theta)\frac{\dd\rho}{\rho},
\qquad 0<\rho<\infty,\qquad\text{and}\qquad\theta\in \Sph^{md-1} .
\]

\item \textit{Distribution functions and weak norms.} For measurable $U$ on $\R^d$, $\lambda>0$, and $0<p<\infty$, set
\begin{equation}\label{eq:dist}
 D_\lambda(U)\coloneqq\{x\in\R^d:|U(x)|>\lambda\},\quad
d_U(\lambda)\coloneqq|D_\lambda(U)|,\quad\text{and}\quad
 \norm{U}_{p,\infty}\coloneqq\sup_{\lambda>0}\lambda\,d_U(\lambda)^{1/p}.
\end{equation}

\item \textit{Operator norms and test functions.} For multilinear or separately sublinear $V$, write
\[
 \norm V_{\prod_{i=1}^m X_i\to Z}
 \coloneqq\sup_{\substack{f_i\in X_i,\ \norm{f_i}_{X_i}=1\\1\le i\le m}}
 \norm{V(f_1,\ldots,f_m)}_Z .
\]
For lower bounds we use only test functions and write
\[
 W_{L}(\Omega;\vec p)\coloneqq
 \sup_{\substack{f_i\in C_c^\infty(\R^d),\ \norm{f_i}_{p_i}=1\\1\le i\le m}}
 \norm{L_\Omega(\vec f)}_{p,\infty}.
\]
If a bounded extension from test functions fails to exist, we assign the operator norm the value $+\infty$. This holds in particular if $W_L(\Omega;\vec p)=\infty$. If $p_i=\infty$, $C_c^\infty(\R^d)$ is not dense in $L^{p_i}$. In \Propref{prop:upper} we define all three operators by truncation.

\item \textit{Orlicz spaces and Zygmund classes.} For background see Bennett and Sharpley~\Fullcite{BSh}. We take $\Phi$ convex on $[0,\infty)$ with $\Phi(0)=0$, $\Phi(t)>0$ for $t>0$ and $\Phi(t)\to\infty$ as $t\to\infty$. For $L\log L(\Sph^{md-1},\dd\nu)$ take $\Phi(t)=t\log(e+t)$. The Luxemburg norm satisfies
\[
 \norm{\Omega}_{\Phi(L)}\le1
 \quad\Longleftrightarrow\quad
 \int_{\Sph^{md-1}}\Phi(|\Omega|)\dd\nu\le1 .
\]
Apply monotone convergence as $\lambda\downarrow1$ for the forward implication and take $\lambda=1$ for the converse.

\item \textit{Normalization in \eqref{eq:uniform}.} For $A=0$ the gauge in \eqref{eq:zyg} is the usual $L^q$ norm. For $(q,A)=(1,1)$ it is the Luxemburg norm of $L\log L$.
Normalizing by $\rho_{q,A}(\Omega)\le1$ or by $\norm{\Omega}_{L^q(\log L)^A}\le1$ gives the same supremum in \eqref{eq:weak} for finite $q$.
\begin{proof}[Proof of the normalization identity]
For finite $q$, nonzero $\Omega\in L^1\cap L^q(\log L)^A$ satisfying \eqref{eq:kernel}, set $F(t)=t^q[\log(e+t)]^A$ and $H(c)=\rho_{q,A}(c\Omega)$. For $c>0$,
\[
 F(ct)\le c^q(1+|\log c|)^{|A|}F(t)\qquad(t\ge0).
\]
The coefficient is bounded on $(0,M]$ for each $M>0$, so $H$ is continuous on $[0,\infty)$ by dominated convergence. Since $H(0)=0$ and $H(c)\to\infty$ by Fatou's lemma, $b\coloneqq\max\{c\ge0:H(c)\le1\}\in(0,\infty)$ satisfies $H(b)=1$ and $\|\Omega\|_{L^q(\log L)^A}=1/b$, without monotonicity of $F$. Hence $\rho_{q,A}(\Omega/\|\Omega\|_{L^q(\log L)^A})=1$. Conversely $\rho_{q,A}(\Omega)\le1$ implies $\|\Omega\|_{L^q(\log L)^A}\le1$. Homogeneity gives the same supremum. For $q=\infty$ normalize by $\|\Omega\|_\infty=1$.
\end{proof}
\item \textit{Inclusions of Zygmund classes.} Let $1\le q_0<q_1<\infty$, $1\le q<\infty$, $A_0,A_1\in\R$, and $A,B\in\R$ with $A<B$. Then
\[
 \begin{gathered}
 L^\infty(\Sph^{md-1})\subsetneq L^{q_1}(\log L)^{A_1}(\Sph^{md-1})\subsetneq L^{q_0}(\log L)^{A_0}(\Sph^{md-1}),\\
 L^q(\log L)^B(\Sph^{md-1})\subsetneq L^q(\log L)^A(\Sph^{md-1}).
 \end{gathered}
\]
The inclusions are strict even for mean-zero kernels in the range of \eqref{eq:scale}.
\begin{proof}[Proof of the inclusions and their strictness]
For finite powers let $G,F$ be the defining functions on the left and right. Since $G(t)/F(t)\to\infty$, we have $F\le C(1+G)$, proving inclusion. Choose $t_n\uparrow\infty$ with $G(t_n)\ge2^nF(t_n)$ and $F(t_n)\ge1$. As $\nu$ is nonatomic, take disjoint $E_n\subseteq\Sph^{md-1}$ with $\nu(E_n)=2^{-n}/F(t_n)$. Then $h\coloneqq\sum_{n=1}^{\infty}t_n\one_{E_n}$ satisfies
\[
\int_{\Sph^{md-1}} F(h)\dd\nu=\sum_{n=1}^{\infty}2^{-n}=1\qquad\text{and}\qquad
 \int_{\Sph^{md-1}} G(h)\dd\nu\ge\sum_{n=1}^{\infty}1=\infty .
\]
For a finite power and any fixed $c>0$, the estimate $G(t/c)\eqsim_{c,q,A}G(t)$ for $t\ge1$ follows from the logarithmic scaling inequality above, applied with $c$ and $c^{-1}$. Therefore $\int_{\Sph^{md-1}}G(h/c)\dd\nu=\infty$ for every $c>0$. For $L^\infty(\Sph^{md-1})$ on the left it suffices to take $t_n\uparrow\infty$ with $F(t_n)\ge1$. In \eqref{eq:scale} we have $h\in L^1(\Sph^{md-1})$. Splitting each $E_n$ into sets of equal measure and assigning opposite signs preserves $|h|$ and yields \eqref{eq:kernel}.
\end{proof}

\Needspace{4\baselineskip}
\item \textit{Cubes and maximal functions.} For a half-open dyadic cube $Q\in\mathcal D$ in $\R^d$, write $c_Q$ for its center and $\ell(Q)$ for its side length. Dilations are concentric. For $1\le t<\infty$, set
\[
Mf(x)\coloneqq\sup_{B\ni x}\frac1{|B|}\int_B|f(z)|\dd z\qquad\text{and}\qquad
 M_t f(x)\coloneqq (M(|f|^t)(x))^{1/t},
\]
where $B$ ranges over balls $B(y,r)=\{z\in\R^d:|z-y|<r\}$.

\item \textit{Fourier projections.} For $h\in\mathcal S(\R^a)$ we use
\[
\widehat h(\xi)\coloneqq\int_{\R^a}h(z)e^{-2\pi i z\cdot\xi}\dd z\qquad\text{and}\qquad
 h^\vee(z)\coloneqq\int_{\R^a}h(\xi)e^{2\pi i z\cdot\xi}\dd\xi .
\]
Fix a smooth radial function $\chi$ on $\R^d$, equal to $1$ on $|\xi|\le1$ and $0$ on $|\xi|\ge2$. For $t\in\Z$ define
\[
 \widehat{P_t h}(\xi)\coloneqq\chi(2^{-t}\xi)\widehat h(\xi)
 \qquad\text{and}\qquad \Delta_t\coloneqq P_{t+1}-P_t .
\]
Then $P_t$ is convolution with $2^{td}\chi^\vee(2^t\,\cdot)$ and $\supp\widehat{\Delta_t h}\subseteq\{\xi:2^t\le|\xi|\le2^{t+2}\}$.

\item \textit{Constants.} Write $A\lesssim B$ if $A\le CB$, $A\eqsim B$ if $A\lesssim B\lesssim A$, and $A\sim B$ if $A/B\to1$. Constants may depend on $m,d$ and the cutoffs. We indicate exponent dependence in quantitative estimates.
\end{itemize}

\section{Proofs of the main results}\label{sec:plan}
We first state the four propositions on which the main results depend. The bad-function estimate in \Propref{prop:bad} is used in the one-finite-exponent estimate in \Propref{prop:good}, and both enter the maximal bound and convergence in \Propref{prop:upper}. The lower bounds and fixed kernels in \Propref{prop:lower} give necessity, divergence and sharpness, using \Propref{prop:upper} only for the bounded-kernel upper bound. We apply these propositions below to prove the main results in order, and prove the propositions themselves in \Secref{sec:bad}--\Secref{sec:lower}, respectively.
\subsection{Auxiliary propositions}\label{sec:aux}
The first two propositions provide the estimates at the exponent vectors used in the proof of \Propref{prop:upper}. The last two give the upper and lower estimates for the classifications in \Thmref{th:main} and \Thmref{th:orlicz}, the convergence criterion in \Thmref{th:conv}, and the constants in \Corref{cor:rate}. For the proofs in this section and in \Secref{sec:upper} and \Secref{sec:lower}, write
\[
 a_i\coloneqq1/p_i\ (1\le i\le m),\qquad s_j\coloneqq\sum_{i=1}^j a_i\ (1\le j\le m),\qquad s\coloneqq s_m=1/p.
\]
For $p_2>1$, $r,A_*$, and $\Psi$ are given by \eqref{eq:r} and \eqref{eq:ratio}.

Fix $C_0>0$ and let $\mathcal Q$ be a disjoint family of dyadic cubes in $\R^d$ with $\Lambda\coloneqq\sum_{Q\in\mathcal Q}|Q|<\infty$. For the first proposition assume that for each $Q\in\mathcal Q$,
\[
 b_Q=0\ \text{a.e. on }Q^c,\qquad
 \int_Q b_Q(z)\dd z=0,\qquad\text{and}\qquad F_Q\coloneqq\|b_Q\|_1\le C_0|Q|.
\]
Fix
\[
 0\le\Gamma\in C_c^\infty((1/2,2)),\qquad \int_{1/2}^2\Gamma(\rho)\dd\rho=1,\qquad I_0\coloneqq[1/2,2].
\]
For arbitrary $F\in L^1(\Sph^{md-1})$, define $T_F^{**}$ by \eqref{eq:ann} and \eqref{eq:max}. The finite annuli are absolutely integrable under the hypotheses below (see \eqref{bad:absolute} and the estimate following it).
\Needspace{4\baselineskip}
\begin{proposition}[The bad functions]\label{prop:bad}
Let $\mathcal Q$ and $(b_Q)_{Q\in\mathcal Q}$ satisfy the cube assumptions above, with $\Lambda\le1$. Set $b\coloneqq\sum_{Q\in\mathcal Q}b_Q$. Assume either
\begin{align}
 &1<q<\infty,\qquad \|F\|_{L^q(\Sph^{md-1})}\le1,\qquad
 \|g_i\|_{L^{r_i}(\R^d)}\le1,\;\text{and}\; q'\le r_i\le\infty\quad(2\le i\le m),
 \label{bad:power}\\
 \intertext{or}
 &\int_{\Sph^{md-1}} |F(\theta)|\log(e+|F(\theta)|)\dd\nu(\theta)\le1\;\text{and}\;
 \|g_i\|_{L^\infty(\R^d)}\le1\quad(2\le i\le m).
 \label{bad:log}
\end{align}
Set $H\coloneqq\max(q,q')$ in \eqref{bad:power} and $H\coloneqq1$ in \eqref{bad:log}. Then
\begin{equation}\label{bad:conclusion}
 \big|\{x\in\R^d:T_F^{**}(b,\vec g)(x)>C H\}\big|\le C,
\end{equation}
where $C$ depends only on $m,d,C_0$, and the fixed cutoffs. The mean of $F$ may be nonzero.
\end{proposition}

\Needspace{4\baselineskip}
\begin{proposition}[One finite exponent]\label{prop:good}
Let $\Omega\in L\log L(\Sph^{md-1})$ satisfy \eqref{eq:kernel}. Suppose $1\le P<\infty$, $f\in L^P(\R^d)$, and $g_i\in L^\infty(\R^d)$ for $2\le i\le m$.
If $P=2$, then
\begin{equation}\label{good:all}
 \|\TT(f,\vec g)\|_{L^2(\R^d)}
 \lesssim_{m,d}\|\Omega\|_{L\log L(\Sph^{md-1})}\|f\|_2\prod_{i=2}^m\|g_i\|_\infty .
\end{equation}
If $4\le P<\infty$, then
\begin{equation}\label{good:largeP}
 \|T_\Omega^{**}(f,\vec g)\|_P
 \lesssim_{m,d} P\|\Omega\|_{L\log L(\Sph^{md-1})}\|f\|_P\prod_{i=2}^m\|g_i\|_\infty .
\end{equation}
If $P=1$, then
\begin{equation}\label{good:weakone}
 \|T_\Omega^{**}(f,\vec g)\|_{1,\infty}
 \lesssim_{m,d} \|\Omega\|_{L\log L(\Sph^{md-1})}\|f\|_1\prod_{i=2}^m\|g_i\|_\infty .
\end{equation}
If $1<P<\infty$, then
\begin{equation}\label{good:weakP}
 \|T_\Omega^{**}(f,\vec g)\|_{P,\infty}
 \lesssim_{m,d} (1+P)\|\Omega\|_{L\log L(\Sph^{md-1})}\|f\|_P\prod_{i=2}^m\|g_i\|_\infty .
\end{equation}
\end{proposition}

\begin{proposition}[Maximal estimates and convergence]\label{prop:upper}
Let $m,d\ge2$, let $\vec p$ satisfy \eqref{eq:exps} with $p_2>1$, let $f_i\in L^{p_i}(\R^d)$ for $1\le i\le m$, and let $\Omega$ satisfy \eqref{eq:kernel}. If $s\le1$, assume $\Omega\in L\log L(\Sph^{md-1})$. If $s>1$, assume $\Omega\in L^b(\Sph^{md-1})$ for some $r\le b<\infty$. Then all three operators are defined a.e. by the integrals and limits in \eqref{eq:limits}, with independent radii, and
\begin{equation}\label{eq:maxaux}
 \|\TT(\vec f)\|_{p,\infty}\lesssim_{m,d}\prod_{i=1}^m\|f_i\|_{p_i}
 \begin{cases}
 p\|\Omega\|_{L\log L(\Sph^{md-1})},&s\le1,\\
 \max(b,b')\|\Omega\|_b,&s>1.
 \end{cases}
\end{equation}
The outer integrals are absolutely convergent for every positive lower radius on a common set of full measure. The principal value and both maximal operators are continuous in the stated product norms with values in $L^{p,\infty}(\R^d)$. If every $p_i<\infty$, the continuous extension from smooth compactly supported functions is unique.
\end{proposition}

\begin{proposition}[Lower bounds and fixed kernels]\label{prop:lower}\label{th:fixed}
Let $m,d\ge2$.

\noindent\textup{(i)} Let $\vec p$ satisfy \eqref{eq:exps} with $p_2>1$, let $u\ge1$, and let $b>0$. There are disjoint, even, block-permutation-invariant measurable sets $E,F\subseteq\Sph^{md-1}$ of equal measure at most $1/(2u)$ such that $\Omega_u=b(\one_E-\one_F)$ gives
\begin{equation}\label{eq:loweraux}
 W_T(\Omega_u;\vec p)\gtrsim_{m,d}
 \begin{cases}
 pb\log(e+u)/u,&p\ge1,\\
 b u^{-1/r},&p<1.
 \end{cases}
\end{equation}
Here the sets in the two cases may differ. There is an equatorial choice of $E,F$, independent of $\vec p$, which gives the first bound when $p\ge1$. For every $\vec p$ satisfying \eqref{eq:exps}, including $p_2=1$, this same choice gives $W_T(\Omega_u;\vec p)\gtrsim_{m,d} b\log(e+u)/u$.

\noindent\textup{(ii)} On $(\Sph^{md-1},\dd\nu)$ take $X=\Phi(L)$ for a finite Young function $\Phi$ positive on $(0,\infty)$, or $X=L^q(\log L)^A$ with $1\le q\le\infty$ and $A\in\R$. There exists a real, even $\Omega_X\in L^1(\Sph^{md-1},\dd\nu)\cap X$ satisfying \eqref{eq:kernel} and $\norm{\Omega_X}_X\le1$, invariant under every permutation of its $m$ coordinate blocks. For every $\vec p$ satisfying \eqref{eq:exps} and at least one of the following explicit exclusions:
\begin{itemize}[leftmargin=*,itemsep=0pt]
\item $p_2=1$,
\item $p_2>1$, $X=L^q(\log L)^A$, and either $q<r$ or $q=r$ with $A<A_*$,
\item $p_2>1$, $X=\Phi(L)$ and $B_\Phi=\infty$,
\end{itemize}
we have
\begin{equation}\label{eq:fixed}
 W_T(\Omega_X;\vec p)=\infty.
\end{equation}
The same kernel makes both maximal operators unbounded, also for every permutation of $(p_1,\ldots,p_m)$. For each excluded $\vec p$ and every prescribed sequence $0<\epsilon_n<R_n$ with $\epsilon_n\to0$ and $R_n\to\infty$, there exists $\vec f\in\prod_{i=1}^m L^{p_i}(\R^d)$ for which every finite annular integral in \eqref{eq:ann} converges absolutely, yet
\[
 \limsup_{n\to\infty}|T_{\Omega_X,\epsilon_n,R_n}(\vec f)(x)|=\infty
 \quad\text{for a.e. }x\in\R^d .
\]

\noindent\textup{(iii)} For $X=L^\infty$, the kernel $\Omega_0=\Omega_X$ can be chosen such that for every $\vec p$ satisfying \eqref{eq:exps} with $p_2>1$,
\begin{equation}\label{eq:bounded}
 \norm{T_{\Omega_0}}_{\prod_{i=1}^m L^{p_i}(\R^d)\to L^{p,\infty}(\R^d)}
 \eqsim_{m,d}\sup_{\substack{\norm{\Omega}_\infty\le1\\ \int_{\Sph^{md-1}}\Omega\dd\nu=0}}
 \norm{\TT}_{\prod_{i=1}^m L^{p_i}(\R^d)\to L^{p,\infty}(\R^d)}
 \eqsim_{m,d} p+p_2' .
\end{equation}
In fact, the lower bound already holds for the test-function quantity $W_T(\Omega_0;\vec p)\gtrsim_{m,d}p+p_2'$. Here $\infty'=1$. At $p_2=1$ the same $\Omega_0$ gives \eqref{eq:fixed}.
\end{proposition}

\subsection{\texorpdfstring{Proof of \Thmref{th:main}}{Proof of Theorem \ref*{th:main}}}\label{sec:zygmund}
\begin{proof}
To prove the characterization \eqref{eq:iff}, we first embed the admissible kernel classes into the critical class in \Propref{prop:upper}. Part (ii) of \Propref{prop:lower} treats the excluded exponents, and its two-level tests in part (i) and the fixed bounded kernel in part (iii) give the lower bounds matching \eqref{eq:upper}.
For $L_\Omega\in\{T_\Omega,T_\Omega^*,\TT\}$ recall the test-function weak norm from \Subsecref{sub:notation}:
\[
 W_L(\Omega;\vec p)=\sup_{\substack{f_i\in C_c^\infty(\R^d),\ \norm{f_i}_{p_i}=1\\1\le i\le m}}
 \norm{L_\Omega(\vec f)}_{p,\infty}.
\]
The relation to the full operator norm is
\[
 W_T(\Omega;\vec p)\le W_L(\Omega;\vec p)\le
 \norm{L_\Omega}_{\prod_{i=1}^m L^{p_i}(\R^d)\to L^{p,\infty}(\R^d)}.
\]
The first inequality follows from \eqref{eq:order}. The second is necessary for any bounded extension agreeing on test functions, including when some $p_i=\infty$. If $p_2=1$, \PropPart{prop:lower}{ii} gives $W_T(\Omega_X;\vec p)=\infty$ in every class, proving the assertion for $p_2=1$. Henceforth let $p_2>1$.

\smallskip
\noindent\textit{Sufficiency.}
Assume \eqref{eq:iff}. Recall that the critical Young function in \eqref{eq:ratio} is
\[
 \Psi(t)=\begin{cases}t\log(e+t),&p\ge1,\\t^r,&0<p<1,\end{cases}\qquad t\ge0.
\]
For $q<\infty$ let $F(t)\coloneqq t^q[\log(e+t)]^A$ for $t\ge0$. By \eqref{eq:r}, \eqref{eq:ratio}, and \eqref{eq:iff},
\[
 \frac{F(t)}{\Psi(t)}\eqsim_{\vec p,q,A}t^{q-r}(\log t)^{A-A_*}\quad(t\ge2)
 \quad\Longrightarrow\quad \Psi(t)\le C(1+F(t))\quad(t\ge0)
\]
for some $C\ge1$. Convexity gives, for each admissible $\lambda$ in \eqref{eq:zyg},
\begin{align*}
 \int_{\Sph^{md-1}}\Psi\left(\frac{|\Omega(\theta)|}{2C\lambda}\right)\dd\nu(\theta)
 &\le\frac{1}{2C}\int_{\Sph^{md-1}}\Psi\left(\frac{|\Omega(\theta)|}{\lambda}\right)\dd\nu(\theta)\\
 &\le\frac12\int_{\Sph^{md-1}}\left(1+F\left(\frac{|\Omega(\theta)|}{\lambda}\right)\right)\dd\nu(\theta)\le1.
\end{align*}
Taking the infimum over $\lambda$ gives
\begin{equation}\label{eq:criticalembedding}
 \|\Omega\|_{\Psi(L)}\lesssim_{\vec p,q,A}\|\Omega\|_{L^q(\log L)^A}.
\end{equation}
For $q=\infty$ the same estimate holds because $\|\Omega\|_{\Psi(L)}\le\|\Omega\|_\infty/\Psi^{-1}(1)$.

If $p\ge1$, the critical class $\Psi(L)$ is $L\log L$ and we use the first case of \eqref{eq:maxaux}. If $p<1$, it is $L^r$ and we apply \Propref{prop:upper} with $b=r$. By \eqref{eq:maxaux}, \eqref{eq:order}, and \eqref{eq:criticalembedding},
\[
 \|L_\Omega(\vec f)\|_{p,\infty} \lesssim_{m,d,\vec p}\|\Omega\|_{\Psi(L)}\prod_{i=1}^m\|f_i\|_{p_i} \lesssim_{m,d,\vec p,q,A}\|\Omega\|_{L^q(\log L)^A}\prod_{i=1}^m\|f_i\|_{p_i}.
\]
This proves \eqref{eq:uniform} on the full product spaces.

\smallskip
\noindent\textit{Necessity.}
If \eqref{eq:iff} fails, \PropPart{prop:lower}{ii} and \eqref{eq:order} give, for a single kernel $\Omega_X$ in the class,
\[
 \norm{L_{\Omega_X}}_{\prod_{i=1}^m L^{p_i}(\R^d)\to L^{p,\infty}(\R^d)}
 \ge W_L(\Omega_X;\vec p)\ge W_T(\Omega_X;\vec p)=\infty .
\]
The operator is therefore unbounded on the test functions. Consequently
\[
 \eqref{eq:iff}\Longrightarrow\eqref{eq:uniform}\Longrightarrow
 \text{boundedness for each kernel}\Longrightarrow\eqref{eq:iff}.
\]
The critical pair is $(r,A_*)$.

\smallskip
\noindent\textit{Sharp dependence on the exponents.}
When $p\ge1$, \eqref{eq:maxaux} gives the upper bound $Cp$ for $\|\Omega\|_{\Psi(L)}\le1$. In \PropPart{prop:lower}{i} take $u=1$ and $b=\Psi^{-1}(1)$. Then
\[
 \int_{\Sph^{md-1}}\Psi(|\Omega_1|)\dd\nu\le\Psi(b)=1\qquad\text{and}\qquad W_T(\Omega_1;\vec p)\gtrsim_{m,d}p.
\]
When $p<1$, we have $r>1$. To separate the dependence on $r'$ from that on $p_2'$, first note that the ordering of the exponents gives
\[
 j-s_j=\sum_{i=1}^j(1-a_i)\ge(j-1)(1-a_2)=\frac{j-1}{p_2'}
 \qquad(2\le j\le m).
\]
Thus $r\le p_2'$ and \eqref{eq:maxaux} gives, for $\|\Omega\|_r\le1$,
\[
 \|\TT(\vec f)\|_{p,\infty}\lesssim_{m,d}(p_2'+r')\prod_{i=1}^m\|f_i\|_{p_i}.
\]
For the reverse estimate use the fixed bounded kernel from \PropPart{prop:lower}{iii} for the $p_2'$ term. For the $r'$ term choose the equatorial sets from \PropPart{prop:lower}{i}, with $u=e^{r'}$ and $b=u^{1/r}$:
\[
 \|\Omega_0\|_r\le1,\quad W_T(\Omega_0;\vec p)\gtrsim_{m,d}p_2',\qquad \|\Omega_u\|_r^r\le b^r/u=1.
\]
\[
 W_T(\Omega_u;\vec p)\gtrsim_{m,d}\frac{b\log(e+u)}{u}=u^{-1/r'}\log(e+u)\ge e^{-1}r'.
\]
Now $\max(p_2',r')\ge(p_2'+r')/2$. Together with \eqref{eq:order}, this proves \eqref{eq:upper} and completes \Thmref{th:main}.
\end{proof}

\subsection{\texorpdfstring{Proof of \Corref{cor:one}}{Proof of Corollary \ref*{cor:one}}}\label{sec:singleproof}
\begin{proof}
Both assertions follow from \Thmref{th:main}: we evaluate \eqref{eq:r} when exactly one exponent is $1$, then reduce \eqref{eq:iff} for $m=2$ and $A=0$ to the bilinear critical line, including its equality case.
For \textup{(i)}, suppose $p_1=1<p_2$. To evaluate \eqref{eq:r}, observe that
\[
 j-\sum_{i=1}^j\frac1{p_i}=\sum_{i=2}^j\left(1-\frac1{p_i}\right)
 \ge\frac{j-1}{p_2'}\qquad (2\le j\le m).
\]
Equality at $j=2$ gives $r=p_2'$. Since
\[
 p<1\ \Longleftrightarrow\ p_2<\infty,\qquad p=1\ \Longleftrightarrow\ p_2=\infty,
\]
\eqref{eq:upper} gives \eqref{eq:singlefinite} and \eqref{eq:singleinfty}.
For \textup{(ii)}, we may order $p_1,p_2$ by interchanging the corresponding functions and kernel blocks. With $m=2$, \eqref{eq:r} becomes
\[
 r=\max\{1,(2-1/p)^{-1}\}\qquad\text{and}\qquad q\ge r\ \Longleftrightarrow\ 1/p+1/q\le2.
\]
For $A=0$, \eqref{eq:iff} holds precisely when $q\ge r$ ($q>1$). Applying \Thmref{th:main}, including necessity at $q=r$, gives part \textup{(ii)} and completes \Corref{cor:one}.
\end{proof}

\subsection{\texorpdfstring{Proofs of \Thmref{th:orlicz} and \Remref{rem:joint}}{Proofs of Theorem \ref*{th:orlicz} and Remark \ref*{rem:joint}}}\label{sec:orlicz}
We prove the Orlicz criterion first, then apply it to power functions to determine the joint dependence of the constants in \Remref{rem:joint}.
\begin{proof}[Proof of \Thmref{th:orlicz}]
If $p_2=1$, \PropPart{prop:lower}{ii} supplies a single mean-zero kernel in $\Phi(L)$ for which $W_T(\Omega_X;\vec p)=\infty$. By \eqref{eq:order}, the operator norm is infinite for all three operators, as is the supremum in \eqref{eq:weak}. Henceforth let $p_2>1$. Recall from \eqref{eq:ratio} that
\[
 B_\Phi=\sup_{u\ge1}\frac{\Phi^{-1}(u)}{\Psi^{-1}(u)},\qquad
 \Psi(t)=\begin{cases}t\log(e+t),&p\ge1,\\t^r,&0<p<1\end{cases}\quad(t\ge0).
\]
This inverse-function ratio controls the embedding into the critical class for \Propref{prop:upper}. The two-level tests and the fixed-kernel assertion of \Propref{prop:lower} give the matching bound and the converse, respectively.
Fix $u\ge1$ and take $G\subseteq\Sph^{md-1}$ of measure $1/u$. Since $\int_{\Sph^{md-1}}\Phi(\one_G/c)\dd\nu=\Phi(1/c)/u$,
\[
 \norm{\one_G}_{\Phi(L)}=\frac1{\Phi^{-1}(u)}\qquad\text{and}\qquad \frac{\norm{\one_G}_{L^r(\log L)^{A_*}}}{\norm{\one_G}_{\Phi(L)}}
 =\frac{\Phi^{-1}(u)}{\Psi^{-1}(u)} .
\]
\smallskip
\noindent\textit{The upper bound and the growth condition.}
For $B_\Phi<\infty$ and $u=\max(1,\Phi(t))$, $t\ge0$, we have $t\le\Phi^{-1}(u)\le B_\Phi\Psi^{-1}(u).$ Thus $\Psi(t/B_\Phi)\le1+\Phi(t)$. For $\norm{\Omega}_{\Phi(L)}\le1$, convexity and the Luxemburg normalization give
\begin{align*}
 \int_{\Sph^{md-1}}\Psi\!\left(\frac{|\Omega(\theta)|}{2B_\Phi}\right)\dd\nu(\theta)
 &\le\frac12\int_{\Sph^{md-1}}\Psi\!\left(\frac{|\Omega(\theta)|}{B_\Phi}\right)\dd\nu(\theta)\\
 &\le\frac12\int_{\Sph^{md-1}}\big(1+\Phi(|\Omega(\theta)|)\big)\dd\nu(\theta)\le1.
\end{align*}
Hence $\|\Omega\|_{\Psi(L)}\le2B_\Phi$, and \Propref{prop:upper} gives the upper bound in \eqref{eq:two}.

To identify the growth condition, take $u=\Phi(t)\ge1$: $\Phi(t)\ge\Psi(t/B_\Phi)\gtrsim_{\vec p,B_\Phi}\Psi(t)$ for all sufficiently large $t$. Here we used \eqref{eq:ratio}. Conversely, for $\Phi(t)\ge c\Psi(t)$ on $[t_0,\infty)$ with $0<c\le1$, convexity gives $\Psi(ct)\le c\Psi(t)\le\Phi(t)\qquad(t\ge t_0).$ Taking $t=\Phi^{-1}(u)$ yields
\[
 \frac{\Phi^{-1}(u)}{\Psi^{-1}(u)}\le c^{-1}\qquad\big(u\ge\max(1,\Phi(t_0))\big).
\]
Since both inverses are positive and continuous for $u>0$, the ratio is bounded on the remaining compact interval of $u\ge1$. This proves the equivalence.

\smallskip
\noindent\textit{The lower bound and necessity.}
In \PropPart{prop:lower}{i} take $u\ge1$ and $b=\Phi^{-1}(u)$. Then
\[
 \int_{\Sph^{md-1}}\Phi(|\Omega_u|)\dd\nu\le1,\qquad
 W_T(\Omega_u;\vec p)\gtrsim_{m,d}\frac{\Phi^{-1}(u)}{\Psi^{-1}(u)}
 \begin{cases}p,&p\ge1,\\1,&p<1,\end{cases}
\]
where $\Psi^{-1}(u)\eqsim u/\log(e+u)$ if $p\ge1$ and $\Psi^{-1}(u)=u^{1/r}$ otherwise. Take the supremum over $u\ge1$ and use \eqref{eq:order}. If $B_\Phi=\infty$, \PropPart{prop:lower}{ii} gives a fixed kernel with $W_T(\Omega_X;\vec p)=\infty$. This proves \Thmref{th:orlicz}.
\end{proof}

\begin{proof}[Proof of \Remref{rem:joint}]
For \eqref{eq:joint}, specialize \Thmref{th:orlicz} to power functions when $p\ge1$. For $p<1$, the maximal estimate in \Propref{prop:upper} and the two-level and bounded-kernel tests in \Propref{prop:lower} track both the angular and spatial exponents.
For $p\ge1$ and $1<q<\infty$, taking $\Phi(t)=t^q$ in \eqref{eq:two} gives
\[
 \sup_{\substack{\norm{\Omega}_{L^q}\le1\\ \int_{\Sph^{md-1}}\Omega\dd\nu=0}}
 \norm{L_\Omega}_{\prod_{i=1}^m L^{p_i}(\R^d)\to L^{p,\infty}(\R^d)}
 \eqsim_{m,d} p\sup_{u\ge1}u^{-1/q'}\log(e+u)
 \eqsim_{m,d} p q'.
\]
Indeed, with $u=e^v$ the supremum is comparable to $\sup_{v\ge0}(1+v)e^{-v/q'}$, attained at $v=q'-1$.
If $p\ge1$ and $q=\infty$, then $1\le p_2'\le2$ since $2/p_2\le1/p\le1$. Hence $p+p_2'\eqsim p=pq'$ in \eqref{eq:bounded}.

Suppose $0<p<1$ and $r\le q\le\infty$. Assume \eqref{eq:kernel} and $\norm{\Omega}_q\le1$. By \eqref{eq:r}, $1<r\le p_2'$ since $p<1$ and $j-s_j\ge(j-1)/p_2'$ for $j\ge2$. To minimize $\max(b,b')$ in \eqref{eq:maxaux}, choose the point of $[r,q]$ closest to $2$, namely $b\coloneqq\min\{q,\max(2,r)\}$. Then $r\le b\le q$, $\norm{\Omega}_b\le\norm{\Omega}_q\le1$, and
\[
 \max(b,b')=
 \begin{cases}
 q',& q<2,\\
 \max(2,r)\le 2p_2',&q\ge2 .
 \end{cases}
\]
By \Propref{prop:upper} this bounds the weak norm of $\TT$ by $C_{m,d}(p_2'+q')$. Apply \eqref{eq:order} for the other two operators.

For the reverse inequality, \PropPart{prop:lower}{iii} gives $\|\Omega_0\|_q\le1,\qquad W_T(\Omega_0;\vec p)\gtrsim_{m,d}p_2'.$ For finite $q$, take $u=e^{q'}$, $b=u^{1/q}$ in \PropPart{prop:lower}{i}. Since $\|\Omega_u\|_q^q\le b^q/u=1$, $W_T(\Omega_u;\vec p)\gtrsim_{m,d}u^{-1/q'}\log(e+u)\ge e^{-1}q'.$ For finite $q$, both tests belong to the same unit ball in $L^q(\Sph^{md-1})$. The supremum over that ball is at least a constant times $\max(p_2',q')\ge(p_2'+q')/2$. For $q=\infty$ the bounded kernel alone suffices since $q'=1\le p_2'$. Applying \eqref{eq:order} on test functions proves the matching lower bound for all three operators in \eqref{eq:joint}.

To distinguish the two rates in \eqref{eq:joint}, let $P>1$. With $p_1=\cdots=p_m=mP$ and $q=P'$, we have $p=q'=P$. Thus the best constant has order $P^2$, whereas $p+q'=2P$.

With $p_1=1$, $p_2=\cdots=p_m=P$ and $q=P'$, we have $p<1$ and $q=r$. Here $q'=P$ tends to infinity while $p_2'$ tends to one. Conversely, if $q=\infty$, $p_1=p_2=1+\delta$ with $0<\delta<1$ and $p_i=\infty$ for $3\le i\le m$, then $q'=1$ and \eqref{eq:bounded} gives growth of order $\delta^{-1}$ for the same kernel $\Omega_0$ throughout.
These examples establish the final sharpness assertions in \Remref{rem:joint}.
\end{proof}

\subsection{\texorpdfstring{Proofs of \Thmref{th:conv} and \Corref{cor:pvmax}}{Proofs of Theorem \ref*{th:conv} and Corollary \ref*{cor:pvmax}}}\label{sec:pointwise}
We first prove convergence for the class and its failure outside the admissible range. The equivalences in \Corref{cor:pvmax} will then follow from this criterion and the weak-type characterizations.
\begin{proof}[Proof of \Thmref{th:conv}]
We use \Propref{prop:upper} for absolute convergence of the exterior integral and the independent two-radius limit, together with the critical embeddings established above. Part (ii) of \Propref{prop:lower} gives divergence for a fixed kernel along any prescribed sequence outside the admissible range.
For part (i), apply \Propref{prop:upper} with $\Omega\in L\log L$ when $p\ge1$ and with $b=r$ when $p<1$. In particular, there is a common set of full measure on which
\[
 \int_{\{\vec y\in\R^{md}:\,|\vec y|>\epsilon\}}|K_\Omega(\vec y)|\prod_{i=1}^m|f_i(x-y_i)|\dd\vec y<\infty\qquad(\epsilon>0)
\]
and the joint limit in \eqref{eq:limits} holds. Its maximal estimate and \eqref{eq:order} give the weak-type estimates in \Remref{rem:threshold}.

For $p_2>1$, under the conditions in (ii) or (iii), \eqref{eq:criticalembedding} or the proof of \Thmref{th:orlicz}, followed by \Propref{prop:upper}, gives
\[
 \Omega\in L^1\cap X\Longrightarrow\Omega\in\Psi(L)\Longrightarrow\eqref{eq:limits}.
\]
In particular, for every prescribed sequence of radii the annular integrals converge absolutely and
\[
 \sup_{n\ge1}|T_{\Omega,\epsilon_n,R_n}(\vec f)(x)|\le\TT(\vec f)(x)<\infty\qquad\text{for a.e. }x\in\R^d.
\]
Conversely, if the condition in (ii) or (iii) fails, or $p_2=1$, \PropPart{prop:lower}{ii} gives a fixed $\Omega_X$ and $\vec f\in\prod_{i=1}^m L^{p_i}(\R^d)$ with absolutely convergent finite annular integrals and
\[
 \limsup_{n\to\infty}|T_{\Omega_X,\epsilon_n,R_n}(\vec f)(x)|=\infty\qquad\text{for a.e. }x\in\R^d.
\]
The sequence of radii was arbitrary, but it was fixed before the tuple $\vec f$ was chosen. This gives the converse in \Thmref{th:conv}, including failure of a.e. boundedness along the prescribed sequence.
\end{proof}

\begin{proof}[Proof of \Corref{cor:pvmax}]
For $p_2>1$, \Thmref{th:conv} makes convergence for the class equivalent to \eqref{eq:iff} or $B_\Phi<\infty$, and \Thmref{th:main} or \Thmref{th:orlicz} gives the equivalent uniform estimate \eqref{eq:weak} for $\TT$. Homogeneity extends it from the unit ball to each nonzero kernel. This is equivalent to \eqref{eq:limits}.

Fix $\Omega_X$ from \PropPart{prop:lower}{ii} before choosing $\vec p$ or the radii. In the admissible range \ThmPart{th:conv}{i} gives absolute convergence of the exterior integral for every $\epsilon>0$ and bounded truncations a.e. Outside it, \PropPart{prop:lower}{ii} supplies a tuple with truncations unbounded a.e. This proves \Corref{cor:pvmax}.
\end{proof}

\subsection{\texorpdfstring{Proof of \Corref{cor:rate}}{Proof of Corollary \ref*{cor:rate}}}\label{sec:rateproof}
\begin{proof}
We use the critical embedding in the proof of \Thmref{th:main}, the maximal bound \eqref{eq:maxaux} and the tests in \PropPart{prop:lower}{i} to express the best constant by a scalar supremum. Evaluating it as $q\downarrow r$ gives the rate in \Corref{cor:rate}, including the factor $p$ when $r=1$.
For $t\ge0$ set $F(t)\coloneqq t^q[\log(e+t)]^A$ and $U(t)\coloneqq\max\{1,F(t)\}$. Recall the modular defining the finite Zygmund class:
\[
 \rho_{q,A}(\Omega)=\int_{\Sph^{md-1}} F(|\Omega(\theta)|)\dd\nu(\theta).
\]
Define
\[
 B\coloneqq\sup_{t\ge1}\frac{t}{\Psi^{-1}(U(t))},\qquad u_A\coloneqq U(1)=\max\{1,[\log(e+1)]^A\}.
\]
Since $q>r$, the ratio tends to zero as $t\to\infty$, and $0<B<\infty$. By the definition of $B$ and convexity of $\Psi$, $\Psi(t/B)\le U(t)\quad(t\ge1),\qquad B\ge\frac1{\Psi^{-1}(u_A)}\ge\frac1{u_A\Psi^{-1}(1)}.$ Consequently, $\Psi(t/(u_AB))\le1$ for $0\le t\le1$ and $\Psi(t/(u_AB))\le U(t)$ for $t\ge1$. If $\rho_{q,A}(\Omega)\le1$, then
\[
 \int_{\Sph^{md-1}}\Psi\left(\frac{|\Omega(\theta)|}{2u_AB}\right)\dd\nu(\theta)
 \le\frac12\int_{\Sph^{md-1}}(1+F(|\Omega(\theta)|))\dd\nu(\theta)\le1.
\]
Apply \eqref{eq:maxaux} with $b=r$ when $p<1$. For the reverse inequality take $u=U(t)$ and $b=t$ in \PropPart{prop:lower}{i}, with $t\ge1$. Then
\[
 \rho_{q,A}(\Omega_u)\le F(t)/U(t)\le1,\qquad
 W_T(\Omega_u;\vec p)\gtrsim_{m,d}\frac{t}{\Psi^{-1}(U(t))}
 \begin{cases}p,&p\ge1,\\1,&p<1.\end{cases}
\]
By \eqref{eq:order} and the normalization in \Subsecref{sub:notation}, the same two-sided comparison holds for all three operators:
\begin{equation*}
 \sup_{\substack{\norm{\Omega}_{L^q(\log L)^A}\le1\\ \int_{\Sph^{md-1}}\Omega\dd\nu=0}}
 \norm{L_\Omega}_{\prod_{i=1}^mL^{p_i}(\R^d)\to L^{p,\infty}(\R^d)}
 \eqsim\begin{cases}pB,&p\ge1,\\B,&p<1,\end{cases}
\end{equation*}
with constants depending only on $m,d,A$ if $p\ge1$ and on $m,d,\vec p,A$ otherwise. The lower tests are real, even and block-permutation-invariant. The argument applies directly to $F(t)=t^q[\log(e+t)]^A$, including its nonmonotone cases.

For $r<q\le r+1$ write $t=e^v$, $v\ge0$. Uniformly in this range,
\[
 U(e^v)\eqsim_A e^{qv}(1+v)^A\qquad\text{and}\qquad \log(e+U(e^v))\eqsim_{r,A}1+v.
\]
Indeed, $qv+A\log(1+v)\ge v/2$ for sufficiently large $v$, uniformly for $q\ge1$. On the remaining compact interval the two comparisons hold with constants depending only on $r,A$. Using $\Psi^{-1}(u)\eqsim u/\log(e+u)$ for $p\ge1$ and $\Psi^{-1}(u)=u^{1/r}$ for $p<1$, we obtain
\[
 B\eqsim_{r,A}\sup_{v\ge0}e^{-\alpha v}(1+v)^\gamma,
 \qquad \alpha\coloneqq(q-r)/r,\quad\text{and}\quad \gamma\coloneqq(A_*-A)/r.
\]
For $\alpha>0$ let $g(v)\coloneqq e^{-\alpha v}(1+v)^\gamma$ for $v\ge0$. Then
\[
 \frac{g'(v)}{g(v)}=-\alpha+\frac{\gamma}{1+v},\qquad
 v_{\max}=\begin{cases}0,&\gamma\le\alpha,\\ \gamma/\alpha-1,&\gamma>\alpha.\end{cases}
\]
Consequently, for $0<\alpha\le1/r$,
\begin{align*}
 \sup_{v\ge0}g(v)&=\begin{cases}1,&\gamma\le\alpha,\\ e^{\alpha-\gamma}(\gamma/\alpha)^\gamma,&\gamma>\alpha,\end{cases}\\
 &\eqsim_{r,A}(1+1/(q-r))^{\gamma_+}.
\end{align*}
For $q\ge r+1$, $U(t)$ is nondecreasing in $q$ for $t\ge1$. Writing $B(q)$ to indicate the dependence on $q$, we have $0<1/\Psi^{-1}(u_A)\le B(q)\le B(r+1)\lesssim_{r,A}1.$  This proves \Corref{cor:rate}, including the uniform factor $p$ when $r=1$.
\end{proof}

The deductions of the main results are now reduced to \Propref{prop:bad}--\Propref{prop:lower}, proved in the next four sections.

\begingroup
\section{\texorpdfstring{Proof of \Propref{prop:bad}}{Proof of Proposition 2.1}}\label{sec:bad}
To prove \Propref{prop:bad}, we separate complete dyadic shells from the at most eight shells cut by the two truncation radii. The latter are estimated directly, while the complete shells require a common dilation estimate and a sampling estimate:
\[
 \Lemref{dil:sample}\Longrightarrow\Lemref{prop:dilation}\Longrightarrow\Lemref{lem:complete}\Longrightarrow\Propref{prop:bad}.
\]
The sampling estimate supplies the high-frequency gain in \eqref{eq:dilation}. The dilation estimate is used in the signed sums of bad functions to obtain \eqref{bad:completelevel}, which we then combine with the boundary bounds to recover \eqref{bad:conclusion} for the original truncations.

With $\Gamma$ and $I_0$ as in \Subsecref{sec:aux}, choose $0\le\beta_0\in C_c^\infty((1/2,2))$ with $\sum_{k\in\Z}\beta_0(2^{-k}t)=1$ for $t>0$. Set $\beta(t)\coloneqq\int_{I_0}\Gamma(\rho)\beta_0(t/\rho)\dd\rho$. Then $\supp\beta\subseteq(1/4,4)$ and
\[
 \sum_{k\in\Z}\beta(2^{-k}t)
 =\int_{I_0}\Gamma(\rho)\sum_{k\in\Z}\beta_0(2^{-k}t/\rho)\dd\rho
 =\int_{I_0}\Gamma(\rho)\dd\rho=1 \qquad(t>0).
\]
For arbitrary $F\in L^1(\Sph^{md-1},\dd\nu)$, define $K_F$ as in \eqref{eq:homogeneous} and write
\begin{equation}\label{eq:Sk}
 S_k^F(\vec f)(x)\coloneqq \int_{\R^{md}}K_F(\vec y)\beta(2^{-k}|\vec y|)\prod_{i=1}^m f_i(x-y_i)\dd \vec y .
\end{equation}
The dilation average gives the representation
\begin{equation}\label{eq:rho}
 S_k^F(\vec f)(x)=\int_{1/2}^2\Gamma(\rho)\int_{\R^{md}}
 K_F(\vec v)\beta_0(|\vec v|)\prod_{i=1}^m f_i(x-2^k\rho v_i)\dd \vec v\dd\rho .
\end{equation}
Expanding $\beta$ in \eqref{eq:Sk} and setting $\vec y=2^k\rho\vec v$ gives \eqref{eq:rho}, since $K_F(2^k\rho\vec v)(2^k\rho)^{md}=K_F(\vec v)$.
If $f_1,\ldots,f_m$ are bounded, the integrals in \eqref{eq:Sk} and \eqref{eq:rho} converge absolutely. We also need the case $f_1=b_Q\in L^1(\R^d)$. For bounded $h,f_2,\ldots,f_m$, Tonelli's theorem and translation invariance give
\[
 \int_{\R^d}|h(x)|S_k^{|F|}(|b_Q|,|f_2|,\ldots,|f_m|)(x)\dd x
 \le |\Sph^{md-1}|\|F\|_1\|h\|_\infty\|b_Q\|_1
 \left(\int_{1/4}^4\beta(t)\frac{\dd t}{t}\right)\prod_{i=2}^m\|f_i\|_\infty .
\]
Define the maximum over complete shells by
\begin{equation}\label{bad:max}
 \mathcal S_F(b,\vec g)(x)\coloneqq
 \sup_I\left|\sum_{k\in I}S_k^F(b,\vec g)(x)\right|,
\end{equation}
where $I$ ranges over finite integer intervals (the empty interval is allowed with sum zero).
Under the hypotheses of \Propref{prop:bad}, fix $C_*\coloneqq21+4\sqrt d$. Recall the powered Hardy--Littlewood maximal function and the distribution set:
\[
 M_t h(x)=(M(|h|^t)(x))^{1/t}\quad(1\le t<\infty),\qquad
 D_\lambda(U)=\{x\in\R^d:|U(x)|>\lambda\}\quad(\lambda>0).
\]
In case \eqref{bad:power} set
\[
 G\coloneqq\left(\bigcup_{Q\in\mathcal Q} C_*Q\right)^c
 \cap\bigcap_{i=2}^m\{x\in\R^d:M_{q'}g_i(x)\le1\}.
\]
Under \eqref{bad:log} take $G=(\bigcup_{Q\in\mathcal Q}C_*Q)^c$.
In either case $|G^c|\lesssim1$. Indeed, $\sum_{Q\in \mathcal Q}|C_*Q|\le C_*^d$.
For $q'\le r_i<\infty$, Jensen's inequality and the weak $(1,1)$
estimate for $M$ give
\[
 |D_1(M_{q'}g_i)|\le |D_1(M_{r_i}g_i)|
 \lesssim\int_{\R^d}|g_i(x)|^{r_i}\dd x\le1.
\]
For $r_i=\infty$ we have $|g_i|\le1$ a.e.

To apply cancellation to the partial shells, write
\begin{equation}\label{bad:split}
 \mu_Q\coloneqq F_Q/|Q|,\qquad
 u_Q\coloneqq|b_Q|-\mu_Q\one_Q,\qquad
 \int_Q u_Q(z)\dd z=0,\qquad\text{and}\qquad\|u_Q\|_1\le2F_Q .
\end{equation}

\begin{lemma}\label{lem:complete}
Assume the hypotheses of \Propref{prop:bad}. If $\mathcal Q$ is finite and all $g_i$ are bounded, then
\begin{equation}\label{bad:completelevel}
 |D_H(\mathcal S_F(b,\vec g))|\lesssim1 .
\end{equation}
The implicit constant has the same dependence as in \Propref{prop:bad}.
\end{lemma}

In the next lemma the cubes and bad functions satisfy the assumptions in \Subsecref{sec:aux}, but $\Lambda$ need not be at most one. The integer $l$ measures the ratio of the dilation scale to the side length of a bad cube.
\begin{lemma}\label{prop:dilation}\label{lem:dilation}
Let $1\le n\le m$ and let $B\in L^2(\R^{nd})$ be supported in $\{\vec v=(v_1,\ldots,v_n)\in\R^{nd}:|\vec v|\le C_1\}$, where $C_1\ge1$. Suppose $G_i\in L^2(\R^d)$ for $1\le i\le n$. If $n\ge2$, assume also $\|G_i\|_\infty\le1$ for $1\le i\le n$. For $k\in\Z$ set
\[
 \mathcal A_k(z)\coloneqq\int_{I_0}\Gamma(\rho)
 \int_{\R^{nd}}B(\vec v)\prod_{i=1}^n G_i(z+2^k\rho v_i)\dd\vec v\dd\rho .
\]
If $l\ge0$ is an integer and $k(Q)\coloneqq l+\log_2\ell(Q)$, then
\begin{equation}\label{eq:dilation}
 \sum_{Q\in\mathcal Q}\left|\int_Q b_Q(z)\mathcal A_{k(Q)}(z)\dd z\right|
 \lesssim 2^{-l/8}\Lambda^{1/2}\|B\|_2\sum_{i=1}^n\|G_i\|_2 .
\end{equation}
The implicit constant depends only on $m,d,C_0,C_1$, and $\Gamma$.
\end{lemma}
\begin{lemma}\label{dil:sample}
Let $j\ge1$ be an integer, $2^{-j}\le H\le1$, and let $\mu$ be a positive
measure on $\R^d$ with $\mu(B(x,H))\le C_2H^d$ for every $x\in\R^d$.
Let $A,g\in L^2(\R^d)$ satisfy
\[
 \supp A\subseteq\{v:|v|\le C_1\}\quad\text{and}\quad
 \supp\widehat g\subseteq V_j\coloneqq\{\xi:2^j\le|\xi|\le2^{j+2}\}.
\]
For $U_j\coloneqq\{\xi:2^{j-1}\le|\xi|\le2^{j+3}\}$ define
\[
 E_j(A)\coloneqq\int_{\R^d}\frac{|\widehat A(\zeta)|^2}
 {(1+\operatorname{dist}(\zeta,U_j))^{d+2}}\dd\zeta .
\]
Then $\sum_{j=1}^{\infty}E_j(A)\lesssim\|A\|_2^2$ and
\begin{equation}\label{dil:samplebound}
 \int_{I_0}\int_{\R^d}\left|\int_{\R^d}A(v)g(w+\rho v)\dd v\right|^2
 \dd\mu(w)\dd\rho\lesssim C_2 H E_j(A)\|g\|_2^2 .
\end{equation}
The implicit constants depend only on $d$ and $C_1$.
\end{lemma}

\subsection{\texorpdfstring{Proof of \Propref{prop:bad}}{Proof of Proposition \ref*{prop:bad}}}\label{bad:shells}
\begin{proof}
We deduce \eqref{bad:conclusion} from the complete-shell bound \eqref{bad:completelevel} in \Lemref{lem:complete}. The two boundary contributions are controlled separately using the radial estimate \eqref{bad:radial}, and the finite-family reduction is removed at the end by absolute integrability on each fixed annulus.
First let $\mathcal Q$ be finite and $g_i\in L^\infty$ ($2\le i\le m$). For $0<u<v<\infty$ set
$I(u,v)\coloneqq\{k\in\Z:[2^{k-2},2^{k+2}]\subseteq[u,v]\}$.
The set $I(u,v)$ is an integer interval, possibly empty. If the support of $\beta(2^{-k}\,\cdot)$ meets $(u,v)$ but $k\notin I(u,v)$, then at least one of $u,v$ lies in $(2^{k-2},2^{k+2})$. Hence there are at most four such indices for each endpoint. Since $\beta\ge0$,
\begin{equation}\label{bad:radial}
 T_F^{**}(b,\vec g)\le\mathcal S_F(b,\vec g)
 +8\sup_{k\in\Z}S_k^{|F|}\left(\sum_{Q\in \mathcal Q}|b_Q|,|\vec g|\right).
\end{equation}
To recover cancellation use \eqref{bad:split},
\[
 |b_Q|=u_Q+\mu_Q\one_Q,\qquad \int_Q u_Q(z)\dd z=0,\qquad c_0\coloneqq\sum_{Q\in\mathcal Q}\mu_Q\one_Q.
\]
Taking $I=\{k\}$ in \eqref{bad:max} gives
\begin{equation}\label{bad:partial}
 \sup_{k\in\Z}S_k^{|F|}\left(\sum_{Q\in \mathcal Q}|b_Q|,|\vec g|\right)
 \le \mathcal S_{|F|}\left(\sum_{Q\in \mathcal Q} u_Q,|\vec g|\right)
    +\sup_{k\in\Z} S_k^{|F|}(c_0,|\vec g|).
\end{equation}
Apply \Lemref{lem:complete} to the first term, since $u_Q$ has mean zero and $\|u_Q\|_1\le2C_0|Q|$. The lemma applies to the kernel $|F|$. For the second term, $0\le c_0\le C_0$. Under \eqref{bad:power}, H\"older's inequality with $R=2^k$ gives, for $x\in G$,
\[
 S_k^{|F|}(c_0,|\vec g|)(x) \lesssim \|F\|_q \left(R^{-md}\int_{\{\vec y\in\R^{md}:|\vec y|\le4R\}}\prod_{i=2}^m|g_i(x-y_i)|^{q'}\dd \vec y\right)^{1/q'} \lesssim \|F\|_q\prod_{i=2}^mM_{q'}g_i(x)\le1 .
\]
Under \eqref{bad:log} we have
$S_k^{|F|}(c_0,|\vec g|)\lesssim\|F\|_1\prod_{i=2}^m\|g_i\|_\infty\le1$.
For sufficiently large $C$, \eqref{bad:radial} and \eqref{bad:partial} now give
\[
 D_{CH}(T_F^{**}(b,\vec g))
 \subseteq G^c\cup D_H(\mathcal S_F(b,\vec g))
 \cup D_H\left(\mathcal S_{|F|}\left(\sum_{Q\in \mathcal Q} u_Q,|\vec g|\right)\right).
\]
Applying \Lemref{lem:complete} to both maxima proves \eqref{bad:conclusion} for finite $\mathcal Q$ and bounded $g_i$.

\noindent\textit{Removing the finiteness and boundedness assumptions.}
For a common exceptional set, use the dyadic annuli $\mathfrak A_R\coloneqq\{\vec y\in\R^{md}:R<|\vec y|<2R\}$, $R\in2^\Z$. Under \eqref{bad:power}, set $z=x-y_1$. Polar coordinates and $q'\le r_i$ give
\begin{align*}
 \|K_F\|_{L^q(\mathfrak A_R)}^q
 &=|\Sph^{md-1}|\|F\|_q^q\int_R^{2R}\rho^{-md(q-1)-1}\dd\rho\\
 &\le |\Sph^{md-1}|(\log2)\|F\|_q^q R^{-md(q-1)},\\
 \|g_i(z+y_1-\cdot)\|_{L^{q'}(B(0,2R))}
 &\le |B(0,2R)|^{1/q'-1/r_i}\|g_i\|_{r_i} .
\end{align*}
At fixed $z$, H\"older's inequality gives
\[
 \int_{\mathfrak A_R}|K_F(\vec y)|\prod_{i=2}^m|g_i(z+y_1-y_i)|\dd\vec y
 \lesssim\|F\|_q R^{-d\sum_{i=2}^m1/r_i}\prod_{i=2}^m\|g_i\|_{r_i} .
\]
Here $-md/q'+d/q'+d\sum_{i=2}^m(1/q'-1/r_i)=-d\sum_{i=2}^m1/r_i$. Integrating against $|b(z)|\dd z$ on $\R^d$ yields
\begin{equation}\label{bad:absolute}
 \int_{\R^d}\int_{\mathfrak A_R}|K_F(\vec y)b(x-y_1)| \prod_{i=2}^m|g_i(x-y_i)|\dd \vec y\dd x \lesssim \|b\|_1\|F\|_q R^{-d\sum_{i=2}^m1/r_i} \prod_{i=2}^m\|g_i\|_{r_i}.
\end{equation}
Under \eqref{bad:log} the same integral is bounded by
$C\|b\|_1\|F\|_1\prod_{i=2}^m\|g_i\|_\infty$.
Choose finite subfamilies $\mathcal Q_n\uparrow\mathcal Q$ and set
\[
 b^{(n)}\coloneqq\sum_{Q\in\mathcal Q_n} b_Q\quad\text{and}\quad
 g_i^{(n)}(z)\coloneqq g_i(z)\one_{\{|g_i(z)|\le n\}}
 \quad(2\le i\le m).
\]
Disjointness gives $|b^{(n)}|\le|b|$. Also $|g_i^{(n)}|\le|g_i|$ even if $r_i=\infty$. By \eqref{bad:absolute} or its counterpart under \eqref{bad:log}, outside a single null set in $\R^d$ we have
\[
 \int_{\mathfrak A_{2^k}} |K_F(\vec y)b(x-y_1)|
 \prod_{i=2}^m|g_i(x-y_i)|\dd \vec y<\infty
 \qquad\text{for every }k\in\Z .
\]
Outside this one null set, every finite annulus is covered, up to radial boundaries of Lebesgue measure zero, by finitely many dyadic annuli. For each such $x$ the corresponding integrable majorant gives, for every $0<u<v<\infty$,
\[
 T_{F,u,v}(b^{(n)},\vec g^{(n)})(x)
 \longrightarrow T_{F,u,v}(b,\vec g)(x).
\]
Taking the supremum over $0<u<v<\infty$ on the common set gives
\begin{equation}\label{bad:limit}
 T_F^{**}(b,\vec g)(x)
 \le\liminf_{n\to\infty}T_F^{**}(b^{(n)},\vec g^{(n)})(x).
\end{equation}
Continuity in the radii gives measurability. By \eqref{bad:limit} and Fatou's lemma,
\[
 |D_{CH}(T_F^{**}(b,\vec g))|
 \le\liminf_{n\to\infty}|D_{CH}(T_F^{**}(b^{(n)},\vec g^{(n)}))|\le C .
\]
This proves \eqref{bad:conclusion} and hence \Propref{prop:bad}.
\end{proof}

\subsection{\texorpdfstring{Proof of \Lemref{lem:complete}}{Proof of Lemma \ref*{lem:complete}}}\label{bad:trunc}\label{bad:bounded}
\begin{proof}
To prove \eqref{bad:completelevel}, we split each relative scale into angular and function tails and a bounded part. The tails are estimated in \eqref{bad:errors}, the bounded part uses \Lemref{prop:dilation} through \eqref{bad:sign}, and the depth ordering in \eqref{bad:ordered} handles the supremum over integer intervals. We seek a set $G_0\subseteq G$ independent of $E$, with $|G_0^c|\lesssim1$, such that
\begin{equation}\label{bad:goal}
 \int_E\mathcal S_F(b,\vec g)(x)\dd x\lesssim H+|E|^{1/2}
 \qquad(E\subseteq G_0\;\text{and}\;1\le |E|<\infty).
\end{equation}
To apply \Lemref{prop:dilation}, set $z=x-2^k\rho v_1$ and $\vec t=\mathcal L\vec v\coloneqq(v_1,v_1-v_2,\ldots,v_1-v_m)$. Then $\mathcal L^2=\operatorname{Id}$, $|\det\mathcal L|=1$, and $x=z+2^k\rho t_1\quad\text{and}\quad x-2^k\rho v_i=z+2^k\rho t_i\quad(2\le i\le m).$ Taking $G_1=h$, $G_i=f_i$ for $2\le i\le m$, and $B(\vec t)=K_F(\mathcal L\vec t)\beta_0(|\mathcal L\vec t|)$ in the formula for $\mathcal A_k$, we obtain
\begin{equation}\label{eq:pairing}
 \int_{\R^d}h(x)S_k^F(b_Q,f_2,\ldots,f_m)(x)\dd x
 =\int_Q b_Q(z)\mathcal A_k(z)\dd z .
\end{equation}
For bounded $G_i$, Fubini in \eqref{eq:pairing} is justified by $\|B\|_{L^1(\R^{md})}\|b_Q\|_1\prod_{i=1}^m\|G_i\|_\infty<\infty$. The change $x=z+2^k\rho t_1$ has Jacobian one for fixed $\vec t,\rho$. If $F\in L^2(\Sph^{md-1},\dd\nu)$, polar coordinates give
\[
 \|B\|_2^2=|\Sph^{md-1}|\|F\|_2^2\int_{1/2}^2\beta_0(r)^2\,\frac{\dd r}{r^{md+1}}.
\]
Since $\mathcal L$ is invertible, $B$ has bounded support. In \eqref{bad:sign} we truncate $F$ and localize the $G_i$ before applying \eqref{eq:dilation} with $n=m$.

If $x\in G$, $x-y_1\in Q$, and $\beta(2^{-k}|\vec y|)\ne0$, then $4\ell(Q)<(C_*-1)\ell(Q)/2\le |y_1|\le |\vec y|<4\cdot2^k .$ Hence $2^k=2^l\ell(Q)$ for an integer $l>0$. Including the zero term at $l=0$, write
$k(Q)\coloneqq l+\log_2\ell(Q) ,\quad R_Q\coloneqq 2^{k(Q)}=2^l\ell(Q)$.
For every finite integer interval $I$ we have on $G$
\begin{equation}\label{bad:group}
 \sum_{k\in I} S_k^F(b,\vec g)
 =\sum_{l=0}^{\infty}\sum_{\substack{Q\in\mathcal Q\\ k(Q)\in I}} S_{k(Q)}^F(b_Q,\vec g).
\end{equation}
To retain the gain $2^{-l/8}$ in \eqref{eq:dilation}, take $\sigma_0\coloneqq1/128,\qquad \kappa\coloneqq\frac{\sigma_0}{4(m-1)}, \quad\text{and}\quad \eta\coloneqq\sigma_0+(m-1)\kappa<1/64.$ Set $F_l\coloneqq F\one_{\{|F|\le2^{\sigma_0 l}\}}$ and, for $2\le i\le m$, define
\begin{equation}\label{bad:cut}
 L_l\coloneqq
 \begin{cases}
  2^{\kappa l/q'}&\text{under \eqref{bad:power}},\\
  1&\text{under \eqref{bad:log}},
 \end{cases}
 \qquad\text{and}\qquad g_{i,l}\coloneqq g_i\one_{\{|g_i|\le L_l\}}.
\end{equation}
Under \eqref{bad:power} the threshold for $|g_i|^{q'/2}$ is $2^{\kappa l/2}$. Under \eqref{bad:log} we have $g_{i,l}=g_i$ a.e. In either case $\|F_l\|_\infty L_l^{m-1}\le2^{\eta l}$. For fixed $l$ set $\vec g_l\coloneqq(g_{2,l},\ldots,g_{m,l})$ and $W_Q\coloneqq S_{k(Q)}^{F_l}(b_Q,\vec g_l)$. We claim that
\begin{equation}\label{bad:errors}
 \sum_{l=0}^{\infty}\sum_{Q\in\mathcal Q}
 \int_G\left|S_{k(Q)}^F(b_Q,\vec g)(x)-W_Q(x)\right|\dd x\lesssim H .
\end{equation}
Since we sum the absolute errors, the bound is independent of the choice of $I$ in \eqref{bad:group}, even when $I$ varies with $x$.

Assume \eqref{bad:power}. At $r_j=q'$ retain the tail in the integral and use \eqref{bad:split}.

For $U\ge0$ on $\Sph^{md-1}$ and $\vec h=(h_2,\ldots,h_m)$ with $h_i\ge0$ on $\R^d$, set
\begin{equation}\label{bad:Il}
 I_l(U,\vec h)\coloneqq
 \sum_{Q\in\mathcal Q}\int_G\int_{\R^{md}}
 \beta(|\vec y|/R_Q)|b_Q(x-y_1)|U(\vec y/|\vec y|)
 \prod_{i=2}^m h_i(x-y_i)\frac{\dd \vec y}{|\vec y|^{md}}\dd x .
\end{equation}
Write $\vec 1\coloneqq(1,\ldots,1)$ and $|\vec g|\coloneqq(|g_2|,\ldots,|g_m|)$.
We shall use the two bounds
\begin{equation}\label{bad:crude}
 I_l(|F|^q,\vec 1)\lesssim1\quad\text{and}\quad
 I_l(1,(|g_i|^{q'})_{i=2}^m)\lesssim1 .
\end{equation}
For the first bound, Tonelli's theorem and polar coordinates give
\[
 I_l(|F|^q,\vec 1)
 \le |\Sph^{md-1}|\sum_{Q\in \mathcal Q} F_Q\,\|F\|_q^q\int_{1/4}^4\beta(t)\frac{\dd t}{t}
 \lesssim1,
\]
where $|\Sph^{md-1}|$ is the surface area of the sphere. For the second, $M_{q'}g_i(x)\le1$ on $G$ and $R_Q/4\le|\vec y|\le4R_Q$ on the shell yield
\begin{align*}
 I_l(1,(|g_i|^{q'})_{i=2}^m)
 &\lesssim\sum_{Q\in\mathcal Q} R_Q^{-md}\int_G\int_{B(0,4R_Q)}|b_Q(x-y_1)|\dd y_1\\
 &\qquad\times\prod_{i=2}^m\left(\int_{B(0,4R_Q)}|g_i(x-y_i)|^{q'}\dd y_i\right)\dd x\\
 &\lesssim\sum_{Q\in\mathcal Q} R_Q^{-d}\int_{\R^d}\int_{B(0,4R_Q)}|b_Q(x-y_1)|\dd y_1\dd x\\
 &\lesssim\sum_{Q\in\mathcal Q}F_Q\lesssim1.
\end{align*}

For $2\le j\le m$ let $I_l^j$ denote \eqref{bad:Il} restricted to $|g_j(x-y_j)|>L_l$. We claim that
\begin{equation}\label{bad:large}
 I_l^j(|F|,|\vec g|)\lesssim 2^{-c l/H}
\end{equation}
with $c\coloneqq\kappa/3$. To use \eqref{eq:dilation} with $n=1$, we need a kernel and a translated function in $L^2$. The powers in \eqref{bad:crude} suggest taking $U\coloneqq|F|^{q/2},\qquad h_i\coloneqq|g_i|^{q'/2}, \quad\text{and}\quad w\coloneqq h_j\one_{\{h_j>2^{\kappa l/2}\}} .$ In $I_l^j(U,\vec h)$ the restriction replaces $h_j$ by $w$ since $L_l^{q'/2}=2^{\kappa l/2}$. If $r_j=\infty$, then $|g_j|\le1$ a.e.\ and $w=0$ a.e. For $r_j<\infty$ we have $w^2\le |g_j|^{r_j}$, hence $\|w\|_2^2\le\|g_j\|_{r_j}^{r_j}\le1$. In both cases $w^{3/2}\le2^{-\kappa l/4}w^2$, giving
\begin{equation}\label{bad:w}
 \|w\|_2^2\le1\qquad\text{and}\qquad
 \|w\|_{3/2}^{3/2}\le2^{-\kappa l/4}\|w\|_2^2 .
\end{equation}
Use \eqref{eq:dilation} for cancellation and $\|w\|_{3/2}\le2^{-\kappa l/6}$ for the average, including $r_j=q'$.

\Needspace{4\baselineskip}
Expand $\beta$ as in \eqref{eq:rho}. For $Q\in\mathcal Q$ and $\rho\in I_0$ use the map $\mathcal L$ of \eqref{eq:pairing} and set
\begin{equation}\label{bad:change}
 z=x-y_1,\qquad x=z+R_Q\rho t_1,\qquad
 \text{and}\qquad \vec y=R_Q\rho\,\mathcal L \vec t.
\end{equation}
Then $x-y_i=z+R_Q\rho t_i$ for $2\le i\le m$. Since $|\det\mathcal L|=1$, the Jacobian cancels $(R_Q\rho)^{-md}$ in $K_U(\vec y)$. Set $B_U(\vec t)\coloneqq K_U(\mathcal L\vec t)\beta_0(|\mathcal L\vec t|)$. Writing $a=R_Q\rho$ gives
\[
 I_l^j(U,\vec h)=\sum_{Q\in \mathcal Q}\int_Q |b_Q(z)|\int_{I_0}\Gamma(\rho)
 \int_{\R^{md}} B_U(\vec t)\one_G(z+at_1)w(z+at_j)
 \prod_{\substack{2\le i\le m\\i\ne j}}h_i(z+at_i)\dd \vec t\dd\rho\dd z .
\]
Define
\[
 A(t_j)\coloneqq\left(\int_{\R^{(m-1)d}}|B_U(\vec t)|^2\prod_{\substack{1\le i\le m\\i\ne j}}\dd t_i\right)^{1/2}.
\]
Polar coordinates give
\[
 \|A\|_2^2=\|B_U\|_2^2
 = |\Sph^{md-1}|\,\|U\|_{L^2(\Sph^{md-1},\dd\nu)}^2
 \int_{1/2}^2|\beta_0(r)|^2r^{-md-1}\dd r\lesssim1 .
\]
On $\supp B_U$, $|\mathcal L\vec t|\le2$ gives $|t_1|\le2$ and $|t_i|\le|t_1|+|t_1-t_i|\le4$ for $2\le i\le m$. Thus $\supp A\subseteq \{t_j\in\R^d:|t_j|\le4\}$.

Fix $t_j$. Cauchy--Schwarz in $(t_i)_{i\ne j}$ gives the factor $A(t_j)$ and the square root of a quantity bounded by
\[
 \int_{B(0,2)}\one_G(z+R_Q\rho t_1)
 \prod_{\substack{2\le i\le m\\i\ne j}}
 \left(\int_{B(0,4)}|g_i(z+R_Q\rho t_i)|^{q'}\dd t_i\right)\dd t_1
 \lesssim1 .
\]
Indeed, if $x=z+R_Q\rho t_1\in G$ and $|t_1|\le2$, then $B(z,4R_Q\rho)\subseteq B(x,6R_Q\rho)$. Each inner integral is at most $C M(|g_i|^{q'})(x)\le C$. For $m=2$ the product is empty. Thus
\begin{equation}\label{bad:one}
 I_l^j(U,\vec h)\lesssim
 \sum_{Q\in \mathcal Q}\int_Q |b_Q(z)|\int_{I_0}\Gamma(\rho)
 \int_{\R^d} A(v)w(z+R_Q\rho v)\dd v\dd\rho\dd z .
\end{equation}

Apply the decomposition \eqref{bad:split} and the one-variable case of \Lemref{prop:dilation}.
The inner integrals in \eqref{bad:one} give $\mathcal A_{k(Q)}(z)$ with $n=1$, $B=A$, and $G_1=w$. Since $\|u_Q\|_1\le2C_0|Q|$ and $\Lambda\le1$, \eqref{eq:dilation} gives
\[
 \sum_{Q\in \mathcal Q}\left|\int_Q u_Q(z)\mathcal A_{k(Q)}(z)\dd z\right|
 \lesssim 2^{-l/8}\|A\|_2\|w\|_2\lesssim 2^{-l/8}.
\]
The case $n=1$ of \Lemref{prop:dilation} requires only $w\in L^2(\R^d)$.

For the means set $c_0\coloneqq\sum_{Q\in\mathcal Q}\mu_Q\one_Q$. Disjointness and $\Lambda\le1$ give $0\le c_0\le C_0$ and $\|c_0\|_3\le C_0$. To sum in $Q$ we need a bound independent of $R_Q$. Fix $v\ne0$, write $e=v/|v|$, and let $M_e$ be the centered maximal operator along lines parallel to $e$. Taking $t=R_Q|v|\rho$ gives
\[
 \int_{I_0}\Gamma(\rho)w(z+R_Q\rho v)\dd\rho
 \lesssim\frac1{R_Q|v|}\int_0^{2R_Q|v|} w(z+t e)\dd t
 \lesssim M_ew(z).
\]
By Fubini and the one-dimensional maximal theorem, for each fixed $v\ne0$,
\[
 \int_{\R^d} c_0(z)M_ew(z)\dd z
 \le\|c_0\|_3\|M_ew\|_{3/2}\lesssim\|w\|_{3/2}.
\]
The constant is uniform in $e$. We integrate in $v$ against $A(v)\dd v$ before using \eqref{bad:w}. Since $A$ has bounded support, $\|A\|_1\lesssim\|A\|_2\lesssim1$. Hence
\[
 \sum_{Q\in \mathcal Q} \mu_Q\int_Q\mathcal A_{k(Q)}(z)\dd z
 \lesssim\int_{\R^d} A(v)\dd v\,\|w\|_{3/2}\lesssim 2^{-\kappa l/6}.
\]
Combining the two parts of \eqref{bad:split} in \eqref{bad:one} yields
\begin{equation}\label{bad:both}
 I_l^j(U,\vec h)\lesssim 2^{-l/8}+2^{-\kappa l/6}.
\end{equation}
For $q=2$, \eqref{bad:both} implies \eqref{bad:large} since $H=2$ and $\kappa/6<1/8$. For $q\ne2$ set $\alpha\coloneqq2/H\in(0,1)$. We apply H\"older's inequality directly to the nonnegative integrands. On the disjoint union of the domains indexed by $Q$, use the positive measure
\[
 \dd\omega_l(Q,x,\vec y)\coloneqq \beta(|\vec y|/R_Q)|b_Q(x-y_1)|\,|\vec y|^{-md}\dd\vec y\dd x,\qquad x\in G .
\]
Restrict this measure to $|g_j(x-y_j)|>L_l$. H\"older's inequality with exponents $1/\alpha$ and $1/(1-\alpha)$, followed by removal of the restriction in the second factor, gives
\[
 I_l^j(|F|,|\vec g|)\le I_l^j(U,\vec h)^\alpha
 \begin{cases}
 I_l(|F|^q,\vec 1)^{1-\alpha},&1<q<2,\\
 I_l(1,(|g_i|^{q'})_{i=2}^m)^{1-\alpha},&2<q<\infty .
 \end{cases}
\]
For $1<q<2$, we have $H=q'$ and $\alpha=2/q'$. Hence $\alpha q'/2=1\quad\text{and}\quad \alpha q/2+(1-\alpha)q=q(1-1/q')=1.$ For $2<q<\infty$, we have $H=q$ and $\alpha=2/q$. Hence $\alpha q/2=1\quad\text{and}\quad \alpha q'/2+(1-\alpha)q'=q'(1-1/q)=1.$ Since $\kappa/6<1/8$ and $\alpha=2/H$, \eqref{bad:crude} and \eqref{bad:both} give
\[
 I_l^j(|F|,|\vec g|)\lesssim(2^{-l/8}+2^{-\kappa l/6})^\alpha
 \lesssim 2^{-\alpha\kappa l/6}=2^{-cl/H}.
\]
This proves \eqref{bad:large}.

We now sum the errors in \eqref{bad:errors}. Replacing $\vec g$ by $\vec g_l$ changes the product only where $|g_j(x-y_j)|>L_l$ for some $j\ge2$. On this set the truncated product vanishes. By \eqref{bad:large} the cost is at most
\[
 \sum_{l=0}^{\infty}\sum_{j=2}^m I_l^j(|F|,|\vec g|)
 \lesssim\sum_{l=0}^{\infty}2^{-cl/H}=\frac{1}{1-2^{-c/H}}\lesssim H .
\]
Next replace $F$ by $F_l$. Since $\prod_{i=2}^m\|g_{i,l}\|_\infty\le L_l^{m-1}$
and $\|F-F_l\|_1\le 2^{-\sigma_0(q-1)l}\|F\|_q^q$, polar coordinates give
\[
 I_l(|F-F_l|,|\vec g_l|)
 \lesssim 2^{(m-1)\kappa l/q'}\|F-F_l\|_1
 \le 2^{(m-1)\kappa l/q'-\sigma_0(q-1)l}
 \le 2^{-3\sigma_0(q-1)l/4}.
\]
Here $(m-1)\kappa/q'=\sigma_0(q-1)/(4q)$. For any $a>0$, $\sum_{l=0}^{\infty}2^{-al}=(1-2^{-a})^{-1}\lesssim1+a^{-1}$. Summing over $l\ge0$ gives a bound of order at most $1+(q-1)^{-1}=q'\le H$.

Under \eqref{bad:log}, $\vec g_l=\vec g$ a.e. For each $\theta\in \Sph^{md-1}$
there are at most $C\log(e+|F(\theta)|)$ integers $l\ge0$ with
$2^{\sigma_0 l}<|F(\theta)|$. Integrating first in $x$ in \eqref{bad:Il}
and then using polar coordinates gives
\[
 \sum_{l=0}^{\infty} I_l(|F-F_l|,|\vec g|)
 \lesssim \sum_{l=0}^{\infty}\|F-F_l\|_1
 \lesssim \int_{\Sph^{md-1}} |F(\theta)|\log(e+|F(\theta)|)\dd\nu(\theta)\le1 .
\]
This proves \eqref{bad:errors} under both assumptions.
\smallskip
Let $E\subseteq G$ be measurable, with $1\le X\coloneqq|E|<\infty$. By \eqref{bad:group} and \eqref{bad:errors},
\[
 \int_E\mathcal S_F(b,\vec g)(x)\dd x
 \lesssim H+\sum_{l=0}^{\infty}\int_E \sup_I
 \left|\sum_{\substack{Q\in\mathcal Q\\ k(Q)\in I}}W_Q(x)\right|\dd x .
\]
First prove \eqref{bad:sign} for fixed coefficients on $E\subseteq G$. The depth decomposition below recovers the interval supremum on an $E$-independent set $G_0$.

\noindent\textit{Estimating shell sums with fixed coefficients.}
Fix $l\ge0$, set $C_1\coloneqq4\sqrt m+5+\sqrt d$, and let $B_Q\coloneqq B(c_Q,C_1 R_Q)$.
If $x-y_1\in Q$ and $|\vec y|\le4R_Q$, then $x\in B_Q$.
Using \eqref{bad:cut} and integrating in $y_2,\ldots,y_m$ gives
\[
 |W_Q(x)|\lesssim
 2^{\eta l}R_Q^{-d}\one_{B_Q}(x)\int_{\R^d}|b_Q(x-y_1)|\dd y_1
 =2^{\eta l}R_Q^{-d} F_Q\one_{B_Q}(x).
\]
If $|E\cap B_Q|/|B_Q|\le2^{-l/16}$, the density offsets the growth $2^{\eta l}$. For the other cubes we use the same density threshold to localize the $g_{i,l}$ in $L^2$. Define $\mathcal H_l\coloneqq\{Q\in\mathcal Q:|E\cap B_Q|>2^{-l/16}|B_Q|\} \quad\text{and}\quad V\coloneqq\bigcup_{Q\in\mathcal H_l}3B_Q .$ Then
\begin{equation}\label{bad:small}
 \sum_{Q\in\mathcal Q\setminus\mathcal H_l}\int_E|W_Q(x)|\dd x\lesssim2^{(\eta-1/16)l}\quad\text{and}\quad
 |V|\lesssim 2^{l/16}X.
\end{equation}
Indeed, the first sum is bounded by
$C2^{\eta l}\sum_{Q\in\mathcal Q\setminus\mathcal H_l}F_Q|E\cap B_Q|/|B_Q|$
and $\sum_{Q\in \mathcal Q} F_Q\le C_0$. For the second bound, each $x\in3B_Q$
satisfies $B_Q\subseteq B(x,4C_1R_Q)$. Hence
$V\subseteq D_{4^{-d}2^{-l/16}}(M\one_E)$, and the weak $(1,1)$
estimate for $M$ gives the bound on $|V|$.

For a fixed $l$ and the family $\mathcal H_l$ selected by $E$, the coefficients below are constants in $x$. For every choice of complex constants $|\epsilon_Q|\le1$ we claim
\begin{equation}\label{bad:sign}
 \int_E\left|\sum_{Q\in\mathcal H_l}\epsilon_Q W_Q(x)\right|\dd x
 \lesssim 2^{-l/16}\sqrt X .
\end{equation}
Pair the sum with $h$ satisfying $|h|\le\one_E$. Whenever $x\in B_Q$ and $|\vec y|\le4R_Q$, we have $x-y_i\in3B_Q$ for $2\le i\le m$. For $Q\in\mathcal H_l$ we may therefore replace $g_{i,l}$ by $g_{i,l}\one_V$. In \Lemref{prop:dilation} take $n=m$ and
\[
 B(\vec t)\coloneqq K_{F_l}(\mathcal L \vec t)\beta_0(|\mathcal L \vec t|),\qquad
 G_1\coloneqq h,\qquad\text{and}\qquad G_i\coloneqq L_l^{-1}g_{i,l}\one_V
 \quad(2\le i\le m).
\]
As for $B_U$, $|\mathcal L \vec t|\le2$ gives $|\vec t|\le4\sqrt m<C_1$ on $\supp B$.
By \eqref{eq:pairing}, for the corresponding $\mathcal A_{k(Q)}$ we have
\[
 \int_E h(x)\sum_{Q\in\mathcal H_l}\epsilon_Q W_Q(x)\dd x
 =L_l^{m-1}\sum_{Q\in\mathcal H_l}\epsilon_Q
 \int_Q b_Q(z)\mathcal A_{k(Q)}(z)\dd z .
\]
We have $\|G_i\|_\infty\le1$, and \eqref{bad:small} gives
$\sum_{i=1}^m\|G_i\|_2\le\sqrt X+(m-1)\sqrt{|V|}\lesssim2^{l/32}\sqrt X$.
Since $\|B\|_2\lesssim2^{\sigma_0 l}$ and $\sum_{Q\in\mathcal H_l}|Q|\le1$,
\eqref{eq:dilation} bounds the absolute value of the pairing by
\[
 C L_l^{m-1}2^{-l/8}2^{\sigma_0 l}2^{l/32}\sqrt X
 \le C2^{(-1/8+\eta+1/32)l}\sqrt X\le C2^{-l/16}\sqrt X.
\]
Taking $h=\one_E\overline Z/|Z|$ for $Z\coloneqq\sum_{Q\in\mathcal H_l}\epsilon_Q W_Q$,
with $h=0$ where $Z=0$, proves \eqref{bad:sign}. The numerical margin is independent of $q$: $\eta=5/512$ and $-1/8+\eta+1/32=-43/512<-1/16$.

We order the cubes by depth in each dyadic grid and construct $G_0$ independently of $E$.

Let $b_0$ be the least integer with $2^{b_0}>6C_1$.
Use the $3^d$ dyadic grids whose cubes of side $2^a$ are
\[
 2^a\big([0,1)^d+n+(-1)^a e/3\big),\qquad n\in\Z^d\quad\text{and}\quad e\in\{0,1,2\}^d .
\]
For fixed $e$ the generations are nested since $2(-1)^{a+1}e/3-(-1)^ae/3\in\Z^d$. In each coordinate the three sets of boundaries at scale $2^{b_0}R_Q$ are spaced $2^{b_0}R_Q/3>2C_1R_Q$ apart. Thus we can choose the coordinates of $e$ to avoid the projections of $B_Q$.
Assign each $Q\in\mathcal Q$ to one such grid and choose $J_Q$ in that grid with $B_Q\subseteq J_Q,\qquad \ell(J_Q)=2^{b_0}R_Q,\quad\text{and}\quad k(Q)=\log_2\ell(J_Q)-b_0 .$ Within each grid $e$ count each distinct $J_Q$ only once and denote
the resulting family by $\mathcal J_l^e$. With $N_l\coloneqq 2^{(d+1)l}$ define
\begin{equation}\label{bad:depthset}
 D_l'\coloneqq\left\{x\in\R^d:\sum_{e\in\{0,1,2\}^d}\sum_{J\in\mathcal J_l^e}\one_J(x)>N_l\right\}
 \qquad\text{and}\qquad G_0\coloneqq G\setminus\bigcup_{l\ge0}D_l' .
\end{equation}
In particular $G_0$ is independent of $E$. By Chebyshev's inequality,
\begin{align*}
 |D_l'|&\le N_l^{-1}\sum_{e\in\{0,1,2\}^d}\sum_{J\in\mathcal J_l^e}|J|
 \\ &\le N_l^{-1}\sum_{Q\in\mathcal Q}|J_Q|=2^{b_0d-l}\sum_{Q\in\mathcal Q}|Q|\lesssim2^{-l},\\
 |G_0^c|&\le |G^c|+\sum_{l=0}^{\infty}|D_l'|\lesssim1 .
\end{align*}

Fix a grid $e$ and write $N\coloneqq N_l$. For $J\in\mathcal J_l^e$
define its depth by
$t(J)\coloneqq\#\{J'\in\mathcal J_l^e:J\subsetneq J'\}$.
For $x\in G_0$ the distinct cubes of $\mathcal J_l^e$ containing $x$ form a chain of length $L_x\le N$. Since each ancestor in this family also contains $x$, the depths are $0,\ldots,L_x-1$.

Take $E\subseteq G_0$. The depths and $G_0$ are independent of $E$, unlike $\mathcal H_l$. Group all bad cubes sharing $J_Q$ at its depth: for $0\le t<N$ set
\[
 Z_t\coloneqq\sum_{\substack{Q\in\mathcal H_l,\ J_Q\in\mathcal J_l^e\\t(J_Q)=t}} W_Q .
\]
Since $W_Q$ vanishes off $J_Q$, only the chain through $x\in E$ contributes. The index $k(Q)=\log_2\ell(J_Q)-b_0$ is constant at each depth and decreases strictly along the chain. Thus $k(Q)\in I$ selects consecutive depths. Missing terms contribute zero. Hence
\begin{equation}\label{bad:consecutive}
 \sup_I\left|\sum_{\substack{Q\in\mathcal H_l,\ J_Q\in\mathcal J_l^e\\ k(Q)\in I}}
 W_Q(x)\right|
 \le\max_{0\le u\le v<N}\left|\sum_{t=u}^v Z_t(x)\right|.
\end{equation}

Let $\mathcal D_a$ partition $\{0,\ldots,N-1\}$ into dyadic blocks of length $2^a$, $0\le a\le\log_2N$. The maximal blocks inside $[u,v]\cap\Z$ partition it, with at most two per length (their parents cross the endpoints). By Cauchy--Schwarz,
\[
 \max_{0\le u\le v<N}\left|\sum_{t=u}^v Z_t\right|
 \le2\sum_{a=0}^{\log_2N}
 \left(\sum_{J\in\mathcal D_a}\left|\sum_{t\in J}Z_t\right|^2\right)^{1/2}.
\]
For fixed $a$, assign independent signs $\varepsilon_J$ to $J\in\mathcal D_a$. Each $Q$ inherits the sign of its depth block, independent of $x$, and other cubes have coefficient zero. By Khintchine's inequality and \eqref{bad:sign},
\[
 \int_E\left(\sum_{J\in\mathcal D_a}\left|\sum_{t\in J}Z_t(x)\right|^2\right)^{1/2}\dd x
 \lesssim\mathbb E\int_E\left|\sum_{J\in\mathcal D_a}\varepsilon_J\sum_{t\in J}Z_t(x)\right|\dd x
 \lesssim2^{-l/16}\sqrt X .
\]
Sum over the $1+(d+1)l$ block lengths and the $3^d$ grids in \eqref{bad:consecutive}, each $Q$ assigned to one grid:
\begin{equation}\label{bad:ordered}
 \int_E\sup_I\left|\sum_{\substack{Q\in\mathcal H_l\\ k(Q)\in I}}
 W_Q(x)\right|\dd x\lesssim(1+l)2^{-l/16}\sqrt X .
\end{equation}
Applying \eqref{bad:small} and \eqref{bad:ordered} at each $l$ and using \eqref{bad:errors}, we obtain
\begin{equation}\label{bad:complete}
 \int_E\mathcal S_F(b,\vec g)(x)\dd x
 \lesssim H+\sum_{l=0}^{\infty}\left(2^{(\eta-1/16)l}+(1+l)2^{-l/16}\sqrt X\right)
 \lesssim H+\sqrt X .
\end{equation}

For $L>0$ take $E_L\coloneqq G_0\cap D_H(\mathcal S_F(b,\vec g))\cap B(0,L)$. Since $G_0$ was fixed independently of the testing set $E$, \eqref{bad:complete} applies to each $E_L$ with $|E_L|\ge1$. Thus
\[
 H|E_L|\le\int_{E_L}\mathcal S_F(b,\vec g)(x)\dd x\lesssim H+|E_L|^{1/2}
 \quad\Longrightarrow\quad |E_L|\lesssim1
\]
since $H\ge1$. Letting $L\uparrow\infty$ and adding $|G_0^c|$ gives $|D_H(\mathcal S_F(b,\vec g))|\lesssim1$.
This proves \Lemref{lem:complete}.
\end{proof}

\subsection{\texorpdfstring{Proof of \Lemref{prop:dilation}}{Proof of Lemma \ref*{prop:dilation}}}\label{dil:proof}\label{sec:dilation}
\begin{proof}
We prove the gain $2^{-l/8}$ in \eqref{eq:dilation}, uniformly in the cube family. After a scale-independent estimate, Steps~1--2 use cube cancellation and \Lemref{dil:sample}, respectively. Step~3 treats the finite frequency range and the terms with a second high frequency. Steps~4--5 separate the remaining single high frequency near and away from the equator, summing in frequency before taking absolute values of the cube pairings. Normalize $\|B\|_2=1$ (the zero case is immediate) and take $\mathcal Q$ finite.

We first establish a bound uniform in $l$. The sectors in Step~4 require the same estimate for ellipsoids of arbitrary eccentricity. For an invertible linear map $T$ on $\R^d$ define
\[
 \mathcal M_T u(x)\coloneqq\sup_{r>0}
 \frac{1}{|T B(0,r)|}\int_{x+T B(0,r)}|u(y)|\dd y .
\]
Since $\mathcal M_T u(Tx)=\mathcal M_{\mathrm{Id}}(u\circ T)(x)$,
the weak $(1,1)$ constant is independent of $T$. For $h\in L^2(\R^d)$
disjointness and $F_Q\le C_0|Q|$ give
\begin{align}
 \sum_{Q\in \mathcal Q} F_Q\inf_{x\in Q}\big[\mathcal M_T(|h|^2)(x)\big]^{1/2}
 &\lesssim\int_{\bigcup_{Q\in\mathcal Q} Q}\big[\mathcal M_T(|h|^2)(x)\big]^{1/2}\dd x\notag\\
 &\lesssim\int_0^\infty\min\{\Lambda,t^{-2}\|h\|_2^2\}\dd t
 \lesssim\sqrt\Lambda\,\|h\|_2 .\label{dil:max}
\end{align}
Every ball containing $x$ lies in the ball of twice its radius centered at $x$.
Thus $M u\le2^d\mathcal M_{\mathrm{Id}}u$ for $u\ge0$, and
\eqref{dil:max} also bounds $\sum_{Q\in \mathcal Q} F_Q\inf_Q M_2h$.
For $k=k(Q)$, $z\in Q$, $\rho\in I_0$, and any fixed $i$,
Cauchy--Schwarz in $\vec v$ gives
\begin{equation}\label{dil:local}
 \int_{\R^{nd}}|B(\vec v)|\prod_{u=1}^n |G_u(z+2^k\rho v_u)|\dd \vec v
 \lesssim
 \left(2^{-kd}\int_{B(z,2^{k+1}C_1)}|G_i(y)|^2\dd y\right)^{1/2}
 \lesssim\inf_Q M_2G_i .
\end{equation}
We use $\|G_u\|_\infty\le1$ only for $u\ne i$. For every $x\in Q$,
$B(z,2^{k+1}C_1)\subseteq B(x,(2C_1+\sqrt d)2^k)$ since $\ell(Q)\le2^k$. Integrating \eqref{dil:local} and using \eqref{dil:max}, we obtain
\begin{align*}
 \sum_{Q\in\mathcal Q}\left|\int_Q b_Q(z)\mathcal A_{k(Q)}(z)\dd z\right|
 &\lesssim\|\Gamma\|_{L^1(I_0)}\sum_{Q\in\mathcal Q}F_Q\inf_Q M_2G_i\\
 &\lesssim\sqrt\Lambda\,\|G_i\|_2.
\end{align*}
This proves \eqref{eq:dilation} for bounded $l$.
It suffices to prove the gain $2^{-l/8}$ for sufficiently large $l$. In particular, $l\ge2$ and $j_0=\lfloor l/2\rfloor\ge1$.

\medskip
\noindent\emph{Step 1. Cancellation at low frequencies.}
Recall the Fourier projections of \Subsecref{sub:notation}, with $t\in\Z$:
\[
 \widehat{P_t h}(\xi)=\chi(2^{-t}\xi)\widehat h(\xi),\qquad
 \Delta_t=P_{t+1}-P_t,\qquad
 \supp\widehat{\Delta_t h}\subseteq\{\xi\in\R^d:2^t\le|\xi|\le2^{t+2}\}.
\]
Fix $Q\in\mathcal Q$ and let $k=k(Q)$ and $R=2^k=2^l\ell(Q)$. On the Fourier support of $\Delta_{j-k}G_i$ the dimensionless frequency satisfies $2^j\le R|\xi|\le2^{j+2}$. We choose a length $h$ comparable to
$\sqrt{\ell(Q)R}$ and split the frequencies at $h^{-1}$. Set
\[
 j_0\coloneqq\lfloor l/2\rfloor,\qquad H\coloneqq2^{-j_0},\qquad
 h\coloneqq RH,\quad\text{and}\quad \frac{\ell(Q)}{h}=2^{j_0-l}.
\]
Here $h$ is a physical length, whereas $H=h/R$ is dimensionless. Both $\ell(Q)/h$ and $H$ are comparable to $2^{-l/2}$. The former enters the cancellation estimate, while the latter enters the squared sampling estimate in Step~2.

Fix an integer $J>20l$. Since $P_t$ is convolution with $2^{td}\chi^\vee(2^t\cdot)$,
\[
 \sup_{t\in\Z}\norm{P_t}_{L^\infty(\R^d)\to L^\infty(\R^d)}
 \le\norm{\chi^\vee}_{L^1(\R^d)}<\infty .
\]
Evaluating the $u$th function
at $z+2^k\rho v_u$ and telescoping first in $j$ and then in $i$, we have
\begin{equation}\label{dil:split}
 \prod_{u=1}^n P_{J-k}G_u
 =\prod_{u=1}^n P_{j_0-k}G_u+
 \sum_{j=j_0}^{J-1}\sum_{i=1}^n
 \Delta_{j-k}G_i\prod_{1\le u<i}P_{j+1-k}G_u\prod_{i<u\le n}P_{j-k}G_u .
\end{equation}
In \eqref{dil:split} estimate the low product and, for each $i$, the sum of high-frequency terms, uniformly in $J$. In Steps~4--5 sum in $j$ before taking absolute values of the cube pairings. By \eqref{dil:local} and Plancherel, replacing $P_{J-k}G_i$ by $G_i$ successively costs at most
\[
 C F_Q2^{-kd/2}\sum_{i=1}^n\|P_{J-k}G_i-G_i\|_2
 \longrightarrow0\qquad(J\to\infty).
\]

Let $P(z)$ denote the first product on the right of \eqref{dil:split}
for fixed $k,\rho,\vec v$. Since $\int_Q b_Q(z)\dd z=0$, we subtract $P(c_Q)$ at the center $c_Q$ of $Q$ and obtain
\[
 \int_Q b_Q(z)P(z)\dd z
 =\int_Q b_Q(z)\int_0^1(z-c_Q)\cdot\nabla P(c_Q+t(z-c_Q))\dd t\dd z .
\]
To estimate the derivative falling on $P_{j_0-k}G_i$, we claim that for $x\in Q$
\[
 R^{-d}\int_{B(x,2C_1R)}|h\nabla P_{j_0-k}G_i(y)|^2\dd y
 \lesssim\inf_Q M(|G_i|^2).
\]
Indeed, write $\Phi_h(y)\coloneqq h^{-d}(1+|y|/h)^{-2d-2}$. Cauchy--Schwarz
applied to the differentiated convolution gives
\[
 |h\nabla P_{j_0-k}G_i|^2\lesssim\Phi_h*|G_i|^2\;\text{and}\;
 R^{-d}\int_{B(0,2C_1R)}\Phi_h(y-u)\dd u\lesssim\Phi_R(y).
\]
For the second inequality, when $|y|\le4C_1R$
use $\|\Phi_h\|_1=\|\Phi_1\|_1$. For $|y|>4C_1R$ use $h\le R$ and
$|y-u|\ge|y|/2$ for $u\in B(0,2C_1R)$.
For $x,x'\in Q$, the inequality $|x-x'|\le\sqrt d\,R$ gives
\mbox{$\Phi_R(x-y)\lesssim\Phi_R(x'-y)$}. Thus, for every $x'\in Q$,
\begin{align*}
 R^{-d}\int_{B(x,2C_1R)}|h\nabla P_{j_0-k}G_i(y)|^2\dd y
 &\lesssim (\Phi_R*|G_i|^2)(x')\\
 &\lesssim\sum_{b=0}^\infty 2^{-b(d+2)}M(|G_i|^2)(x')\\
 &\lesssim M(|G_i|^2)(x').
\end{align*}
Take the infimum over $x'\in Q$.
For $x=c_Q+t(z-c_Q)\in Q$, $0\le t\le1$, the product rule leaves one differentiated factor. For $n\ge2$ the remaining factors are bounded, and for $n=1$ their product equals one. Cauchy--Schwarz in $\vec v$, as in \eqref{dil:local}, and the preceding squared derivative estimate give a bound of $C|z-c_Q|h^{-1}\inf_Q M_2G_i$ for the term with derivative in the $i$th factor. Integrating over $Q\times I_0$ and applying \eqref{dil:max} bounds the low-frequency contribution by
\[
 C\sum_{i=1}^n\sum_{Q\in\mathcal Q}\frac{\ell(Q)}{2^{k(Q)}H}F_Q\inf_Q M_2G_i
 \lesssim 2^{j_0-l}\sqrt\Lambda\sum_{i=1}^n\|G_i\|_2 .
\]

\medskip
\noindent\emph{Step 2. Applying the sampling estimate to one factor.}
Fix $1\le i\le n$ in \eqref{dil:split}. Among the translated functions, only $\Delta_{j-k}G_i(z+2^k\rho v_i)$ depends on $v_i$. We integrate it against a slice of $B$, then apply \eqref{dil:samplebound}. For $n\ge2$ write
$\vec v'\coloneqq(v_u)_{\substack{1\le u\le n\\u\ne i}}$
and $A_{\vec v'}(v_i)\coloneqq B(\vec v)$. Fubini's theorem gives
\[
 \int_{\R^{(n-1)d}}\|A_{\vec v'}\|_{L^2(\R^d)}^2\dd \vec v'
 =\|B\|_{L^2(\R^{nd})}^2.
\]
Thus $A_{\vec v'}\in L^2(\R^d)$ for almost every $\vec v'$. For $n=1$ take $A=B$ and omit $\vec v'$ and its integration throughout.
Set $b_k\coloneqq\sum_{Q\in\mathcal Q:\,k(Q)=k}b_Q$ and define
\[
 V_{k,j}(z,\rho,\vec v')\coloneqq\int_{\R^d} A_{\vec v'}(v_i)
       \Delta_{j-k}G_i(z+2^k\rho v_i)\dd v_i .
\]
On $X\coloneqq\R^d\times I_0\times\{\vec v'\in\R^{(n-1)d}:|\vec v'|\le C_1\}$ set
$\dd\lambda_k\coloneqq|b_k(z)|\dd z\dd\rho\dd \vec v'$. We claim that
\begin{equation}\label{dil:square}
 \sum_{j=j_0}^{\infty}\sum_{k\in\Z}\int_X|V_{k,j}(z,\rho,\vec v')|^2\dd\lambda_k
 \lesssim H\|G_i\|_2^2.
\end{equation}
To prove \eqref{dil:square}, we rescale the translations by $2^{-k}$. Write $z=2^kw$ and $\dd\mu_k(w)\coloneqq|b_k(2^kw)|\dd w$.
The rescaled cubes $2^{-k}Q$ have side $2^{-l}\le H$ for $k(Q)=k$.
The cubes meeting $B(x,H)$ lie in $B(x,H+\sqrt d\,2^{-l})$.
By disjointness and the bound for $F_Q$, for every $x\in\R^d$ we have
\[
 \mu_k(B(x,H))\le
 2^{-kd}\!\!\!\sum_{\substack{Q\in\mathcal Q,\ k(Q)=k\\2^{-k}Q\cap B(x,H)\ne\varnothing}}\!\!F_Q
 \le C_0|B(x,H+\sqrt d\,2^{-l})|\lesssim H^d.
\]
For almost every $\vec v'$ apply \Lemref{dil:sample}
with $\mu=\mu_k$, $A=A_{\vec v'}$, and
\[
 g(w)\coloneqq(\Delta_{j-k}G_i)(2^kw),\qquad
 \supp\widehat g\subseteq V_j,\quad\text{and}\quad
 2^{kd}\|g\|_2^2=\|\Delta_{j-k}G_i\|_2^2 .
\]
For $j\ge j_0$ we have $2^{-j}\le H$ and $V_{k,j}(2^kw,\rho,\vec v')=\mathcal T_\rho g(w)$ by \eqref{dil:multiplier}. In \eqref{dil:samplebound} the factor $2^{kd}$ from $|b_k(z)|\dd z=2^{kd}\dd\mu_k(w)$ cancels $2^{-kd}$ from $\|g\|_2^2$. Integrating in $\vec v'$ gives
\[
 \int_X|V_{k,j}|^2\dd\lambda_k
 \lesssim H\|\Delta_{j-k}G_i\|_2^2
       \int_{\R^{(n-1)d}}E_j(A_{\vec v'})\dd \vec v' .
\]
For $n=1$ the last integral is simply $E_j(B)$. The sampling estimate acts on the single $d$-dimensional variable $v_i$. We sum first in $k$, since $E_j(A_{\vec v'})$ is independent of $k$ and the Fourier supports of $\Delta_{j-k}G_i$ have bounded overlap for fixed $j$. Plancherel gives
\begin{align*}
 \sum_{j=j_0}^{\infty}\sum_{k\in\Z}\int_X |V_{k,j}|^2\dd\lambda_k
 &\lesssim H\sum_{j=j_0}^{\infty}
 \left(\int_{\R^{(n-1)d}} E_j(A_{\vec v'})\dd \vec v'\right)
 \sum_{k\in\Z}\|\Delta_{j-k}G_i\|_2^2\\
 &\lesssim H\|G_i\|_2^2\int_{\R^{(n-1)d}}\sum_{j=j_0}^{\infty}E_j(A_{\vec v'})\dd \vec v'
 \lesssim H\|G_i\|_2^2\|B\|_2^2 .
\end{align*}
The last inequality uses $\sum_{j=j_0}^{\infty}E_j(A_{\vec v'})\lesssim\|A_{\vec v'}\|_2^2$ from \Lemref{dil:sample} and $\int_{\R^{(n-1)d}}\|A_{\vec v'}\|_2^2\dd\vec v'=\|B\|_2^2$ for $n\ge2$. In the case $n=1$ the same calculation omits the slice integral. The normalization $\|B\|_2=1$ yields \eqref{dil:square}.

\medskip
\noindent\emph{Step 3. A finite range of scales and a second high frequency.}
Set $L\coloneqq10l$. For $u\ne i$ write $e_u\coloneqq\one_{\{u<i\}}$. In \eqref{dil:split} the projected functions with $u\ne i$ have product
\[
 W_{k,j}(z,\rho,\vec v')\coloneqq\prod_{\substack{1\le u\le n\\u\ne i}}P_{j+e_u-k}G_u(z+2^k\rho v_u).
\]
For $n=1$ take $W_{k,j}=1$. Integrating in $v_i$ gives $V_{k,j}W_{k,j}$ since $W_{k,j}$ is independent of $v_i$. By $|b_k|=\sum_{Q:k(Q)=k}|b_Q|$ a.e. and boundedness of $\Gamma$, the sum of absolute cube pairings for $\mathcal J\subseteq\{j_0,\ldots,J-1\}$ is at most $C\sum_{j\in\mathcal J}\sum_{k\in\Z}\int_X|V_{k,j}W_{k,j}|\dd\lambda_k$. By Cauchy--Schwarz and \eqref{dil:square},
\begin{equation}\label{dil:pair}
 \sum_{j\in\mathcal J}\sum_{k\in\Z}\int_X |V_{k,j}W_{k,j}|\dd\lambda_k
 \lesssim\sqrt H\,\|G_i\|_2
 \left(\sum_{j\in\mathcal J}\sum_{k\in\Z}\int_X|W_{k,j}|^2\dd\lambda_k\right)^{1/2}.
\end{equation}

There are $O(L)$ indices with $j_0\le j<2L$.
Since $|W_{k,j}|\lesssim1$, we obtain
\[
 \sum_{j=j_0}^{2L-1}\sum_{k\in\Z}\int_X|W_{k,j}|^2\dd\lambda_k
 \lesssim L\sum_{k\in\Z}\lambda_k(X)\lesssim L\sum_{Q\in \mathcal Q} F_Q\lesssim L\Lambda.
\]
By \eqref{dil:pair}, the range $j_0\le j<2L$ contributes at most $C\sqrt{LH\Lambda}\,\|G_i\|_2$, also when $n=1$. For $2L\le j<J$ counting indices would instead cost $J-2L$ in the square sum. For $n=1$ we pass directly to Step~4 for this remaining range. When $n\ge2$, isolate a second frequency band by writing, for $u\ne i$, $P_{j+e_u-k}=P_{j-L-k}+D_{j,k,e_u},\quad\text{where}\quad D_{j,k,e_u}\coloneqq P_{j+e_u-k}-P_{j-L-k}.$ In each product containing a difference, choose one index $u$ for which $D_{j,k,e_u}G_u$ occurs. Bound the remaining projected functions in $L^\infty(\R^d)$. To apply \eqref{dil:pair}, it suffices to show, uniformly in $z,k$ and $\rho\in I_0$, that
\begin{equation}\label{dil:second}
 \sum_{j=2L}^{\infty}\int_{B(0,C_1)}
 |D_{j,k,e_u}G_u(z+2^k\rho v_u)|^2\dd v_u\lesssim L.
\end{equation}
Write $e=e_u$ and $G_u^0\coloneqq G_u\one_{B(z,(4C_1+4)2^k)}$.
For fixed $k$, a frequency $\xi\ne0$ belongs to the support annulus of $D_{j,k,e}$ only if $\log_2|\xi|+k-e-1\le j\le\log_2|\xi|+k+L$. Thus the annuli overlap at most $L+3$ times. Since $\rho\in I_0$, changing variables $y=z+2^k\rho v_u$ costs at most $C_d2^{-kd}$ in the squared integral. Plancherel gives
\[
 \sum_{j=2L}^{\infty}\int_{B(0,C_1)}
 |D_{j,k,e}G_u^0(z+2^k\rho v_u)|^2\dd v_u
 \lesssim 2^{-kd}(L+3)\|G_u^0\|_2^2\lesssim L.
\]
For $|v_u|\le C_1$, the support of $G_u-G_u^0$ is at distance at least
$2^k$ from $z+2^k\rho v_u$. For $t=j-L-k$ or $t=j+e-k$ we have
\[
 |P_t(G_u-G_u^0)(z+2^k\rho v_u)|
 \le\int_{\{y\in\R^d:|y|\ge2^{t+k}\}}|\chi^\vee(y)|\dd y
 \lesssim 2^{-(j-L)}.
\]
Squaring and summing over $j$ proves \eqref{dil:second}. For each product $W_{k,j}^*$ containing a difference, integration in the remaining variables gives
\[
 \sum_{j=2L}^{J-1}\sum_{k\in\Z}\int_X |W_{k,j}^*|^2\dd\lambda_k
 \lesssim L\sum_{k\in\Z}\lambda_k(X)\lesssim L\Lambda .
\]
Apply \eqref{dil:pair} with $W_{k,j}^*$ in place of $W_{k,j}$.
At most $2^{n-1}-1$ products contain a difference. Their total contribution is at most $C\sqrt{LH\Lambda}\,\|G_i\|_2$, the same bound as for $j_0\le j<2L$.

\medskip
\noindent\emph{Step 4. A single high frequency near the equator.}
For $2L\le j<J$ it remains to estimate
\[
 \Delta_{j-k}G_i(z+2^k\rho v_i)\,C_{k,j}(z,\rho,\vec v'),\quad\text{where}\quad
 C_{k,j}(z,\rho,\vec v')\coloneqq\prod_{\substack{1\le u\le n\\u\ne i}}P_{j-L-k}G_u(z+2^k\rho v_u).
\]
For $n=1$ we have $C_{k,j}=1$ for every $j$. Thus \eqref{dil:pair} alone can cost $\sqrt{J-2L}$. To obtain a bound independent of $J$, we sum in $j$ before taking absolute values in each cube pairing. We use orthogonality in $v_i$ near $v_i\cdot\xi=0$ and oscillation in $\rho$ elsewhere.

Set $a\coloneqq2^{-l/2}$. If $|v_i|\ge a$ and $e$ is a unit vector
within $a$ of $v_i/|v_i|$, then for $|\xi|\ge2^{j-k}$ we have
\begin{equation}\label{dil:away}
 |e\cdot\xi|\ge2\sqrt a\,|\xi|
 \quad\Longrightarrow\quad
 |2^kv_i\cdot\xi|\ge2^j a(2\sqrt a-a)\ge2^j a^{3/2}.
\end{equation}
We first treat $|v_i|\le a$ and the frequencies in the equatorial band
$|e\cdot\xi|\le4\sqrt a\,|\xi|$.

Set $B_0\coloneqq B\one_{\{|v_i|\le a\}}$. For $|v_i|>a$ partition by the nearest direction $e_\mu$ in a maximal $a$-separated subset of the unit sphere of $\R^d$, $1\le\mu\le N_a$ (ties by index). Write $B_\mu$ for the corresponding restrictions. Their parallel and perpendicular widths are at most $C_1$ and $C_1a$, respectively. Define
\[
 T_0\coloneqq aI,\qquad
 T_\mu\coloneqq e_\mu\otimes e_\mu+a(I-e_\mu\otimes e_\mu)\quad(\mu\ne0),\;\text{and}\;
 d_\mu\coloneqq|\det T_\mu|.
\]
Then $|T_\mu^{-1}v_i|\le C'$ on $\operatorname{supp}B_\mu$,
$d_0=a^d$, and $d_\mu=a^{d-1}$ for $\mu\ne0$.

Choose $\chi_0\in C_c^\infty((-4,4))$ equal to one on $[-2,2]$.
Let $R_0\coloneqq I$ and, for $\mu\ne0$, define
\[
 \widehat{R_\mu f}(\xi)\coloneqq
 \chi_0\left(\frac{e_\mu\cdot\xi}{\sqrt a\,|\xi|}\right)\widehat f(\xi).
\]
In the integral with $B_\mu$ we split $\Delta_{j-k}G_i$ into $R_\mu\Delta_{j-k}G_i$ and $(I-R_\mu)\Delta_{j-k}G_i$. We treat the first term here and the second in Step~5. Set $Z_\mu\coloneqq(\sum_{t\in\Z}|R_\mu\Delta_tG_i|^2)^{1/2}$. We claim that
\begin{equation}\label{dil:bands}
 \sum_{\mu=0}^{N_a} d_\mu\|Z_\mu\|_2^2\lesssim(a^d+\sqrt a)\|G_i\|_2^2 .
\end{equation}
For fixed $\xi\ne0$, contributing $e_\mu$ with $\mu\ne0$ satisfy $|e_\mu\cdot\xi|\le4\sqrt a\,|\xi|$. Their disjoint caps of radius $a/3$ have area $\eqsim a^{d-1}$ and lie in an equatorial band of area $O(\sqrt a)$ ($d\ge2$). Hence at most $Ca^{1-d}\sqrt a$ occur. Using $d_\mu=a^{d-1}$, $d_0=a^d$, bounded annular overlap and Plancherel proves \eqref{dil:bands}.

To sum in $j$ by Plancherel, we need to preserve the separation of the frequency annuli in $v_i$. A sharp cutoff to a sector would destroy this separation. Choose $w\in\mathcal S(\R^d)$ with compact Fourier support and $|w|\ge1$ on $B(0,2C')$. For instance, take $w(v_i)=2\phi(\delta v_i)$ with $\widehat\phi\in C_c^\infty(\R^d)$, $\phi(0)=1$, and $\delta>0$ small.

Set $w_\mu(v_i)\coloneqq w(T_\mu^{-1}v_i)$. Since $|w_\mu|\ge1$ on $\supp B_\mu$, we can multiply the sum by $w_\mu$ and divide $B_\mu$ by it.

Fix $z,k,\vec v'$ and $\rho\in I_0$. The Fourier support in $v_i$ of $U_{\mu,j}(v_i)\coloneqq w_\mu(v_i)(R_\mu\Delta_{j-k}G_i)(z+2^k\rho v_i)$ lies in $2^{j-2}\le|\xi|\le2^{j+4}$. Indeed, the change of variables $v_i\mapsto z+2^k\rho v_i$ multiplies the frequencies by $2^k\rho$, giving radii between $2^{j-1}$ and $2^{j+3}$.

If $\supp\widehat w\subseteq B(0,C_w)$, then $\widehat w_\mu(\xi)=d_\mu\widehat w(T_\mu^{\mathsf T}\xi)$ and $\|T_\mu^{-1}\|=a^{-1}$ for $0<a<1$. Thus multiplication by $w_\mu$ enlarges this annulus by at most $C_w/a\le2^{j-2}$ for $j\ge20l$ and large $l$. For each fixed $(z,k,\rho,\vec v')$, the quantities $C_{k,j}$ are bounded scalars in the variable $v_i$. Plancherel in $v_i$ and bounded overlap therefore give
\begin{equation}\label{dil:weight}
 \left\|\sum_{j=2L}^{J-1}C_{k,j}U_{\mu,j}\right\|_{L^2(\R^d)}^2 \lesssim\sum_{j=2L}^{J-1}\|U_{\mu,j}\|_2^2 \le\int_{\R^d}|w_\mu(v_i)|^2Z_\mu(z+2^k\rho v_i)^2\dd v_i .
\end{equation}
Define $B_\mu/w_\mu$ to be zero off $\supp B_\mu$. By \eqref{dil:weight} and Cauchy--Schwarz in $v_i$ and in $\vec v'$ on $|\vec v'|\le C_1$,
\[
 \left|\int_{\R^{nd}}\frac{B_\mu(\vec v)}{w_\mu(v_i)}
   \sum_{j=2L}^{J-1}C_{k,j}U_{\mu,j}(v_i)\dd \vec v\right|
 \lesssim\|B_\mu\|_2
 \left(\int_{\R^d}|w_\mu(v_i)|^2 Z_\mu(z+2^k\rho v_i)^2\dd v_i\right)^{1/2}.
\]

For $z,x\in Q$ we have
$|T_\mu^{-1}(z-x)|\le a^{-1}\sqrt d\,2^{k-l}\le\sqrt d\,2^k$.
Changing variables $v_i=T_\mu u$ and using the decay of $w$ gives
\begin{align*}
 \int_{\R^d}|w_\mu(v_i)|^2Z_\mu(z+2^k\rho v_i)^2\dd v_i
 &\lesssim d_\mu\sum_{b=0}^{\infty}2^{-b(2d+2)}
  \int_{B(0,2^b)}Z_\mu(z+2^k\rho T_\mu u)^2\dd u\\
  &\lesssim d_\mu\inf_Q\mathcal M_{T_\mu}(Z_\mu^2).
\end{align*}
Indeed, the image of $B(0,2^b)$ lies in $x+T_\mu B(0,C_d2^{k+b})$.
The Jacobian $(2^k\rho)^d d_\mu$ and the volume of this ellipsoid
give the bound $C2^{bd}\mathcal M_{T_\mu}(Z_\mu^2)(x)$ for the $u$ integral.
Integrating against $|b_Q(z)\Gamma(\rho)|$ on $Q\times I_0$ and
summing in $Q$, we apply \eqref{dil:max} with $T=T_\mu$ and $h=Z_\mu$.
Thus the contribution of the $R_\mu$ terms is bounded by
\[
 C\sqrt\Lambda\sum_{\mu=0}^{N_a}\|B_\mu\|_2d_\mu^{1/2}\|Z_\mu\|_2 \le C\sqrt\Lambda\left(\sum_{\mu=0}^{N_a}\|B_\mu\|_2^2\right)^{1/2} \left(\sum_{\mu=0}^{N_a} d_\mu\|Z_\mu\|_2^2\right)^{1/2} \lesssim\sqrt\Lambda\,a^{1/4}\|G_i\|_2 .
\]
By disjointness, $\sum_{\mu=0}^{N_a}\|B_\mu\|_2^2=1$. The Jacobian $d_\mu$ gives precisely the weight in \eqref{dil:bands}. Taking square roots yields $a^{1/4}=2^{-l/8}$.

\medskip
\noindent\emph{Step 5. Oscillation in the dilation parameter away from the equator.}
It remains to estimate, for $\mu\ne0$ and $\vec v\in\supp B_\mu$, the product
\[
 F_{k,j,\mu}(\rho)\coloneqq
 \Delta_{j-k}G_{i,\mu}(z+2^k\rho v_i)\,C_{k,j}(z,\rho,\vec v'),
 \qquad G_{i,\mu}\coloneqq(I-R_\mu)G_i .
\]
Fix $z,\vec v$ and extend the formula for $C_{k,j}$ in Step 4 to all $\rho\in\R$. The projected Fourier transforms are compactly supported in $L^2$, hence in $L^1$. Fourier inversion expresses $F_{k,j,\mu}$ as a superposition with frequencies $\tau\coloneqq\sum_{u=1}^n2^kv_u\cdot\xi_u$. Set $D_j\coloneqq2^j a^{3/2}$. We have $|\tau|\ge D_j/2$: the factor $1-\chi_0$ forces $|e_\mu\cdot\xi_i|\ge2\sqrt a\,|\xi_i|$, while $|\xi_u|\le2^{j-L-k+1}$ for $u\ne i$. By \eqref{dil:away},
\[
 |2^kv_i\cdot\xi_i|\ge D_j\quad\text{and}\quad
 \sum_{\substack{1\le u\le n\\u\ne i}}|2^kv_u\cdot\xi_u|\le2mC_1\,2^{j-L}\le D_j/2 .
\]
The ratio of the last sum to $D_j$ is at most $2mC_1\,2^{-L}a^{-3/2}=2mC_1\,2^{-37l/4}$. For sufficiently large $l$ this is at most $1/2$, uniformly in $j,k,\mu$.

Only $|\tau|\ge D_j/2$ contributes. Extend $\Gamma$ by zero off $I_0$, choose $\eta\in C_c^\infty((-1/4,1/4))$ equal to one near zero, and set $\widehat{\Gamma_j}(\tau)\coloneqq(1-\eta(\tau/D_j))\widehat\Gamma(\tau)$. Then $\widehat{\Gamma-\Gamma_j}(-\tau)=0$ on the contributing frequencies. Integrability of the separate Fourier transforms gives, by Fubini,
\begin{equation}\label{dil:tail}
 \int_{I_0}\Gamma(\rho)F_{k,j,\mu}(\rho)\dd\rho
   =\int_\R\Gamma_j(\rho)F_{k,j,\mu}(\rho)\dd\rho .
\end{equation}
For each $N>0$ and integer $M_0>d/2+1$, Schwartz decay gives
\[
 \int_\R|\Gamma_j(\rho)|(1+|\rho|)^{d/2}\dd\rho
 \lesssim\sum_{h=0}^{M_0}\|\partial_\tau^h\widehat{\Gamma_j}\|_1
 \lesssim_N D_j^{-N}.
\]
Fourier inversion and $M_0$ integrations by parts give the first bound via $\sum_{h=0}^{M_0}\|\partial_\tau^h\widehat{\Gamma_j}\|_1$. Leibniz's rule gives the second since $|\tau|\gtrsim D_j\ge1$ and cutoff derivatives cost $D_j^{-1}$. The choice $M_0>d/2+1$ ensures integrability of the weight on $\R$. By Plancherel, $\|G_{i,\mu}\|_2\lesssim\|G_i\|_2$. For $r_0\coloneqq2^{k-j}$, $y=z+2^k\rho v_i$, split the convolution kernel of $\Delta_{j-k}$, bounded by $Cr_0^{-d}(1+|\cdot|/r_0)^{-2d-2}$, into $B(y,r_0)$ and dyadic annuli:
\[
 |\Delta_{j-k}G_{i,\mu}(y)|
 \lesssim\sum_{b=0}^{\infty}2^{-b(d+2)}
 \left(\frac{1}{|B(y,2^b r_0)|}
       \int_{B(y,2^b r_0)}|G_{i,\mu}(w)|^2\dd w\right)^{1/2}.
\]
For $x,z\in Q$ the ball in the $b$th average satisfies $B(y,2^b r_0)\subseteq B\big(x,C2^k(1+|\rho|+2^{b-j})\big).$ The ratio of the larger radius to the smaller is $C(1+2^{j-b}(1+|\rho|))$. Comparing the volumes, taking square roots, and summing in $b$, we obtain
\[
 |\Delta_{j-k}G_{i,\mu}(z+2^k\rho v_i)|
 \lesssim 2^{jd/2}(1+|\rho|)^{d/2}\inf_Q M_2G_{i,\mu}.
\]
This estimate also applies when $n=1$, even for unbounded $G_i$.

Since $|C_{k,j}|\lesssim1$ for all $\rho$, the contribution at each $j,\mu$
to the pairing on $Q$ is at most
\[
 C_N\|B_\mu\|_1 F_Q\,2^{jd/2}D_j^{-N}\inf_Q M_2G_{i,\mu}.
\]
Since $G_{i,\mu}$ depends on $\mu$, we first sum in $Q$ by \eqref{dil:max}. Now $\|G_{i,\mu}\|_2\lesssim\|G_i\|_2$ uniformly in $\mu$, and the disjoint sectors give $\sum_{\mu=1}^{N_a}\|B_\mu\|_1\le\|B\|_1\lesssim1$. For $N=2d+4$ we obtain
\[
 C_N\sqrt\Lambda\,\|G_i\|_2
 \sum_{j=20l}^{\infty}2^{jd/2}(2^ja^{3/2})^{-N}
 \lesssim 2^{-l}\sqrt\Lambda\,\|G_i\|_2 ,
\]
Indeed, $D_j=2^{j-3l/4}$ and $N>d/2$, hence
\[
 \sum_{j=20l}^{\infty}2^{jd/2}D_j^{-N}
 =\frac{2^{3lN/4+20l(d/2-N)}}{1-2^{d/2-N}}\lesssim_d 2^{-l}
 \qquad(N=2d+4).
\]
The four terms below come, in order, from cancellation, \eqref{dil:pair}, the equatorial band, and the Fourier tail of $\Gamma$. Summing over $i$ bounds the pairing by
$\sqrt\Lambda\sum_{i=1}^n\|G_i\|_2$ times a constant multiple of
\[
 2^{j_0-l}+\sqrt{LH}+a^{1/4}+2^{-l}
 \lesssim 2^{-l/2}+\sqrt l\,2^{-l/4}+2^{-l/8}+2^{-l}
 \lesssim 2^{-l/8}.
\]
For a finite family $\mathcal Q$, let $J\to\infty$ using the error estimate following \eqref{dil:split}. For any finite subfamily of the original family, the bound is at most $C2^{-l/8}\sqrt{\Lambda}\sum_{i=1}^n\|G_i\|_2$, since $\Lambda$ is the total measure of the original cubes. The summands in \eqref{eq:dilation} are nonnegative, hence exhaustion and homogeneity in $B$ prove \Lemref{prop:dilation}.
\end{proof}

\subsection{\texorpdfstring{Proof of \Lemref{dil:sample}}{Proof of Lemma \ref*{dil:sample}}}\label{dil:sampling}
\begin{proof}
We prove the two assertions of \Lemref{dil:sample} needed in Step~2 of \Subsecref{dil:proof}: summability of $E_j(A)$ and the gain $H$ in \eqref{dil:samplebound}. The latter follows from sampling individual frequency cubes in \eqref{dil:cube} and the segment count in \eqref{dil:segments}. First check summability. For each $\zeta\in\R^d$, only $O(1)$ indices $j\ge1$ satisfy $2^{j-2}\le|\zeta|\le2^{j+4}$. For $|\zeta|<2^{j-2}$, $\operatorname{dist}(\zeta,U_j)\ge2^{j-2}$. For $|\zeta|>2^{j+4}$ the distance is at least $|\zeta|/2$, with at most $C\log(e+|\zeta|)$ such indices. Thus the remaining sum is at most
\[
 C\sum_{\substack{j\ge1\\2^{j-2}>|\zeta|}}2^{-j(d+2)}
 +C(1+|\zeta|)^{-d-2}\log(e+|\zeta|)\lesssim1.
\]
Multiplying by $|\widehat A(\zeta)|^2$ and integrating over $\R^d$ gives
$\sum_{j=1}^\infty E_j(A)\lesssim\|\widehat A\|_2^2=\|A\|_2^2$.

First sample a single frequency cube of side $H^{-1}$ at scale $H$, then sum by Lebesgue-space orthogonality. Since $\mu$ may have atoms, use the continuous Fourier representatives given by compact Fourier support and Cauchy--Schwarz. For $\rho\in I_0$ write
\begin{equation}\label{dil:multiplier}
 \mathcal T_\rho g(w)\coloneqq\int_{\R^d}A(v)g(w+\rho v)\dd v\;\text{and}\;
 \widehat{\mathcal T_\rho g}(\xi)=\widehat A(-\rho\xi)\widehat g(\xi).
\end{equation}
Here $A,\widehat g\in L^1(\R^d)$ justify Fubini and Fourier inversion at each $w$. On a frequency cube $I$ of side $H^{-1}$, modulation reduces the estimate to smoothing at scale $H$. We claim that
\begin{equation}\label{dil:cube}
 \supp\widehat h\subseteq\overline I
 \quad\Longrightarrow\quad
 \int_{\R^d}|h(w)|^2\dd\mu(w)\lesssim C_2\|h\|_2^2
 \qquad(h\in L^2(\R^d)).
\end{equation}
Let $c_I$ be the center of $I$ and set $h_I(w)\coloneqq e^{-2\pi i w\cdot c_I}h(w)$.
Choose $\phi\in\mathcal S(\R^d)$ with $\widehat\phi=1$ on $[-1,1]^d$.
Then $h_I=h_I*(H^{-d}\phi(\cdot/H))$, and Cauchy--Schwarz gives
\[
 |h(w)|^2\lesssim\int_{\R^d}H^{-d}(1+|w-y|/H)^{-2d-2}|h(y)|^2\dd y .
\]
Covering $B(y,2^bH)$ by $O(2^{bd})$ balls of radius $H$ gives
$\mu(B(y,2^bH))\lesssim C_2(2^bH)^d$ for $b\ge0$. Hence
\[
 \int_{\R^d} H^{-d}(1+|w-y|/H)^{-2d-2}\dd\mu(w)
 \lesssim H^{-d}\sum_{b=0}^{\infty}2^{-b(2d+2)}\mu(B(y,2^bH))\lesssim C_2.
\]
Tonelli's theorem now gives \eqref{dil:cube}.

Partition $\R^d$ into half-open frequency cubes $I$ of side $H^{-1}$.
Let $\mathcal I_j$ be the finite family of these cubes meeting $V_j$. For $I\in\mathcal I_j$ define
\[
 \widehat g_I\coloneqq\one_I\widehat g\quad\text{and}\quad
 D_I\coloneqq\sup_{\xi\in I\cap V_j}\int_{I_0}|\widehat A(-\rho\xi)|^2\dd\rho .
\]
Applying \eqref{dil:cube} to $\mathcal T_\rho g_I$ and using Plancherel, we obtain
\[
 \int_{I_0}\|\mathcal T_\rho g_I\|_{L^2(\mu)}^2\dd\rho
 \lesssim C_2\int_{I\cap V_j}|\widehat g(\xi)|^2
          \int_{I_0}|\widehat A(-\rho\xi)|^2\dd\rho\dd\xi
 \le C_2D_I\|g_I\|_2^2 .
\]
Using the triangle inequality for $\mu$ and orthogonality only for Lebesgue measure, we obtain
\begin{align*}
 \|\mathcal T_\rho g\|_{L^2(I_0\times\R^d,\dd\rho\,\dd\mu)}
 &\le \sum_{I\in\mathcal I_j}\|\mathcal T_\rho g_I\|_{L^2(I_0\times\R^d,\dd\rho\,\dd\mu)}\\
 &\lesssim C_2^{1/2}\sum_{I\in\mathcal I_j}D_I^{1/2}\|g_I\|_2
 \le C_2^{1/2}\Big(\sum_{I\in\mathcal I_j}D_I\Big)^{1/2}\|g\|_2 .
\end{align*}
The change from $\rho$ to arc length on $-I_0\xi$ gives $|\xi|^{-1}\lesssim2^{-j}$. We can therefore afford an overlap of order $2^jH$ among the unit neighborhoods of the selected segments. More precisely, we prove
\begin{equation}\label{dil:segments}
 \sum_{I\in \mathcal I_j} D_I\lesssim H E_j(A).
\end{equation}

Choose $\xi_I\in I\cap V_j$ with integral at least $D_I/2$ (any point if $D_I=0$). Set $d_I(\zeta)\coloneqq\operatorname{dist}(\zeta,-I_0\xi_I)$. Choose $\psi\in C_c^\infty(\R^d)$ equal to one on $\{|v|\le C_1\}$. By $\widehat A=\widehat\psi*\widehat A$, Cauchy--Schwarz and decay give
\[
 D_I \lesssim_N\int_{\R^d}|\widehat A(\zeta)|^2 \int_{I_0}(1+|\zeta+\rho\xi_I|)^{-N-2}\dd\rho\dd\zeta \lesssim_N 2^{-j}\int_{\R^d}|\widehat A(\zeta)|^2(1+d_I(\zeta))^{-N}\dd\zeta .
\]
For the second inequality let $-\rho_*\xi_I$ be the point nearest to $\zeta$
on $-I_0\xi_I$. At the minimizer $\rho_*$ we have
$(\rho-\rho_*)(\zeta+\rho_*\xi_I)\cdot\xi_I\ge0$ for $\rho\in I_0$, even if $\rho_*$ is an endpoint. Hence
\[
 |\zeta+\rho\xi_I|^2\ge d_I(\zeta)^2+2^{2j}|\rho-\rho_*|^2\qquad(\rho\in I_0).
\]
Thus $(1+|\zeta+\rho\xi_I|)^{-N-2}\le C_N(1+d_I(\zeta))^{-N}
(1+2^j|\rho-\rho_*|)^{-2}$. Integration in $\rho$ gives the factor $2^{-j}$.

Fix $\zeta\in\R^d$ and $u\ge0$. If $d_I(\zeta)\le u$, then $|\xi_I+\zeta/\rho|\le2u$ for some $\rho\in I_0$. Thus $\xi_I$ lies within $2u$ of the line through $0$ and $\zeta$ (any line through $0$ if $\zeta=0$). Since $|\xi_I|\le2^{j+2}$, the cylinder has length $O(2^j)$.
\par\noindent
Enlarging this cylinder by the cube diameter and dividing by $|I|$ gives
\[
 \#\{I\in\mathcal I_j:d_I(\zeta)\le u\}
 \lesssim\frac{(2^j+H^{-1})(u+H^{-1})^{d-1}}{H^{-d}}
 \lesssim 2^jH(1+u)^{d-1}.
\]
Indeed, the quotient equals $(2^jH+1)(1+Hu)^{d-1}$, where $2^jH\ge1$ and $H\le1$.
All the segments lie in $U_j$, since $|\xi_I|\in[2^j,2^{j+2}]$ and $\rho\in[1/2,2]$. Write $D_*\coloneqq1+\operatorname{dist}(\zeta,U_j)$. Then $1+d_I(\zeta)\ge D_*$ for every $I\in\mathcal I_j$.
For $b\ge0$ group the indices with $2^bD_*\le1+d_I(\zeta)<2^{b+1}D_*$. Taking $N=2d+2$ gives
\[
 \sum_{I\in \mathcal I_j}(1+d_I(\zeta))^{-N}
 \lesssim 2^j H\sum_{b=0}^{\infty}(2^bD_*)^{d-1-N}
 \lesssim 2^j H D_*^{-d-2}.
\]
Here $d-1-N=-d-3$ and $D_*\ge1$, hence $D_*^{-d-3}\le D_*^{-d-2}$. Multiplying by $2^{-j}|\widehat A(\zeta)|^2$ and integrating over $\R^d$ gives $H E_j(A)$: the factor $2^{-j}$ from the radial integral cancels the $2^j$ in the cylinder count. This proves \eqref{dil:segments}, hence \eqref{dil:samplebound}, and completes \Lemref{dil:sample}.
\end{proof}

The sampling bound now supplies \eqref{eq:dilation} in \Subsecref{dil:proof}, hence \eqref{bad:completelevel} in \Subsecref{bad:trunc}. The boundary argument in \Subsecref{bad:shells} then completes \Propref{prop:bad}.

\section{\texorpdfstring{Proof of \Propref{prop:good}}{Proof of Proposition 2.2}}\label{sec:good}
We prove the one-finite-exponent estimates in \Propref{prop:good}. For complete shells, \Lemref{lem:goodLtwo} gives the $L^2$ bound and \Lemref{lem:transpose} gives the weak $(1,1)$ bound for the vector-valued transpose, using the tail decomposition from the proof of \Lemref{lem:complete} and the estimate in \Lemref{prop:dilation} from \Secref{sec:bad}. Together with \Propref{prop:bad} and the boundary estimates, these yield the original maximal bounds at $P=1$, $P=2$ and $P\ge4$, and the remaining weak estimates follow by splitting at the distribution level.

\begin{lemma}\label{lem:goodLtwo}
Under the assumptions of \Propref{prop:good} with $P=2$, write $\vec f=(f,g_2,\ldots,g_m)$. Then
\begin{equation}\label{eq:good}
 \left\|\sup_{a,b\in\Z,\,a\le b}
 \left|\sum_{k=a}^b S_k^\Omega(\vec f)\right|\right\|_{L^2(\R^d)}
 \lesssim \|\Omega\|_{L\log L(\Sph^{md-1})}\|f\|_2\prod_{i=2}^m\|g_i\|_\infty .
\end{equation}
\end{lemma}

For a nonempty finite family $\mathfrak I$ of finite integer intervals set $\mathfrak T f\coloneqq\left(\sum_{k\in I} S_k^\Omega(f,\vec g)\right)_{I\in\mathfrak I}.$ For fixed $\vec g$, the linear operator $\mathfrak T=\mathfrak T_{\mathfrak I,\vec g}$ is uniformly bounded from $L^2(\R^d)$ to $L^2(\R^d;\ell^\infty(\mathfrak I))$ by \Lemref{lem:goodLtwo}. Pair with $\ell^1(\mathfrak I)$.
For $h\coloneqq(h_I)_{I\in\mathfrak I}$ let $H\coloneqq\sum_{I\in \mathfrak I}|h_I|$.
For $H\in L^2(\R^d)$ the transpose is defined by the bilinear pairing for $f\in L^2(\R^d)$
$\int_{\R^d}f(z)\mathfrak T'h(z)\dd z
=\sum_{I\in\mathfrak I}\int_{\R^d}(\mathfrak T f)_I(x)h_I(x)\dd x$.

In the pairing with $f$ change variables by $z=x-y_1$, $w_1=-y_1$,
and $w_i=y_i-y_1$ for $2\le i\le m$. With $\vec w\coloneqq(w_1,\ldots,w_m)$
we obtain $\vec y=\mathcal U\vec w$, where
\begin{align*}
 \mathcal U\vec w&\coloneqq(-w_1,w_2-w_1,\ldots,w_m-w_1),\qquad \mathcal U^2=\operatorname{Id},\;\text{and}\; |\det\mathcal U|=1,\\
 \mathfrak T'h(z)
 &=\sum_{I\in\mathfrak I}\sum_{k\in I}\int_{\R^{md}}
 K_\Omega(\mathcal U\vec w)\beta(2^{-k}|\mathcal U\vec w|)\,
 h_I(z-w_1)\prod_{i=2}^m g_i(z-w_i)\dd \vec w .
\end{align*}
Both the kernel and the cutoff depend on $\mathcal U\vec w$.
\begin{lemma}\label{lem:transpose}
Assume $\Omega$ satisfies \eqref{eq:kernel}, $\|\Omega\|_{L\log L(\Sph^{md-1})}\le1$, and $\|g_i\|_\infty\le1$ for $2\le i\le m$. For $H=\sum_{I\in\mathfrak I}|h_I|\in L^1(\R^d)$, the transpose defined by the preceding finite shell formula satisfies
\begin{equation}\label{good:transpose}
 \|\mathfrak T'h\|_{1,\infty}\lesssim\|H\|_1
\end{equation}
uniformly in the finite family $\mathfrak I$.
\end{lemma}

\subsection{\texorpdfstring{Proof of \Propref{prop:good}}{Proof of Proposition \ref*{prop:good}}}\label{good:prop}
\begin{proof}
For \eqref{good:all}, combine \Lemref{lem:goodLtwo} with the boundary estimate \eqref{good:boundary}. For \eqref{good:weakone}, use the $L^2$ bound on the good function and \Propref{prop:bad} on the bad function. The transpose bound in \Lemref{lem:transpose} then gives \eqref{good:largeP} by duality, from which \eqref{good:weakP} follows together with the weak endpoint.
By homogeneity we may normalize $\|\Omega\|_{L\log L(\Sph^{md-1})}=\|g_i\|_\infty=1$ for $2\le i\le m$, unless a norm vanishes, in which case the result is immediate. We first obtain \eqref{good:all}, then \eqref{good:weakone}, and finally \eqref{good:largeP} and \eqref{good:weakP}.

\noindent\textit{Partial shells.} Since $|\Omega|$ need not have mean zero, we control partial shells by directional maximal functions. For $\|g_i\|_\infty\le1$ set $\mathcal B(f,\vec g)\coloneqq\sup_{k\in\Z}S_k^{|\Omega|}(|f|,|\vec g|).$ In a radial interval $(\epsilon,R)$ the indices with
$[2^{k-2},2^{k+2}]\subseteq[\epsilon,R]$ are consecutive. We use zero for an empty sum. Every other contributing index satisfies $|k-\log_2 t|<2$ for $t=\epsilon$ or $R$, with at most four choices of $k$ per endpoint. Since $\beta\ge0$,
\begin{equation}\label{good:partial}
 T_\Omega^{**}(f,\vec g)
 \le \sup_{a,b\in\Z,\,a\le b}\left|\sum_{k=a}^b S_k^\Omega(f,\vec g)\right|
       +8\mathcal B(f,\vec g).
\end{equation}
For $1\le P<\infty$, Minkowski's inequality gives $\|S_k^{|\Omega|}(|f|,|\vec g|)\|_P\lesssim\|\Omega\|_1\|f\|_P\qquad(k\in\Z).$ Hence all finite annular integrals converge absolutely on a common set of full measure. Continuity in the radii gives measurability of $T_\Omega^{**}$.

For a unit vector $e\in\R^d$ define
\[
 M_e f(x)\coloneqq\sup_{r>0}\frac1{2r}\int_{-r}^r |f(x-te)|\dd t .
\]
For a Borel representative of $f$, rational radii give joint measurability in $(x,e)$. Indeed, monotone convergence as rational radii increase to $r$ preserves the supremum. For $\theta_1\ne0$ set $e=\theta_1/|\theta_1|$
and $t=\rho|\theta_1|$. Then
\[
 \int_{2^{k-2}}^{2^{k+2}}|f(x-\rho\theta_1)|\frac{\dd\rho}{\rho}
 =\int_{2^{k-2}|\theta_1|}^{2^{k+2}|\theta_1|}|f(x-te)|\frac{\dd t}{t}
 \lesssim M_e f(x).
\]
The set $\{\theta\in \Sph^{md-1}:\theta_1=0\}$ has measure zero. Polar coordinates give
\[
 \mathcal B(f,\vec g)(x)\lesssim
 \int_{\Sph^{md-1}}|\Omega(\theta)|M_{\theta_1/|\theta_1|}f(x)\dd\nu(\theta).
\]
By Jensen's inequality and the one-dimensional maximal theorem, for $2\le P<\infty$, $\|M_e f\|_P\le\|M_e(|f|^{P/2})\|_2^{2/P} \le C^{2/P}\|f\|_P.$ Minkowski's integral inequality gives, uniformly for $2\le P<\infty$,
\begin{align}
 \|\mathcal B(f,\vec g)\|_P
 &\lesssim\int_{\Sph^{md-1}}|\Omega(\theta)|\|M_{\theta_1/|\theta_1|}f\|_P\dd\nu(\theta)\notag\\
 &\lesssim\|\Omega\|_1\|f\|_P.\label{good:boundary}
\end{align}
Taking $P=2$ in \eqref{good:boundary} and applying \eqref{eq:good}
to the complete shells in \eqref{good:partial} proves \eqref{good:all}
by homogeneity in $g_2,\ldots,g_m$.

\noindent\textit{The weak endpoint.} Take $\|f\|_1=1$ and choose the maximal dyadic
cubes $Q$ with $\int_Q|f(x)|\dd x>|Q|$. Denote this family by $\mathcal Q$. Let $f_Q$ be the average of
$f$ on $Q$ and write $b_Q\coloneqq(f-f_Q)\one_Q$ and $f^0\coloneqq f-\sum_{Q\in \mathcal Q} b_Q$.
By differentiation and the bound on each parent average,
\[
 \|f^0\|_2^2\le \|f^0\|_\infty\|f^0\|_1\le 2^d,\qquad
 \sum_{Q\in \mathcal Q}|Q|\le1,\quad\text{and}\quad \|b_Q\|_1\le 2^{d+1}|Q|.
\]
Apply \eqref{good:all} to $f^0$. Since the normalization $\|\Omega\|_{L\log L}=1$ gives $\int_{\Sph^{md-1}}|\Omega(\theta)|\log(e+|\Omega(\theta)|)\dd\nu(\theta)\le1$, \Propref{prop:bad} applies under \eqref{bad:log} to $f-f^0$. Hence
\[
 |D_1(T_\Omega^{**}(f^0,\vec g))|\lesssim\|f^0\|_2^2\quad\text{and}\quad
 |D_{C_1}(T_\Omega^{**}(f-f^0,\vec g))|\lesssim1 .
\]
Thus $|D_C(T_\Omega^{**}(f,\vec g))|\lesssim1$ for $C=1+C_1$.
For $\lambda>0$ take $a^d=C/\lambda$, $f_a(x)\coloneqq a^df(ax)$, and $g_{i,a}(x)\coloneqq g_i(ax)$ for $2\le i\le m$. These dilations preserve the respective norms. Since $\TT(f_a,\vec g_a)(x)=a^d\TT(f,\vec g)(ax)$, we obtain $|D_\lambda(\TT(f,\vec g))|=a^d|D_C(\TT(f_a,\vec g_a))|\lesssim \lambda^{-1}.$ This proves \eqref{good:weakone}.

For $f,H\in L^2(\R^d)$, \eqref{eq:good} gives
\[
 \left|\int_{\R^d}f(z)\mathfrak T'h(z)\dd z\right|
 \le\int_{\R^d}H(x)\|\mathfrak T f(x)\|_{\ell^\infty}\dd x
 \lesssim\|H\|_2\|f\|_2 .
\]
This proves $\|\mathfrak T'h\|_2\lesssim\|H\|_2$.
\noindent\textit{The large-$P$ bound.} Let $4\le P<\infty$, $u\coloneqq P'\in(1,4/3]$, and $H\coloneqq\sum_{I\in\mathfrak I}|h_I|\in L^u$. Split every $h_I$ on the same set $D_\lambda(H)$. There $H\le\lambda^{1-u}H^u$, while on the complement $H^2\le\lambda^{2-u}H^u$. Thus we may use \eqref{good:transpose} on the first part and the $L^2$ estimate on the second. This gives
\[
 |D_{2\lambda}(\mathfrak T'h)|
 \lesssim \lambda^{-1}\int_{D_\lambda(H)}H(x)\dd x
       +\lambda^{-2}\int_{\R^d\setminus D_\lambda(H)}H(x)^2\dd x .
\]
Multiply by $u2^u\lambda^{u-1}$ and integrate over $\lambda>0$. For $H(x)>0$,
\[
 H(x)\int_0^{H(x)}\lambda^{u-2}\dd\lambda=\frac{H(x)^u}{u-1}
 \quad\text{and}\quad
 H(x)^2\int_{H(x)}^\infty\lambda^{u-3}\dd\lambda=\frac{H(x)^u}{2-u}.
\]
By Tonelli's theorem,
\[
 \|\mathfrak T'h\|_u^u
  \lesssim\left(\frac1{u-1}+\frac1{2-u}\right)\|H\|_u^u
  \lesssim P\|H\|_u^u ,
\]
since $(u-1)^{-1}=P-1$ and $(2-u)^{-1}\le3/2$. Hence $\|\mathfrak T'h\|_u\lesssim P^{1/u}\|H\|_u\le P\|H\|_u$.

For $f\in L^P$ set $W_I\coloneqq(\mathfrak T f)_I$ and $V\coloneqq\max_I|W_I|$. Each shell kernel is integrable and $\mathfrak I$ is finite. Hence $V\in L^P$. If $\|V\|_P>0$, choose the first maximizing interval $I(x)$ in a fixed ordering and take
\[
 h_I(x)\coloneqq\one_{\{I(x)=I\}}\frac{\overline{W_I(x)}\,V(x)^{P-2}}{\|V\|_P^{P-1}},
 \qquad H(x)=\frac{V(x)^{P-1}}{\|V\|_P^{P-1}},\;\text{and}\; \|H\|_u=1 .
\]
This choice is measurable and $\sum_{I\in\mathfrak I}W_Ih_I=V^P/\|V\|_P^{P-1}$. Since $u=P'$, the transpose identity gives
\[
 \|\mathfrak T f\|_{L^P(\R^d,\ell^\infty)}=\|V\|_P
 =\sum_{I\in\mathfrak I}\int_{\R^d}W_I(x)h_I(x)\dd x
 =\int_{\R^d}f(z)\mathfrak T'h(z)\dd z
 \lesssim P\|f\|_P .
\]
Monotone convergence over increasing families $\mathfrak I$ now controls all complete shells. Adding \eqref{good:boundary} in \eqref{good:partial} proves \eqref{good:largeP}.
\noindent\textit{The remaining exponents.} For $1<P<4$ we use the level $\lambda$ itself to split $f$. Apply \eqref{good:weakone} to $f\one_{D_\lambda(f)}$ and \eqref{good:largeP} at $P=4$ to $f\one_{\R^d\setminus D_\lambda(f)}$. Sublinearity gives
\[
 \lambda^P |D_{2\lambda}(T_\Omega^{**}(f,\vec g))|
 \lesssim\int_{D_\lambda(f)}\lambda^{P-1}|f(x)|\dd x
       +\int_{\R^d\setminus D_\lambda(f)}\lambda^{P-4}|f(x)|^4\dd x
   \le\|f\|_P^P .
\]
Taking the supremum over $\lambda>0$ gives $\|\TT(f,\vec g)\|_{P,\infty}\le2C^{1/P}\|f\|_P$ with $C$ independent of $1<P<4$. For $4\le P<\infty$, \eqref{good:largeP} gives the weak estimate by Chebyshev's inequality. Homogeneity yields \eqref{good:weakP} and completes \Propref{prop:good}.
\end{proof}

\subsection{\texorpdfstring{Proof of \Lemref{lem:goodLtwo}}{Proof of Lemma \ref*{lem:goodLtwo}}}\label{good:two}
\begin{proof}
To prove \eqref{eq:good}, use the frequency decomposition in~\Fullcite[Section~3]{CenA} in the pairing \eqref{good:pair}. Two disjoint groups of factors are controlled using \eqref{good:square} and \eqref{good:local}. Cancellation and the middle frequencies give \eqref{good:lowmid}, whereas Fourier decay and spatial localization give \eqref{good:high}. Summing these bounds over the angular levels yields the $L\log L$ factor. By countability and monotone convergence it suffices to work uniformly with nonempty finite families $\mathfrak I$ of integer intervals. Initially take bounded compactly supported $f_i$ and normalize by homogeneity:
\[
 \|\Omega\|_{L\log L(\Sph^{md-1})}=\|f_1\|_2=\|f_i\|_\infty=1
 \qquad (2\le i\le m),
\]
the case of a vanishing norm being immediate.
By the Luxemburg normalization in \Subsecref{sub:notation}, $\int_{\Sph^{md-1}}|\Omega(\theta)|\log(e+|\Omega(\theta)|)\dd\nu(\theta)\le1$.
For the frequency decomposition below, recall
\[
 \widehat{P_t h}(\xi)=\chi(2^{-t}\xi)\widehat h(\xi),\qquad \Delta_t=P_{t+1}-P_t\qquad(t\in\Z),
\]
where $\chi$ is the fixed radial cutoff equal to one on $B(0,1)$ and zero outside $B(0,2)$.
Order $\mathfrak I$ and let $I(x)$ be the first interval maximizing
$|\sum_{k\in I}S_k^\Omega(\vec f)(x)|$. This choice is measurable since the family is finite. For bounded compactly supported $h$ with $\|h\|_2=1$ set
\[
 h_k(x)\coloneqq h(x)\one_{\{k\in I(x)\}},\qquad
 H_{0,k}\coloneqq h_k,\quad\text{and}\quad H_{i,k}\coloneqq f_i\quad(1\le i\le m).
\]
Set $y_0=0$ and write
\[
 U(x)\coloneqq\sum_{k\in I(x)} S_k^\Omega(\vec f)(x)\quad\text{and}\quad
 |U(x)|=\max_{I\in\mathfrak I}\left|\sum_{k\in I}S_k^\Omega(\vec f)(x)\right|.
\]
Since $\mathfrak I$ is finite, $U$ is bounded and compactly supported. If $\|U\|_2>0$ we can take $h=\overline U/\|U\|_2$. It therefore suffices to bound
\begin{equation}\label{good:pair}
 \int_{\R^d}U(x)h(x)\dd x=
 \sum_{k\in\Z}\int_{\R^d}\int_{\R^{md}}
 K_\Omega(\vec y)\beta(2^{-k}|\vec y|)
 \prod_{i=0}^m H_{i,k}(x-y_i)\dd \vec y\dd x .
\end{equation}
Only $k\in\bigcup_{I\in\mathfrak I}I$ occur. At relative frequency $j=k+t$, we use cancellation for $j\le0$ and the estimates \eqref{good:lowmid} and \eqref{good:high} for $j>0$. The telescoping decomposition below supplies two band-pass factors for Cauchy--Schwarz. For each $k$ let $A_{k,t}$ be the $k$th integral in \eqref{good:pair}
with every $H_{i,k}$ replaced by $P_t H_{i,k}$. We use $\sum_{t=-N}^N(A_{k,t+1}-A_{k,t})=A_{k,N+1}-A_{k,-N}.$ By Plancherel, $\|P_{-N}h_k\|_2$ and $\|P_{-N}f_1\|_2$ tend to zero.
The functions $P_{-N}f_i$, $2\le i\le m$, stay uniformly bounded, hence $A_{k,-N}\to0$.
In $A_{k,N+1}$ replace the projections of $h_k$ and $f_1$ by $h_k$ and $f_1$ with an error tending to zero by $L^2$ convergence. For $2\le i\le m$ use $P_{N+1}f_i\to f_i$ at Lebesgue points with majorant
\[
 C|K_\Omega(\vec y)\beta(2^{-k}|\vec y|)|\,|h_k(x)f_1(x-y_1)| .
\]
Its integral over $\R^d\times\R^{md}$ is bounded by Cauchy--Schwarz in $x$ and the $L^1(\R^{md})$ bound for the shell kernel.

Telescope $A_{k,t+1}-A_{k,t}$ over $0\le i\le m$, with one factor $\Delta_t H_{u,k}$. Fix $c=c(m)\in\mathbb N$ with $m2^{1-c}<1$. Replacing all other projections by $P_{t-c}$ gives zero integral in $x$ for each $\vec y$. Indeed, the projected compactly supported functions are Schwartz and translations preserve Fourier support. A nonzero integral would require
\[
 \xi_0+\cdots+\xi_m=0\quad\text{and}\quad
 2^t\le|\xi_u|\le\sum_{\substack{0\le i\le m\\i\ne u}}|\xi_i|\le m2^{t-c+1}<2^t .
\]
Subtract the zero term and restore the other $m$ projections successively. Each term has $\Delta_t H_{u,k}$ and $(P_{t+r}-P_{t-c})H_{i,k}$, $i\ne u$, $r\in\{0,1\}$. Both multipliers are supported in $2^{t-c}\le|\xi|\le2^{t+2}$, and the remaining projections are low-pass. Thus at least one band-pass factor acts on $f_i$, $i\ge1$. For each such term let $P_{i,t}$ act on $H_{i,k}$ and write
$F_{0,t,k}\coloneqq P_{0,t}h_k\quad\text{and}\quad F_{i,t,k}=F_{i,t}\coloneqq P_{i,t}f_i\quad(1\le i\le m).$ For either band-pass projection $B_t$ we need the estimates
\begin{gather}
 \sum_{t\in\Z}\|B_t h_{j-t}\|_2^2\lesssim\|h\|_2^2\quad(j\in\Z)\;\text{and}\;
 \sum_{t\in\Z}\|B_t f_1\|_2^2\lesssim\|f_1\|_2^2,\label{good:square}\\
 \sum_{\substack{t\in\Z\\2^{-t}\le\ell(Q_0)}}\int_{Q_0}|B_t f_i(x)|^2\dd x
 \lesssim |Q_0|\|f_i\|_\infty^2
 \qquad(2\le i\le m).\label{good:local}
\end{gather}
Here $Q_0\subseteq\R^d$ is any cube.

The second bound in \eqref{good:square} follows from Plancherel and
finite overlap. For \eqref{good:local} apply this bound to $f_i\one_{3Q_0}$.
On $Q_0$ the rapid decay of the projection kernel gives
\[
 |B_t(f_i\one_{(3Q_0)^c})(x)|\lesssim
 \frac{2^{-t}}{\ell(Q_0)}\|f_i\|_\infty .
\]
The squares of these ratios sum to a constant over $2^{-t}\le\ell(Q_0)$.

For $h_{j-t}$ use duality to move the interval restriction outside the projections. For finitely supported $(v_t)_{t\in\Z}$ in $L^2(\R^d)$ set $V_t=B_t^*v_t$ and $V=\sum_tV_t$. The surviving indices form the $x$-dependent interval $j-I(x)\coloneqq\{j-k:k\in I(x)\}$. Taking the supremum over intervals gives
\[
 \left|\sum_{t\in\Z}\langle B_t h_{j-t},v_t\rangle\right|
 \le\|h\|_2\left\|\sup_{\substack{a,b\in\Z\\a\le b}}\left|\sum_{t=a}^bV_t\right|\right\|_2 .
\]
For $t\le b-2$ the Fourier support gives $P_b V_t=V_t$, while
$P_b V_t=0$ for $t\ge b+c+1$. Thus
\[
 \sum_{t=-\infty}^bV_t=P_bV+
 \sum_{t=b-c-3}^{b+c+3}\big(\one_{\{t\le b\}}V_t-P_bV_t\big).
\]
The first term is bounded by $CMV$, and finite overlap gives $\|V\|_2^2\lesssim\sum_{t\in\Z}\|v_t\|_2^2$. For the remainder $E_b$ we have
\[
 \|\sup_{b\in\Z}|E_b|\|_2^2\le\sum_{b\in\Z}\|E_b\|_2^2
 \lesssim\sum_{b\in\Z}\sum_{t=b-c-3}^{b+c+3}\|v_t\|_2^2\lesssim\sum_{t\in\Z}\|v_t\|_2^2 .
\]
Since every interval sum is a difference of two partial sums, we obtain
\[
 \left\|\sup_{\substack{a,b\in\Z\\a\le b}}\left|\sum_{t=a}^bV_t\right|\right\|_2
 \le2\left\|\sup_{b\in\Z}\left|\sum_{t=-\infty}^bV_t\right|\right\|_2
 \lesssim\|MV\|_2+\left\|\sup_{b\in\Z}|E_b|\right\|_2
 \lesssim\Big(\sum_{t\in\Z}\|v_t\|_2^2\Big)^{1/2}.
\]
Duality against finitely supported sequences and exhaustion give the first bound in \eqref{good:square}. The same proofs give \eqref{good:square} and \eqref{good:local}
for $2^{-t}\partial_\alpha B_t$, $1\le\alpha\le d$, since the rescaled
multipliers have the same support and uniform derivative bounds.

When a low-pass projection occurs, we control it by a maximal function. The local square bound \eqref{good:local} for its band-pass partner enters through the following implication, valid for $\omega_Q\ge0$ and $0\le W\in L^1(\R^d)$.
\begin{equation}\label{good:pack}
 \sum_{\substack{Q\in\mathcal D\\ Q\subseteq Q_0}}\omega_Q\le A|Q_0|\quad\text{for all dyadic }Q_0
 \quad\Longrightarrow\quad
 \sum_{Q\in \mathcal D} \omega_Q\inf_Q W\le A\int_{\R^d} W(x)\dd x .
\end{equation}
All infima are essential. For $\lambda>0$ sum over the maximal cubes
with $\inf_Q W>\lambda$. They exist since every such cube has measure
at most $\|W\|_1/\lambda$. If $\mathcal P_\lambda$ is the family of
maximal cubes, disjointness gives
\[
 \sum_{\substack{Q\in\mathcal D\\\inf_Q W>\lambda}}\omega_Q
 \le A\sum_{P\in\mathcal P_\lambda}|P|
 \le A\,|D_\lambda(W)|.
\]
Integrating in $\lambda\in(0,\infty)$ gives \eqref{good:pack}.

\noindent\textit{Cancellation for $j\le0$ and summation for $1\le j\le J$.}
In polar coordinates $\vec y=2^k\rho\theta$ the cutoff $\beta(\rho)$ restricts
$\rho$ to $[1/4,4]$. Write $\theta=(\theta_1,\ldots,\theta_m)$.
For fixed $\rho,\theta$ the shifts are $2^kv_i$, where
$v_i\coloneqq-\rho\theta_i$ for $i\ge1$ and $v_0\coloneqq0$.

When $j\le0$, subtract the product with all shifts set to zero. This product
is independent of $\theta$ and contributes zero since $\int_{\Sph^{md-1}}\Omega(\theta)\dd\nu(\theta)=0$. Remove the shifts $2^kv_i$ one at a time. Since $v_0=0$, only $1\le i\le m$ contribute. With $j=k+t$ we have
\[
 F_{i,t}(x+2^kv_i)-F_{i,t}(x)
 =2^j\int_0^1 v_i\cdot (2^{-t}\nabla F_{i,t})(x+\alpha2^kv_i)\dd\alpha.
\]
If $P_{i,t}$ is band-pass, we use the derivative estimates following \eqref{good:square}.
If $P_{i,t}$ is low-pass, $2^{-t}\nabla P_{i,t}$ has the same rescaled kernel decay as $P_{i,t}$.
For $1\le j\le J$ we keep the original product. It suffices in both
cases to prove, uniformly in fixed $v_0=0$ and $|v_i|\le4$,
\begin{equation}\label{good:translations}
 \sum_{\substack{k,t\in\Z\\ k+t\in\mathcal J}}
 \int_{\R^d}\prod_{i=0}^m |F_{i,t,k}(x+2^kv_i)|\dd x
 \lesssim |\mathcal J|,
\end{equation}
where $\mathcal J=\{j\}$ with $j\le0$ or $\mathcal J=\{1,\ldots,J\}$.
In the difference formula replace $F_{i,t}$ by $2^{-t}\partial_\gamma F_{i,t}$, $1\le\gamma\le d$, and $v_i$ by $\alpha v_i$. Each other shift is $2^kv_u$ or zero. For fixed $k,\rho,\theta,\alpha$ these translations are independent of $t$.

Only $h$ and $f_1$ have prescribed $L^2$ norms. We form two disjoint groups $\mathcal G_0,\mathcal G_1$ around their projections. Each contains one band-pass factor: if $P_{a,t}$ is band-pass take $\mathcal G_a=\{a\}$. Otherwise take $\mathcal G_a=\{a,i\}$, where $2\le i\le m$ and $P_{i,t}$ is band-pass. If both pairs are needed, there are two distinct such indices, by the two-frequency decomposition. With $X_i=|F_{i,t,k}(x+2^kv_i)|$ the remaining factors are uniformly bounded, and therefore $\prod_{i=0}^m X_i\lesssim\Big(\prod_{i\in\mathcal G_0}X_i\Big)\Big(\prod_{i\in\mathcal G_1}X_i\Big).$ The two groups are estimated separately below.

By Cauchy--Schwarz in $x,k,t$ we need a squared $L^2$ bound of $C|\mathcal J|$ for each group. For a single $F_{a,t,k}$, fix $j=k+t$ and use translation invariance and \eqref{good:square} before summing over $j\in\mathcal J$.

For a pair $(a,i)$ set $y=x+2^kv_a$ and $f_0=h$. The low-pass kernel decays at scale $2^{-t}$ and $|h_k|\le|h|$. For a dyadic cube $Q$ of side $2^{-t}$, summing over concentric dilates of $Q$ gives $|F_{a,t,k}(y)|\lesssim \inf_Q Mf_a\qquad (y\in Q).$ Indeed, each dilate is contained in a ball of comparable volume containing $Q$. Give $Q$ the weight
\[
 \omega_Q\coloneqq\sum_{\substack{k\in\Z\\ k+t\in\mathcal J}}\int_Q
       |F_{i,t}(y+2^k(v_i-v_a))|^2\dd y .
\]
To verify \eqref{good:pack} with $A=C|\mathcal J|$, first take $2^k\le\ell(Q_0)$. Fix $t$. For each of the at most $|\mathcal J|$ choices of $k$, the translated cubes $Q\subseteq Q_0$ of side $2^{-t}$ are disjoint and lie in $C Q_0$. Thus this part contributes at most
\[
 |\mathcal J|\sum_{\substack{t\in\Z\\2^{-t}\le\ell(Q_0)}}
       \int_{C Q_0}|F_{i,t}(y)|^2\dd y\lesssim|\mathcal J||Q_0|
\]
by \eqref{good:local}.

For $2^k>\ell(Q_0)$ reverse the order of summation. Fixing $k$ keeps the translated cubes inside $Q_0+2^k(v_i-v_a)$. The conditions $Q\subseteq Q_0$, $\ell(Q)=2^{-t}$, and $k+t\in\mathcal J$ imply $1<2^k/\ell(Q_0)\le 2^{k+t}\le 2^J$ when $\mathcal J=\{1,\ldots,J\}$. There are no such terms when $\mathcal J=\{j\}$ with $j\le0$. As $Q_0$ is dyadic, at most $J$ integer $k$ satisfy $\ell(Q_0)<2^k\le2^J\ell(Q_0)$. For each such $k$ the translated cube is fixed while $t$ varies. Since \eqref{good:local} holds for every cube, not only dyadic ones, we obtain
\[
 \sum_{\substack{k\in\Z\\\ell(Q_0)<2^k\le2^J\ell(Q_0)}}
 \sum_{\substack{t\in\Z\\2^{-t}\le\ell(Q_0)}}
 \int_{Q_0+2^k(v_i-v_a)}|F_{i,t}(y)|^2\dd y
 \lesssim J|Q_0|.
\]
By \eqref{good:pack} with $A=C|\mathcal J|$ and $W=(Mf_a)^2$,
the squared norm of the pair is at most
\[
 C\sum_{Q\in \mathcal D} \omega_Q\inf_Q (Mf_a)^2\lesssim|\mathcal J|\|Mf_a\|_2^2
 \lesssim|\mathcal J|\|f_a\|_2^2 .
\]
This proves \eqref{good:translations}.

Integrate \eqref{good:translations} over $[1/4,4]\times \Sph^{md-1}$ with respect to
$|\beta(\rho)|\dd\rho/\rho$ and $|\Omega(\theta)|\dd\nu(\theta)$ for $j\le0$, or $|\Theta(\theta)|\dd\nu(\theta)$ for $1\le j\le J$. With the factor $2^j$ from the difference formula at low frequencies, the respective bounds are
\begin{equation}\label{good:lowmid}
 C\|\Omega\|_1\sum_{j=-\infty}^02^j\quad\text{for }j\le0\quad\text{and}\quad
 CJ\|\Theta\|_1\quad\text{for }1\le j\le J .
\end{equation}
The second bound holds for any $\Theta\in L^1(\Sph^{md-1})$, since we integrate against $|\Theta(\theta)|\dd\nu(\theta)$.

\noindent\textit{High frequencies.} We first obtain decay on the Fourier side and then localize in space to retain that decay for bounded $f_2,\ldots,f_m$.
Fix $j=k+t>0$ and let $\Theta\in L^\infty(\Sph^{md-1})$. For each choice of the
projections above we claim that
\begin{equation}\label{good:high}
 \sum_{k\in\Z}\left|\int_{\R^d}\!\int_{\R^{md}}
 K_\Theta(\vec y)\beta(2^{-k}|\vec y|)
 \prod_{i=0}^m F_{i,j-k,k}(x-y_i)\dd \vec y\dd x\right|
 \lesssim2^{-2j/(3m)}\|\Theta\|_\infty .
\end{equation}
Normalize $\|\Theta\|_\infty=1$ (the zero case is immediate) and rescale the $k$th shell to $L(\vec y)=K_\Theta(\vec y)\beta(|\vec y|)$. Choose a band-pass slot $i_0\ge1$ and $\widehat L_j(\vec\xi)\coloneqq\widehat L(\vec\xi)\psi(2^{-j}\xi_{i_0})$, where the smooth annular $\psi$ equals one on $2^{-c}\le|\xi|\le4$. The rescaled $F_{i_0,t}(2^k\,\cdot)$ has Fourier support in $2^{j-c}\le|\xi|\le2^{j+2}$ ($j=k+t$). By Fubini the convolution in $y_{i_0}$ transfers to that factor as a multiplier equal to one at both signs of its frequencies. Thus the pairing is unchanged. This must precede spatial restriction, which may enlarge the Fourier support.

Uniformly in $j>0$ we have
\[
 |L_j(\vec y)|\lesssim_N(1+|\vec y|)^{-N},\qquad
 \|\widehat{L_j}\|_2\lesssim1,\quad\text{and}\quad \|\widehat{L_j}\|_\infty\lesssim2^{-j}.
\]
Convolution in $y_{i_0}$ leaves the other coordinates in the original compact support. Outside a fixed ball use rapid decay of $2^{jd}\check\psi(2^j\,\cdot)$, giving $C_N(1+|y_{i_0}|)^{-N}$ uniformly for $j>0$. Inside use $\|L\|_\infty\|\check\psi\|_1$. Plancherel gives the second bound. For the last, the radial integral is
\[
 \widehat L(\vec\xi)=|\Sph^{md-1}|\int_{\Sph^{md-1}}\Theta(\theta)
 \int_{1/4}^{4}e^{-2\pi i\rho\theta\cdot\vec\xi}\beta(\rho)
 \frac{\dd\rho}{\rho}\dd\nu(\theta).
\]
Integrating twice by parts when $|\theta\cdot\vec\xi|\ge1$ gives
\[
 |\widehat L(\vec\xi)|\lesssim\int_{\Sph^{md-1}}(1+|\theta\cdot\vec\xi|)^{-2}\dd\nu(\theta)
 \lesssim (1+|\vec\xi|)^{-1}.
\]
Indeed, for $\vec\xi\ne0$ the density of $\theta\cdot\vec\xi/|\vec\xi|$ is $c_{md}(1-u^2)^{(md-3)/2}$ for $|u|<1$. It is bounded on $[-1/2,1/2]$, and outside this interval the integrand is $O((1+|\vec\xi|)^{-2})$. On the support of the cutoff, $|\vec\xi|\gtrsim2^j$.

After H\"older's inequality we need the convolution of the $m+1$ factors $|\widehat U_i|^{\tau'}$ to be bounded. To use Plancherel on each factor, choose $\tau'$ by the relation $(m+1)\tau'/2=m$ in Young's inequality.
For $\tau\coloneqq2m/(m-1)$ and $\tau'\coloneqq2m/(m+1)$ we have $1/\tau+1/\tau'=1$ and $1-2/\tau=1/m$. Therefore
\[
 \|\widehat L_j\|_\tau
 \le\|\widehat L_j\|_2^{2/\tau}\|\widehat L_j\|_\infty^{1-2/\tau}
 \lesssim 2^{-j/m}.
\]
For $(U_0,\ldots,U_m)\in\mathcal S(\R^d)^{m+1}$ define
\[
 \Lambda_j(U_0,\ldots,U_m)\coloneqq
 \int_{\R^d}\int_{\R^{md}} L_j(\vec y)U_0(x)\prod_{i=1}^m U_i(x-y_i)\dd \vec y\dd x .
\]
Fourier inversion in each $U_i$, $1\le i\le m$, gives
\[
 \Lambda_j(U_0,\ldots,U_m)=
 \int_{\R^{md}}\widehat L_j(\vec\xi)\,
 \widehat U_0\Big(-\sum_{i=1}^m\xi_i\Big)
 \prod_{i=1}^m\widehat U_i(\xi_i)\dd\vec\xi .
\]
By H\"older's inequality with exponents $\tau,\tau'$ and Young's convolution inequality,
\begin{align*}
 |\Lambda_j(U_0,\ldots,U_m)|
 &\le \|\widehat{L_j}\|_\tau\left[\left(|\widehat U_0|^{\tau'}*\cdots*|\widehat U_m|^{\tau'}\right)(0)\right]^{1/\tau'}\\
 &\lesssim 2^{-j/m}\prod_{i=0}^m\|U_i\|_2.
\end{align*}
Indeed, for $r_0\coloneqq2/\tau'=(m+1)/m$, Plancherel and Young's inequality give
\begin{align*}
 \||\widehat U_i|^{\tau'}\|_{r_0}&=\|U_i\|_2^{\tau'}\quad(0\le i\le m),\qquad \frac{m}{r_0}-(m-1)=\frac1{m+1},\\
 \big\||\widehat U_0|^{\tau'}*\cdots*|\widehat U_{m-1}|^{\tau'}\big\|_{m+1}
 &\le\prod_{i=0}^{m-1}\|U_i\|_2^{\tau'}.
\end{align*}
Pair with $|\widehat U_m(-\cdot)|^{\tau'}\in L^{r_0}(\R^d)$, where $1/r_0+1/(m+1)=1$. The resulting bound extends to $U_i\in L^2(\R^d)$ by density. For compactly supported $L^2$ functions it also agrees with the integral defining $\Lambda_j$, since $L_j$ is bounded and all the factors are integrable on their bounded supports.

Now restrict each $U_i$ to $n_i+[0,1)^d$, $n_i\in\Z^d$, and group these cubes by
\[
 2^b\le1+\max_{1\le i\le m}|n_i-n_0|<2^{b+1},\qquad b\in\Z_{\ge0}.
\]
On the support of the product, $1+|\vec y|\gtrsim_d2^b$. The spatial decay of $L_j$ and the substitution $z_0=x$ and $z_i=x-y_i$ for $i\ge1$ give
\[
 |\Lambda_j(U_0,\ldots,U_m)|\lesssim_N2^{-bN}\prod_{i=0}^m\|U_i\|_1 .
\]
For functions supported in $Q_i=n_i+[0,1)^d$, approximation in $L^2$ also gives convergence in $L^1$. Both estimates therefore hold on the common dense domain of bounded functions supported in these cubes. For the fixed cubes, the form acts on functions supported in the respective cubes. The two bounds concern the same form on the intersection of the product spaces. Multilinear Riesz--Thorin interpolation with $\vartheta=2/3$ and $1/(3/2)=1-\vartheta+\vartheta/2$ gives
\[
 |\Lambda_j(U_0,\ldots,U_m)|\lesssim_N
 2^{-2j/(3m)}2^{-bN/3}\prod_{i=0}^m\|U_i\|_{3/2}.
\]
For fixed $n_0$ there are at most $C2^{bmd}$ choices of $(n_1,\ldots,n_m)$.
All $m+1$ cubes lie in a common cube of side $C2^b$ centered at the first.
Replacing each local $L^{3/2}(Q_i)$ norm by the $3/2$ average over this larger
cube costs at most $C2^{2bd/3}$ for each $U_i$. Choose $N>3md+2d(m+1)+6$. The decay after counting the tuples of cubes and enlarging their averages is $2^{-bN/3}2^{bmd}2^{2bd(m+1)/3}\le 2^{-2b}.$ 

In \eqref{good:high} set $U_i(x)\coloneqq F_{i,j-k,k}(2^kx)$. The slots $U_0,U_1$ lie in $L^2(\R^d)$ and the others are bounded. Since $L_j\in L^1(\R^{md})$, Cauchy--Schwarz in $x$ ensures absolute integrability. Partition $x,x-y_1,\ldots,x-y_m$ into unit cubes and interpolate the resulting local forms. Homogeneity cancels the $\vec y$ Jacobian, while the $x$ Jacobian is $2^{kd}=|Q|$ for $Q=2^k(n_0+[0,1)^d)$. Write $Q^*\coloneqq C2^bQ$ and $\langle u\rangle_{Q,r}\coloneqq(|Q|^{-1}\int_Q|u(x)|^r\dd x)^{1/r}$. For fixed $b$ the contribution is at most
\begin{equation}\label{good:cells}
 C2^{-2j/(3m)-2b}\sum_{k\in\Z}\sum_{\substack{Q\in\mathcal D\\\ell(Q)=2^k}}
 |Q|\prod_{i=0}^m\langle F_{i,j-k,k}\rangle_{Q^*,3/2},
\end{equation}
where $Q$ runs over the dyadic grid.

We return to the two groups in \eqref{good:translations}, now applying Cauchy--Schwarz in $(k,Q)$ with weights $|Q|$. When $F_{a,j-k,k}$ stands alone for $a\in\{0,1\}$, the overlap of the cubes $Q^*$ at fixed $k$ is at most $C|Q^*|/|Q|$. Increasing the averaging exponent to two and using \eqref{good:square}, we obtain
\[
 \sum_{k\in\Z}\sum_{\substack{Q\in\mathcal D\\\ell(Q)=2^k}}|Q|\langle F_{a,j-k,k}\rangle_{Q^*,3/2}^2
 \lesssim\sum_{k\in\Z}\|F_{a,j-k,k}\|_2^2\lesssim1.
\]
For a pair $(a,i)$ the low-pass projection $F_{a,j-k,k}$ satisfies $\langle F_{a,j-k,k}\rangle_{Q^*,3/2}\lesssim\inf_Q M_{3/2}f_a .$ Indeed, Jensen's inequality bounds $|F_{a,j-k,k}|^{3/2}$ by
$C\varphi_w*|f_a|^{3/2}$, where $w\coloneqq2^{k-j}$ and
$\varphi_w(x)\coloneqq w^{-d}(1+|x|/w)^{-2d-2}$.
A projection at scale $2^cw$ changes the majorant by a factor depending
only on $c=c(m)$. For $z\in Q$ we have
\[
 \frac1{|Q^*|}\int_{Q^*}\varphi_w(x-y)\dd x
 \lesssim\frac1{|Q^*|}\left(1+\frac{|y-z|}{\ell(Q^*)}\right)^{-d-1}.
\]
If $|y-z|\le 2\sqrt d\,\ell(Q^*)$, use $\|\varphi_w\|_1\lesssim1$. Otherwise use $|x-y|\ge|y-z|/2$ and $w\le\ell(Q^*)$. Sum the averages of $|f_a|^{3/2}$ on $2^rQ^*$ with weights $C2^{-r}$ for $r\ge0$. Each cube lies in a ball of comparable volume containing $z$.

Set $\omega_Q\coloneqq|Q|\langle F_{i,j-k}\rangle_{Q^*,2}^2$ for the band-pass slot. Among $Q\subseteq Q_0$, only $O(1+b)$ generations have $\ell(Q^*)>\ell(Q_0)$, each bounded by $C|Q_0|$ using $L^\infty$. Otherwise $Q^*\subseteq3Q_0$. At fixed $k$, overlap is at most $C|Q^*|/|Q|$ since the relevant $Q$ have disjoint interiors and lie in a cube of volume comparable to $|Q^*|$, canceling the volume ratio. Since $2^{k-j}\le\ell(Q_0)$, \eqref{good:local} gives
\[
 \sum_{\substack{Q\in\mathcal D\\ Q\subseteq Q_0}}\omega_Q
 \lesssim (1+b)|Q_0|+\sum_{\substack{k\in\Z\\2^{k-j}\le\ell(Q_0)}}
            \int_{3Q_0}|F_{i,j-k}(y)|^2\dd y
 \lesssim(1+b)|Q_0|.
\]
Set $W=(M_{3/2}f_a)^2$. Raising the second averaging exponent to $2$ bounds the squared norm of the pair by $C\sum_{Q\in\mathcal D}\omega_Q\inf_Q W$. Apply \eqref{good:pack} with $A=C(1+b)$. By the maximal theorem on $L^{4/3}(\R^d)$,
\[
 \int_{\R^d}W(x)\dd x=\|M(|f_a|^{3/2})\|_{4/3}^{4/3}
 \lesssim \|f_a\|_2^2 .
\]
Thus each pair has squared norm at most $C(1+b)$. Cauchy--Schwarz for the
two groups bounds the sum over $k,Q$ in \eqref{good:cells} by $C(1+b)$.
Since $\sum_{b=0}^{\infty}(1+b)2^{-2b}=(1-1/4)^{-2}=16/9$, the loss in the Carleson bound is summable over the spatial separation parameter $b$. This proves \eqref{good:high}.

\noindent\textit{Summing the levels of $\Omega$.}
Only the range $j\le0$ uses the mean zero of $\Omega$.
For $j>0$ we split $\Omega$ into levels. On level $u$ the first $J_u$ terms contribute $O(J_u\|\Theta_u\|_1)$ by \eqref{good:lowmid}. Choosing $J_u$ proportional to $u+1$ produces the logarithm and makes the tail in \eqref{good:high} summable. Set
\[
 \Theta_0\coloneqq\Omega\one_{\{|\Omega|<2\}},\qquad
 \Theta_u\coloneqq\Omega\one_{\{2^u\le|\Omega|<2^{u+1}\}}\quad(u\ge1),\;\text{and}\;
 J_u\coloneqq3m(u+1).
\]
For every $u\ge0$ use \eqref{good:lowmid} up to $j=J_u$ and
\eqref{good:high} for $j>J_u$. Since $2^{u+1-2J_u/(3m)}=2^{-u-1}$,
the total for $j>0$ is at most
\[
 C\sum_{u=0}^{\infty}\left(J_u\|\Theta_u\|_1+2^{u+1-2J_u/(3m)}\right)
 \lesssim \int_{\Sph^{md-1}}|\Omega(\theta)|\log(e+|\Omega(\theta)|)\dd\nu(\theta)
       +\sum_{u=0}^{\infty}2^{-u-1}\lesssim1.
\]
Here $J_u\lesssim_m\log(e+|\Omega|)$ on $\{\Theta_u\ne0\}$.

For $|t|\le N$, Cauchy--Schwarz in $x$ for the projected $h_k,f_1$ gives continuity in $\Omega\in L^1(\Sph^{md-1})$. Hence expand $\Omega=\sum_{u=0}^{\infty}\Theta_u$ for $j>0$. Restriction only decreases the nonnegative sums in \eqref{good:translations} and \eqref{good:high}. Let $N\to\infty$ in the telescoping identity to bound \eqref{good:pair} uniformly in $\mathfrak I$.

Fix $\mathfrak I$ and $b=\max\bigcup_{I\in\mathfrak I} I$. On $B(0,L)$ replace $f_i$ for $i\ge2$ by $f_i\one_{B(0,L+2^{b+2})}$, preserving both shell integrals and $L^\infty$ bounds since $|y_i|\le2^{b+2}$. Approximate only $f_1$ by bounded compactly supported functions in $L^2$, using Minkowski:
\[
 \|S_k^\Omega(\vec f)\|_2
 \lesssim\|\Omega\|_1\|f_1\|_2\prod_{i=2}^m\|f_i\|_\infty.
\]
For fixed $\mathfrak I$ the sum of the errors over $k\in\bigcup_{I\in\mathfrak I}I$ tends to zero in $L^2(\R^d)$ and dominates the error in the maximum. The resulting bound on $B(0,L)$ is independent of $L$ and $\mathfrak I$. Letting $L\to\infty$ and exhausting the finite integer intervals proves \Lemref{lem:goodLtwo}.
\end{proof}

\subsection{\texorpdfstring{Proof of \Lemref{lem:transpose}}{Proof of Lemma \ref*{lem:transpose}}}\label{good:single}
\begin{proof}
We prove the transpose endpoint \eqref{good:transpose} by a vector-valued Calder\'on--Zygmund decomposition of $H$. The good part uses \Lemref{lem:goodLtwo}. For the bad part, we reuse the angular tail and small-density decomposition from the proof of \Lemref{lem:complete}, applying \Lemref{prop:dilation} with the transformed kernel and cutoff. The bad functions already encode interval membership, allowing us to estimate their sum directly. The final dyadic rescaling removes the normalization of the distribution level.
By homogeneity assume $\|\Omega\|_{L\log L}=\|g_i\|_\infty=1$ for $2\le i\le m$. The pairing and \Lemref{lem:goodLtwo} give $\|\mathfrak T'h\|_2\lesssim\|H\|_2$. We now prove the uniform weak estimate.

For $1\le u<\infty$ and $H\in L^u(\R^d)$, Minkowski's inequality and $\|g_i\|_\infty=1$ give
\[
 \left\|\sum_{I\in\mathfrak I}\sum_{k\in I}
 \int_{\R^{md}}|K_\Omega(\mathcal U\vec w)|\beta(2^{-k}|\mathcal U\vec w|)\,|h_I(\,\cdot-w_1)|\dd \vec w\right\|_u
 \lesssim \|\Omega\|_1\sum_{I\in\mathfrak I}\#I\,\|h_I\|_u .
\]
This estimate justifies Fubini for $f\in L^{u'}$ and identifies the same transpose for every $u$. We next obtain a bound uniform in the number and lengths of the intervals.

Normalize $\|H\|_1=1$ and work at height $C_0$. Let $\mathcal Q$ be the maximal dyadic cubes with $\int_Q H>|Q|$. Replace $h_I$ by $(h_I)_Q$ on $Q$ and keep it elsewhere, denoting the result by $h_I^0$. Set $b_{Q,I}\coloneqq(h_I-(h_I)_Q)\one_Q$. Maximality gives $\sum_I|(h_I)_Q|\le|Q|^{-1}\int_QH\le2^d$, while $H\le1$ a.e. outside the cubes. Since $\|\sum_{I\in\mathfrak I}|h_I^0|\|_1\le1$,
\[
 \sum_{Q\in \mathcal Q}|Q|\le1,\qquad
 \sum_{I\in \mathfrak I}\|b_{Q,I}\|_1\le2\int_Q H(x)\dd x\le2^{d+1}|Q|,\;\text{and}\;
 \left\|\sum_{I\in \mathfrak I}|h_I^0|\right\|_2^2\le2^d .
\]
The $L^2(\R^d)$ estimate for $\mathfrak T'$ gives
$|D_1(\mathfrak T'h^0)|\lesssim\|\sum_{I\in\mathfrak I}|h_I^0|\|_2^2\lesssim1$.
For the remaining term set
\[
 Z\coloneqq\mathfrak T'(h-h^0)\quad\text{and}\quad
 G\coloneqq\left(\bigcup_{Q\in\mathcal Q} C_*Q\right)^c,\qquad C_*>20+4\sqrt d .
\]
We have $|G^c|\le C_*^d$. It suffices to prove
\begin{equation}\label{good:badpair}
 \int_E|Z(z)|\dd z\lesssim 1+\sqrt X
 \qquad (E\subseteq G\;\text{and}\;1\le X=|E|<\infty).
\end{equation}
Indeed, take $E=G\cap B(0,L)\cap D_1(Z)$. If $X\ge1$, then
$X\le\int_E|Z(z)|\dd z\lesssim1+\sqrt X$. Hence $X\lesssim1$ uniformly
in $L>0$. Letting $L\to\infty$ and adding $|G^c|$ gives $|D_1(Z)|\lesssim1$.

If $z\in G$ and $z-w_1\in Q$, then $(C_*-1)\ell(Q)/2\le |w_1|\le|\mathcal U\vec w|\le4\cdot2^k$ on the shell. Hence $2^k\ge\ell(Q)$. For each integer $l\ge0$ set
\[
 k(Q)\coloneqq l+\log_2\ell(Q),\qquad R_Q\coloneqq2^{k(Q)},\;\text{and}\;
 b_{Q,l}\coloneqq\sum_{\substack{I\in\mathfrak I\\ k(Q)\in I}} b_{Q,I}.
\]
The membership condition is independent of the integration variable, so cancellation is preserved:
\[
 \int_Q b_{Q,l}(z)\dd z=\sum_{I:\,k(Q)\in I}\int_Q b_{Q,I}(z)\dd z=0,\qquad
 \|b_{Q,l}\|_1\le\sum_{I\in\mathfrak I}\|b_{Q,I}\|_1\le 2^{d+1}|Q|.
\]
Write
\[
 S_k^{F,\mathcal U}(b,\vec g)(z)\coloneqq
 \int_{\R^{md}}K_F(\mathcal U\vec w)\beta(2^{-k}|\mathcal U\vec w|)
    b(z-w_1)\prod_{i=2}^m g_i(z-w_i)\dd \vec w .
\]
The sum of the $L^1(\R^d)$ norms of the absolute shell integrals is at most $C\|\Omega\|_1\sum_{I\in\mathfrak I}\#I\sum_{Q\in\mathcal Q}\|b_{Q,I}\|_1<\infty$. We may thus group by $l$ and obtain
\[
 Z(z)=\sum_{l=0}^{\infty}\sum_{Q\in \mathcal Q} S_{k(Q)}^{\Omega,\mathcal U}(b_{Q,l},\vec g)(z)
 \qquad\text{for a.e. }z\in G .
\]

The sum over intervals is already in $b_{Q,l}$, so \eqref{bad:ordered} is unnecessary. As in \Lemref{lem:complete} set $\sigma_0=1/128$ and $\Omega_l=\Omega\one_{\{|\Omega|\le2^{\sigma_0 l}\}}$. For $s>0$ at most $C_{\sigma_0}\log(e+s)$ integers $l\ge0$ satisfy $2^{\sigma_0 l}<s$. By $|\det\mathcal U|=1$ and $\sum_{Q\in\mathcal Q}\|b_{Q,l}\|_1\lesssim1$, polar coordinates give
\[
 \sum_{l=0}^{\infty}\sum_{Q\in \mathcal Q}\|S_{k(Q)}^{\Omega-\Omega_l,\mathcal U}(b_{Q,l},\vec g)\|_1 \lesssim\sum_{l=0}^{\infty}\|\Omega-\Omega_l\|_1 \lesssim\int_{\Sph^{md-1}}|\Omega(\theta)|\log(e+|\Omega(\theta)|)\dd\nu(\theta)\le1.
\]
Fix $l$ and let $W_Q\coloneqq S_{k(Q)}^{\Omega_l,\mathcal U}(b_{Q,l},\vec g)$,
$B_Q\coloneqq B(c_Q,C_1R_Q)$, where $c_Q$ is the center of $Q$ and $C_1>8+\sqrt d$.
On the shell $|w_1|\le4R_Q$ and $|w_i|\le|w_i-w_1|+|w_1|\le8R_Q$
for $i\ge2$. Integration in $w_2,\ldots,w_m$ and then in $w_1$ gives $|W_Q(z)|\lesssim 2^{\sigma_0 l}R_Q^{-d}\|b_{Q,l}\|_1\one_{B_Q}(z).$ For $E$ in \eqref{good:badpair} define
\[
 \mathcal H_l\coloneqq\{Q\in\mathcal Q:|E\cap B_Q|>2^{-l/16}|B_Q|\}\quad\text{and}\quad
 V\coloneqq\bigcup_{Q\in\mathcal H_l}3B_Q .
\]
As in \eqref{bad:small}, the pointwise bound and $V\subseteq\{M\one_E>4^{-d}2^{-l/16}\}$ yield
\[
 \sum_{Q\in\mathcal Q\setminus\mathcal H_l}\int_E|W_Q(z)|\dd z
 \lesssim2^{(\sigma_0-1/16)l}\quad\text{and}\quad |V|\lesssim 2^{l/16}X .
\]

For $Q\in\mathcal H_l$ we pair the sum with $|\varphi|\le\one_E$ before taking absolute values. Since $z\in B_Q$ and $|w_i|\le8R_Q$ imply $z-w_i\in3B_Q$, we may replace $g_i$ by $g_i\one_V$ for $2\le i\le m$. To apply \eqref{eq:dilation}, expand $\beta$ as in \eqref{eq:rho}. The substitution
\[
 u=z-w_1,\qquad \vec w=R_Q\rho\,\mathcal L \vec t,\quad\text{and}\quad
 \mathcal L \vec t=(t_1,t_1-t_2,\ldots,t_1-t_m)
\]
gives
\[
 z=u+R_Q\rho t_1,\qquad z-w_i=u+R_Q\rho t_i\quad(i\ge2),\quad\text{and}\quad
 \mathcal U\mathcal L=-\operatorname{Id}.
\]
In particular, $\mathcal U\vec w=-R_Q\rho \vec t$. The Jacobian $(R_Q\rho)^{md}$ cancels the homogeneous factor in $K_{\Omega_l}(\mathcal U\vec w)$. In \Lemref{prop:dilation} take $n=m$ and
\[
 B_l(\vec t)\coloneqq K_{\Omega_l}(-\vec t)\beta_0(|\vec t|),\qquad
 G_1\coloneqq\varphi,\;\text{and}\; G_i\coloneqq g_i\one_V\quad(2\le i\le m).
\]
The $G_i$ are independent of $Q$, and
\[
 \int_E\varphi(z)\sum_{Q\in\mathcal H_l}W_Q(z)\dd z
 =\sum_{Q\in\mathcal H_l}\int_Q b_{Q,l}(u)\mathcal A_{k(Q)}(u)\dd u.
\]
All $G_i$ have $L^\infty(\R^d)$ norm at most one. Moreover,
\[
 \|B_l\|_2\lesssim2^{\sigma_0 l}\quad\text{and}\quad
 \sum_{i=1}^m\|G_i\|_2\le\sqrt X+(m-1)|V|^{1/2}\lesssim 2^{l/32}\sqrt X .
\]
Since $\sum_{Q\in\mathcal H_l}|Q|\le1$, \eqref{eq:dilation} bounds the pairing by
$C2^{(-1/8+\sigma_0+1/32)l}\sqrt X\le C2^{-l/16}\sqrt X$.
Taking the supremum over $\varphi$ controls the integral over $E$. We add the discarded part of $\Omega$ and sum in $l$ to obtain
\[
 \int_E|Z(z)|\dd z
 \lesssim 1+\sum_{l=0}^{\infty}\big(2^{(\sigma_0-1/16)l}+2^{-l/16}\sqrt X\big)
 \lesssim 1+\sqrt X .
\]
This proves \eqref{good:badpair}. Together with the estimate for
$\mathfrak T'h^0$ it gives the fixed-height bound with $C_0=2$.

For $\lambda>0$ choose $n\in\Z$ with $C_0\le2^{nd}\lambda<2^d C_0$. Dyadic rescaling sends shell $k$ to $k-n$. Set
\[
 h_{I-n}^{(n)}(x)\coloneqq 2^{nd}h_I(2^nx),\qquad
 g_i^{(n)}(x)\coloneqq g_i(2^nx),\quad\text{and}\quad
 \mathfrak I-n\coloneqq\{I-n:I\in\mathfrak I\}.
\]
The $L^1(\ell^1)$ norm of $h^{(n)}$ is one. Since $\beta(2^{-(k-n)}|\mathcal U\vec w|)=\beta(2^{-k}|\mathcal U(2^n\vec w)|)$, changing variables gives $\mathfrak T'_{\mathfrak I-n,\vec g^{(n)}} h^{(n)}(z) =2^{nd}\mathfrak T'_{\mathfrak I,\vec g}h(2^nz).$ Since $2^{nd}\lambda\ge C_0$, the fixed-height bound gives
\[
 |D_\lambda(\mathfrak T'h)|
 =2^{nd}\big|D_{2^{nd}\lambda}(\mathfrak T'_{\mathfrak I-n,\vec g^{(n)}} h^{(n)})\big|
 \lesssim2^{nd}\lesssim\lambda^{-1}.
\]
Homogeneity gives \eqref{good:transpose}, proving \Lemref{lem:transpose}.
\end{proof}

With \eqref{eq:good} and \eqref{good:transpose} established, the boundary and endpoint arguments in \Subsecref{good:prop} give all four estimates of \Propref{prop:good}.

\section{\texorpdfstring{Proof of \Propref{prop:upper}}{Proof of Proposition 2.3}}\label{sec:upper}
Recall $a_i=1/p_i$, $s_j=\sum_{i=1}^j a_i$ ($1\le i,j\le m$), and $s=s_m=1/p$. For $p_2>1$, the critical threshold is $r$ in \eqref{eq:r}.
We establish the maximal estimate in \Propref{prop:upper} first and then deduce convergence with independent radii. The estimates in \Propref{prop:bad} and \Propref{prop:good} give the bounds at the vertices, and the convex decomposition in \Lemref{lem:convexvectors} is used both in the interpolation proof of \Lemref{lem:finite} and in the annular estimate of \Lemref{lem:outer}. We then use
\[
 \Lemref{lem:finite}\ \text{and}\ \Lemref{lem:outer}\Longrightarrow\Propref{prop:upper}.
\]
The first lemma controls finite maxima uniformly, the second supplies a common set for the actual annular integrals and the outer limit. The inner Cauchy criterion follows by approximation using the resulting maximal estimate.

For a nonempty finite set $\mathfrak R\subseteq\{(\epsilon,R):0<\epsilon<R<\infty\}$ define
\[
 U_{\mathfrak R}(\vec f)(x)\coloneqq
 \max_{(\epsilon,R)\in\mathfrak R}|T_{\Omega,\epsilon,R}(\vec f)(x)|.
\]

\begin{lemma}\label{lem:finite}
Under the assumptions on the exponents and the kernel in \Propref{prop:upper}, for compactly supported simple functions $f_1,\ldots,f_m$ one has
\begin{equation}\label{eq:closed}
 \|U_{\mathfrak R}(\vec f)\|_{p,\infty}
 \lesssim_{m,d}
 \prod_{i=1}^m\|f_i\|_{p_i}
 \begin{cases}
 (1+p)\|\Omega\|_{L\log L(\Sph^{md-1})},&0<s\le1,\\
 \max(b,b')\|\Omega\|_b,&s>1\quad\text{and}\quad r\le b<\infty .
 \end{cases}
\end{equation}
uniformly in $\mathfrak R$.
\end{lemma}

\begin{lemma}\label{lem:outer}
Under the hypotheses of \Propref{prop:upper}, on a common set of full measure in $\R^d$ one has
\begin{equation}\label{conv:outside}
 \int_{\{\vec y\in\R^{md}:\,|\vec y|>\epsilon\}}
 |K_\Omega(\vec y)|\prod_{i=1}^m|f_i(x-y_i)|\dd \vec y<\infty
 \qquad\text{for every }\epsilon>0 .
\end{equation}
\end{lemma}

\begin{lemma}\label{lem:convexvectors}
Let $\vec p$ satisfy \eqref{eq:exps} with $p_2>1$ and $s>1$, and write $a_i=1/p_i$. If $r\le b<\infty$, then $a$ is a convex combination of at most $m$ vectors having one coordinate equal to $1$ and every other coordinate in $[0,1/b']$.
\end{lemma}

\subsection{\texorpdfstring{Proof of \Propref{prop:upper}}{Proof of Proposition \ref*{prop:upper}}}\label{sec:upperproof}\label{sec:pvproof}
\begin{proof}
We first pass from \eqref{eq:closed} in \Lemref{lem:finite} to \eqref{eq:maxaux}, using \eqref{conv:outside} in \Lemref{lem:outer} and Fatou's lemma for finite maxima. The same maximal estimate controls the inner oscillation through \eqref{conv:osc}. The exterior integral then gives the independent-radius limit, and a telescoping difference yields continuity in the product norms.
\noindent\textit{The maximal estimate.} By \Lemref{lem:outer}, all integrals in \eqref{conv:outside} exist on a common set of full measure. Dominated convergence (with lower cutoff $\epsilon/2$ near $\epsilon>0$) gives continuity in the radii. Thus rational radii suffice.

Choose compactly supported simple functions $f_i^{(n)}$ such that
\[
 |f_i^{(n)}|\le|f_i|,\quad f_i^{(n)}\to f_i\ \text{a.e.},\quad \|f_i^{(n)}\|_{p_i}\le\|f_i\|_{p_i}\qquad(1\le i\le m).
\]
On the common full-measure set of \eqref{conv:outside}, translated exceptional sets of $\vec y$ are null by Fubini, and the integrable majorant in \eqref{conv:outside} gives
\[
 T_{\Omega,\epsilon,R}(\vec f^{(n)})(x)\longrightarrow T_{\Omega,\epsilon,R}(\vec f)(x)
 \qquad(0<\epsilon<R<\infty).
\]
For finite $\mathfrak R$, take the maximum and recall the distribution function and weak quasi-norm in \eqref{eq:dist}:
\[
 d_U(\lambda)=|D_\lambda(U)|=|\{x\in\R^d:|U(x)|>\lambda\}|,\qquad
 \norm U_{p,\infty}=\sup_{\lambda>0}\lambda d_U(\lambda)^{1/p}.
\]
Fatou's lemma at each $\lambda>0$ gives
\[
 d_{U_{\mathfrak R}(\vec f)}(\lambda)
 \le\liminf_{n\to\infty}d_{U_{\mathfrak R}(\vec f^{(n)})}(\lambda).
\]
By \eqref{eq:closed}, the bound is uniform in $n$. Let $\mathfrak R_N$ increase to all pairs of positive rational radii $\epsilon<R$. Then
\[
 D_\lambda(U_{\mathfrak R_N}(\vec f))\uparrow D_\lambda(\TT(\vec f))\qquad(\lambda>0)
\]
and hence
\begin{align*}
 \|\TT(\vec f)\|_{p,\infty}
 &=\sup_{\lambda>0}\sup_{N\ge1}\lambda |D_\lambda(U_{\mathfrak R_N}(\vec f))|^{1/p}\\
 &=\sup_{N\ge1}\|U_{\mathfrak R_N}(\vec f)\|_{p,\infty}.
\end{align*}
Thus \eqref{eq:closed} holds for $\TT$. For $s\le1$, $1+p\le2p$, giving \eqref{eq:maxaux}.

\noindent\textit{Convergence.} By \eqref{conv:outside}, $T_{\Omega,R}(\vec f)\to0$ as $R\to\infty$. Since $T_{\Omega,u}-T_{\Omega,v}=T_{\Omega,u,v}$, the Cauchy criterion at zero reduces to
\[
 \mathcal O(\vec f)(x)\coloneqq \lim_{\delta\downarrow0}
 \sup_{0<u<v<\delta}|T_{\Omega,u,v}(\vec f)(x)|=0
 \qquad\text{for a.e. }x\in\R^d .
\]
The supremum over rational $u,v$ shows measurability.
For $\vec h\in C_c^\infty(\R^d)^m$, \eqref{eq:kernel} gives
\[
 |T_{\Omega,u,v}(\vec h)(x)|
 \le\int_{\{\vec y\in\R^{md}:\,u<|\vec y|<v\}}|K_\Omega(\vec y)|
 \left|\prod_{i=1}^m h_i(x-y_i)-\prod_{i=1}^m h_i(x)\right|\dd\vec y
 \lesssim_{\vec h,m,d}\|\Omega\|_1(v-u).
\]
Hence $\mathcal O(\vec h)=0$.
For two families of functions $\vec f$ and $\vec h$ write
$\vec w_i\coloneqq (h_1,\ldots,h_{i-1},f_i-h_i,f_{i+1},\ldots,f_m)$.
Expanding the difference of the products in \eqref{eq:ann} gives
\begin{equation}\label{conv:osc}
 \mathcal O(\vec f)\le\mathcal O(\vec h)+\sum_{i=1}^m\TT(\vec w_i).
\end{equation}
For nonnegative measurable $U_i$ and $0<p<\infty$, the inclusion $D_\lambda(\sum_i U_i)\subseteq\bigcup_{i=1}^m D_{\lambda/m}(U_i)$ gives
\[
 \Big\|\sum_{i=1}^m U_i\Big\|_{p,\infty}^p\le m^p\sum_{i=1}^m\|U_i\|_{p,\infty}^p .
\]
We first prove vanishing of the inner oscillation for arbitrary bounded functions. For such functions each finite annular integral is absolutely convergent, since its kernel is integrable on the annulus. Only the radii $0<u<v<1$ are needed for $\mathcal O$, so we may localize all functions before applying the maximal estimate. For $M\in\mathbb N$ set
$B_M\coloneqq B(0,M),\quad \vec f^{[M]}\coloneqq(f_i\one_{B(0,M+1)})_{i=1}^m$.
Since $|x-y_i|<M+1$ for $x\in B_M$, $|\vec y|<1$, we have
\[
 T_{\Omega,u,v}(\vec f)(x)=T_{\Omega,u,v}(\vec f^{[M]})(x)
 \qquad (x\in B_M\;\text{and}\;0<u<v<1).
\]
Choose $h_i^{(n)}\in C_c^\infty(\R^d)$ converging to $f_i^{[M]}$ in $L^{2m}$. In either range of $p$ we have $\Omega\in L\log L$, since $r>1$ for $p<1$. Apply \eqref{eq:maxaux} to each term of \eqref{conv:osc} with exponents $(2m,\ldots,2m)$ and target exponent $2$. This gives
\[
 \|\one_{B_M}\mathcal O(\vec f)\|_{2,\infty}
 \lesssim \|\Omega\|_{L\log L(\Sph^{md-1})}
 \sum_{i=1}^m\|f_i^{[M]}-h_i^{(n)}\|_{2m}
 \prod_{\substack{1\le a\le m\\a\ne i}}\big(\|f_a^{[M]}\|_{2m}+\|h_a^{(n)}\|_{2m}\big)
 \longrightarrow0 .
\]
Let $n\to\infty$ and exhaust by the countable family $(B_M)_{M\in\mathbb N}$ to obtain $\mathcal O(\vec f)=0$ a.e. for bounded functions.

For $p_i<\infty$ choose bounded compactly supported $h_i^{(n)}\to f_i$ in $L^{p_i}$, and for $p_i=\infty$ set $h_i^{(n)}=f_i$. The bounded tuples satisfy $\mathcal O(\vec h^{(n)})=0$ on a common full-measure set. In \eqref{conv:osc} the infinite-exponent differences vanish. Apply the maximal estimate already proved at the original exponents, with $b=r$ when $p<1$, to the remaining terms:
\[
 \|\mathcal O(\vec f)\|_{p,\infty}
 \lesssim_{\vec p}\|\Omega\|_{L^r(\log L)^{A_*}}
 \sum_{\substack{1\le i\le m\\p_i<\infty}}\|f_i-h_i^{(n)}\|_{p_i}
 \prod_{\substack{1\le a\le m\\a\ne i}}\big(\|f_a\|_{p_a}+\|h_a^{(n)}\|_{p_a}\big)
 \longrightarrow0 .
\]

Thus $T_{\Omega,\epsilon}(\vec f)(x)$ is Cauchy as $\epsilon\downarrow0$ for almost every $x$. Denote its limit by $T_\Omega(\vec f)(x)$. Since
\[
 |T_{\Omega,\epsilon,R}(\vec f)(x)-T_\Omega(\vec f)(x)| \le |T_{\Omega,\epsilon}(\vec f)(x)-T_\Omega(\vec f)(x)|+|T_{\Omega,R}(\vec f)(x)| \longrightarrow0\qquad(\epsilon\downarrow0,\ R\uparrow\infty),
\]
where the second term tends to zero by \eqref{conv:outside}. The two errors depend on separate radii, giving the independent joint limit. Apply \eqref{eq:order} for the remaining operators.

For each of the three operators, the same argument as in \eqref{conv:osc} gives $|L_\Omega(\vec f)-L_\Omega(\vec h)|\le\sum_{i=1}^m\TT(\vec w_i).$ Using the maximal estimate proved above and the weak-norm inequality following \eqref{conv:osc},
\[
 \|L_\Omega(\vec f)-L_\Omega(\vec h)\|_{p,\infty}
 \lesssim_{m,d,\vec p,\Omega}\sum_{i=1}^m\|f_i-h_i\|_{p_i}
 \prod_{1\le a<i}\|h_a\|_{p_a}\prod_{i<a\le m}\|f_a\|_{p_a}.
\]
Density gives uniqueness when all $p_i<\infty$. Otherwise \eqref{eq:limits} defines the operators directly. This completes \Propref{prop:upper}.
\end{proof}

\subsection{\texorpdfstring{Proof of \Lemref{lem:finite}}{Proof of Lemma \ref*{lem:finite}}}\label{sec:vertex}
\begin{proof}
To prove \eqref{eq:closed} for $s>1$, we use \Propref{prop:bad} and \Propref{prop:good} to obtain the vertex estimate \eqref{eq:vertex}, then interpolate along the convex representation in \Lemref{lem:convexvectors}. For $0<s\le1$ we interpolate the one-finite-exponent bounds from \Propref{prop:good}. The measurable choice of truncation radii is fixed before interpolation so that the argument also applies when the target exponent is below one.
We first prove the estimate at the vertices needed for $s>1$, including those with coordinate sum $1$. Let $1<b<\infty$, $p_1=1$, and $b'\le p_i\le\infty$ for $2\le i\le m$. We claim that
\begin{equation}\label{eq:vertex}
 \|U_{\mathfrak R}(\vec f)\|_{p,\infty}
 \lesssim_{m,d} H\|\Omega\|_b\prod_{i=1}^m\|f_i\|_{p_i},
 \qquad H\coloneqq\max(b,b').
\end{equation}
If any norm vanishes the estimate is immediate. By homogeneity we may assume $\|\Omega\|_b=\|f_i\|_{p_i}=1$ for $1\le i\le m$. Since $\log(e+t)\lesssim b'(1+t^{b-1})$ and $\nu(\Sph^{md-1})=1$, we have
\[
 \int_{\Sph^{md-1}}|\Omega|\log(e+|\Omega|)\dd\nu\lesssim b'\big(\|\Omega\|_1+\|\Omega\|_b^b\big)\lesssim b'.
\]
Convexity of $t\log(e+t)$ then gives $\|\Omega\|_{L\log L(\Sph^{md-1})}\lesssim b'$. We first prove the distribution estimate
\begin{equation}\label{eq:height}
 |D_{C H}(U_{\mathfrak R}(\vec f))|\le C
\end{equation}
uniformly in $\mathfrak R$ and the normalized functions. Dilation will then recover all levels $\lambda>0$.

Decompose each $f_i$ with $p_i<\infty$ at height one. Let $\mathcal Q_i$ consist of the maximal dyadic cubes $Q$ with $\int_Q |f_i(z)|\dd z>|Q|$. Set

\[
 f_{i,Q}\coloneqq \frac1{|Q|}\int_Q f_i(z)\dd z,\quad
 b_{i,Q}\coloneqq (f_i-f_{i,Q})\one_Q,\quad
 b_i\coloneqq \sum_{Q\in\mathcal Q_i}b_{i,Q},\;\text{and}\;
 f_i^0\coloneqq f_i-b_i .
\]
By Jensen's inequality, the bound on each parent average, and dyadic differentiation,
\begin{align*}
 &\sum_{Q\in\mathcal Q_i}|Q|
 \le\sum_{Q\in\mathcal Q_i}\int_Q|f_i(z)|^{p_i}\dd z\le1,
 \qquad \int_Q b_{i,Q}(z)\dd z=0,\\
 &\|b_{i,Q}\|_1\le 2^{d+1}|Q|,\qquad
 \|f_i^0\|_\infty\le2^d,\quad\text{and}\quad \|f_i^0\|_{p_i}\le1 .
\end{align*}
When $p_i=\infty$, set $f_i^0\coloneqq f_i$ and $b_i\coloneqq0$.

For fixed radii write $T=T_{\Omega,\epsilon,R}$. Given $f_i=f_i^0+b_i$, let $\vec f^0=(f_1^0,\ldots,f_m^0)$. Multilinearity gives
\begin{equation}\label{aux:expand}
 T(\vec f)=T(\vec f^0)+\sum_{i=1}^m T(f_1^0,\ldots,f_{i-1}^0,b_i,f_{i+1},\ldots,f_m).
\end{equation}
Taking absolute values in \eqref{aux:expand} and maximizing over $\mathfrak R$ gives
\begin{equation}\label{vertex:split}
 U_{\mathfrak R}(\vec f)\le
 \TT(\vec f^0)+\sum_{i=1}^m
 \TT(f_1^0,\ldots,f_{i-1}^0,b_i,f_{i+1},\ldots,f_m).
\end{equation}
For the good functions, $\|f_1^0\|_2^2\le\|f_1^0\|_\infty\|f_1^0\|_1\le2^d$. Taking $P=2$ in \Propref{prop:good} gives
\[
 \|\TT(\vec f^0)\|_2\lesssim\|\Omega\|_{L\log L(\Sph^{md-1})}
 \|f_1^0\|_2\prod_{i=2}^m\|f_i^0\|_\infty\lesssim H.
\]
To bound the $i$th summand $V_i$ in \eqref{vertex:split}, check \eqref{bad:power} with $q=b$. The functions other than $b_i$ satisfy
\[
 \|2^{-d}f_j^0\|_\infty\le1\quad(j<i),\qquad
 \|f_j\|_{p_j}=1,\;\text{and}\; p_j\ge b'\quad(j>i).
\]
For $j<i$ use $r_j=\infty$ (including the original $L^1$ slot if $i>1$), and for $j>i$ use $r_j=p_j\ge b'$. Permute $b_i$ and its kernel block to the first slot, preserving the radial cutoff and $L^b$ norm. Apply \eqref{bad:conclusion} with $C_0=2^{d+1}$, absorbing $2^{d(i-1)}$ into $C$, to get $|D_{CH}(V_i)|\le C$. Chebyshev's inequality for the good term gives
\[
 |D_{(m+1)CH}(U_{\mathfrak R}(\vec f))|
 \le (CH)^{-2}\|\TT(\vec f^0)\|_2^2+\sum_{i=1}^m |D_{CH}(V_i)|\lesssim_{m,d}1.
\]
This proves \eqref{eq:height} after increasing $C$.

For $\lambda>0$, set $t\coloneqq(CH/\lambda)^{p/d}$, $f_i^t(x)\coloneqq t^{da_i}f_i(tx)$ and $\mathfrak R/t\coloneqq\{(\epsilon/t,R/t):(\epsilon,R)\in\mathfrak R\}$. By \eqref{eq:ann},
\[
 \|f_i^t\|_{p_i}=1\quad(1\le i\le m),\qquad
 U_{\mathfrak R/t}(\vec f^t)(x)=t^{d/p}U_{\mathfrak R}(\vec f)(tx).
\]
Using $t^{d/p}\lambda=CH$ and \eqref{eq:height}, we obtain
\begin{align*}
 |D_\lambda(U_{\mathfrak R}(\vec f))|
 &=t^d |D_{CH}(U_{\mathfrak R/t}(\vec f^t))|\\
 &\le Ct^d=C(CH/\lambda)^p,\\
 \lambda |D_\lambda(U_{\mathfrak R}(\vec f))|^{1/p}
 &\le C^{1/p}CH\lesssim_{m,d}H.
\end{align*}
Here $1/p\le m$. This proves \eqref{eq:vertex}.

For $0<s\le1$, write $a=(a_1,\ldots,a_m)=\sum_{i:a_i>0}(a_i/s)se_i$, where $e_i$ are the coordinate vectors of $\R^m$. Each $se_i$ has sole finite exponent $P=1/s=p$. Thus \eqref{good:weakone} and \eqref{good:weakP} give the first bound of \eqref{eq:closed} at these vertices, including $s=1$.

For $s>1$, apply \Lemref{lem:convexvectors} to express $a$ as a convex combination of at most $m$ vectors with one entry $1$ and all other entries at most $1/b'$. Estimate \eqref{eq:vertex} applies to every vertex, including those of coordinate sum $1$, after permuting the blocks of $\Omega$.

\noindent\textit{Interpolation with the radii fixed.}
The target exponent may vary between the vertices and may be less than one. We fix the measurable choice of radii at the interpolation point before forming an analytic family. We then interpolate two multilinear bounds at a time, by applying the subharmonic maximum principle.
Let $a^0,a^1\in[0,1]^m$ be nonzero. For $0<\vartheta<1$ set
\[
 a(z)\coloneqq (1-z)a^0+za^1,\qquad
 s(z)\coloneqq \sum_{i=1}^m a_i(z),\quad\text{and}\quad a=a(\vartheta).
\]
Suppose that for $h=0,1$ and compactly supported simple functions $\varphi_i$ we have
\[
 \|U_{\mathfrak R}(\vec\varphi)\|_{1/s(h),\infty}\le K_h\prod_{i=1}^m\|\varphi_i\|_{1/a_i^h},\qquad K_h>0 .
\]
We prove the bound at $a(\vartheta)$ with constant $2^{2m}K_0^{1-\vartheta}K_1^{\vartheta}$.
If some $f_i$ has zero norm, every annular integral vanishes a.e. Otherwise normalize the compactly supported simple functions $f_i$ by $\|f_i\|_{p_i}=1$, where $1/p_i=a_i$. For $a_i>0$ set
\[
 f_{i,z}(x)\coloneqq \frac{f_i(x)}{|f_i(x)|}
   \exp\left(\frac{a_i(z)}{a_i}\log|f_i(x)|\right)
 \quad\text{if }f_i(x)\ne0,
\]
and set $f_{i,z}=0$ on the zero set. Keep $f_{i,z}=f_i$ if $a_i=0$. Then $f_{i,\vartheta}=f_i$. For $h=0,1$ and $t\in\R$,
$\|f_{i,h+it}\|_{1/a_i^h}=1$.
In fact $|f_{i,h+it}|^{1/a_i^h}=|f_i|^{1/a_i}$ when $a_i^h>0$, and $|f_{i,h+it}|=\one_{\{f_i\ne0\}}$ when $a_i^h=0<a_i$. If $a_i=0$, both $a_i^0$ and $a_i^1$ vanish.

Order $\mathfrak R$ and choose the first pair $(\epsilon(x),R(x))$ attaining the maximum for $\vec f$ at $x$. The selection sets are measurable by finiteness of $\mathfrak R$. Keep this pair fixed throughout the analytic family, including its boundary values. Set
\[
 F_z(x)\coloneqq T_{\Omega,\epsilon(x),R(x)}(f_{1,z},\ldots,f_{m,z})(x)\;\text{and}\;
 |F_\vartheta(x)|=U_{\mathfrak R}(\vec f)(x).
\]
Take $\tau=1/(2m)$, which gives $\tau s(h)\le1/2$ on both edges. For $0<|E|<\infty$ we normalize the integral of $|F_z|^\tau$ over $E$ to cancel the factor $|E|^{1-\tau s(h)}$ from the weak estimate. Set
\[
 V(z)\coloneqq \int_E\left|K_0^{z-1}K_1^{-z}\,|E|^{s(z)-1/\tau}F_z(x)\right|^\tau\dd x .
\]
Since each $f_i$ takes only finitely many values, $F_z(x)$ is a finite sum of exponentials in $z$ for fixed $x$. On $0\le\Re z\le1$,
\[
 |F_z(x)|\lesssim_{\vec f,a^0,a^1,\vartheta,m,d}\|\Omega\|_1
 \max_{(\epsilon,R)\in\mathfrak R}\log(R/\epsilon).
\]
Hence $V$ is bounded and continuous on the closed strip. For each $x$ the function inside the modulus is holomorphic in $z$. Its modulus to the power $\tau>0$ satisfies the submean inequality, and integration over $E$ shows that $V$ is subharmonic.

For $h=0,1$ the selected pair is still admissible, giving
\[
 |F_{h+it}(x)|\le U_{\mathfrak R}(f_{1,h+it},\ldots,f_{m,h+it})(x)\;\text{and}\;
 \|F_{h+it}\|_{1/s(h),\infty}\le K_h .
\]
Using the decreasing rearrangement and $|K_0^{h+it-1}K_1^{-h-it}|=K_h^{-1}$, we get
\begin{align*}
 V(h+it)&\le K_h^{-\tau}|E|^{\tau s(h)-1}\int_0^{|E|}(F_{h+it}^*(u))^\tau\dd u\\
 &\le |E|^{\tau s(h)-1}\int_0^{|E|}u^{-\tau s(h)}\dd u\\
 &=\frac1{1-\tau s(h)}\le2,
\end{align*}
where $F_{h+it}^*$ denotes the decreasing rearrangement of $|F_{h+it}|$.
For $\eta>0$ apply the maximum principle to
$V(z)-2-\eta\Re\cos(z-1/2)$ on $0\le\Re z\le1$ and $|\Im z|\le L$.
On the strip, $\Re\cos(z-1/2)=\cos(\Re z-1/2)\cosh(\Im z)\ge\cos(1/2)\cosh(\Im z)$. The negative term therefore dominates the bounded function $V$ on both horizontal sides for large $L$. Let $L\to\infty$ and then $\eta\downarrow0$ to obtain $V(\vartheta)\le2$.
If $E\subseteq D_\lambda(U_{\mathfrak R}(\vec f))$ and $0<|E|<\infty$, then $|F_\vartheta|>\lambda$ on $E$. Thus
\[
 \lambda^\tau |E|^{\tau s(\vartheta)}\le K_0^{\tau(1-\vartheta)}K_1^{\tau\vartheta} V(\vartheta)
 \le2K_0^{\tau(1-\vartheta)}K_1^{\tau\vartheta} .
\]
Taking $E=D_\lambda(U_{\mathfrak R}(\vec f))\cap B(0,L)$ and letting $L\to\infty$ gives the weak bound with constant $2^{1/\tau}K_0^{1-\vartheta}K_1^\vartheta=2^{2m}K_0^{1-\vartheta}K_1^\vartheta$, independently of $\vartheta$. Omit vertices of weight zero. If $a=\sum_{j=1}^N\lambda_j a^{(j)}$ with $\lambda_j>0$, $\sum_{j=1}^N\lambda_j=1$, use the intermediate vectors
\[
 a_{[k]}\coloneqq\frac{\sum_{j=1}^k\lambda_j a^{(j)}}{\sum_{j=1}^k\lambda_j},\qquad 1\le k\le N\le m.
\]
For $k\ge2$, interpolate $a_{[k-1]}$ and $a^{(k)}$ with second weight $\lambda_k/\sum_{j=1}^k\lambda_j$. All intermediate vectors are nonzero in $[0,1]^m$ with sum at most $m$, so $\tau=1/(2m)$ remains valid. The constants in \eqref{eq:closed} are uniform at the vertices. The loss after at most $m-1$ steps is $\le2^{2m(m-1)}$, proving \Lemref{lem:finite}.
\end{proof}

\subsection{\texorpdfstring{Proof of \Lemref{lem:outer}}{Proof of Lemma \ref*{lem:outer}}}\label{sec:conv}
\begin{proof}
For \eqref{conv:outside}, we sum the absolute annular integrals. When $s>1$, \Lemref{lem:convexvectors} with $b=r$ gives the decay in \eqref{conv:annulus} by H\"older's inequality. When $0<s\le1$, the local tail estimate \eqref{conv:tail} uses the angular $L\log L$ condition. Countably many lower radii then suffice for a common full-measure set.
For $R>0$ let $\mathfrak A_R\coloneqq\{\vec y\in\R^{md}:R<|\vec y|<2R\}$ and
\[
 V_R(\vec f)(x)\coloneqq \int_{\mathfrak A_R}|K_\Omega(\vec y)|\prod_{i=1}^m|f_i(x-y_i)|\dd \vec y .
\]
It suffices to show that for each integer $k_0$ the sum $\sum_{k=k_0}^\infty V_{2^k}(\vec f)(x)$ converges a.e. Intersecting these countably many full-measure sets then covers every $\epsilon>0$ by choosing $2^{k_0}\le\epsilon$. We distinguish two cases.
\par\smallskip
\noindent\textit{Integrability at infinity when $p<1$.}
Here $r>1$ and $s>1$. A global $L^1$ estimate on each annulus suffices, since the power $R^{-d(s-1)}$ below is summable for dyadic $R\ge1$. We claim that
\begin{equation}\label{conv:annulus}
 \int_{\R^d}V_R(\vec f)(x)\dd x
 \lesssim R^{-d(s-1)}\|\Omega\|_r\prod_{i=1}^m\|f_i\|_{p_i}.
\end{equation}
Keep the exponent $r$ from \eqref{eq:r} fixed throughout the interpolation. For a vector with $a_j=1$ and $a_i\le1/r'$ for $i\ne j$, write $z=x-y_j$. By polar coordinates,
\[
 \|K_\Omega\|_{L^r(\mathfrak A_R)}
 =\|\Omega\|_r\left(|\Sph^{md-1}|\int_R^{2R}\rho^{-md(r-1)}\frac{\dd\rho}{\rho}\right)^{1/r}
 \lesssim_{m,d} R^{-md/r'}\|\Omega\|_r .
\]
H\"older's inequality on $\mathfrak A_R$ gives
\begin{align*}
 &\int_{\mathfrak A_R}|K_\Omega(\vec y)|
           \prod_{\substack{1\le i\le m\\i\ne j}}|f_i(z+y_j-y_i)|\dd \vec y\\
 &\quad\le\|K_\Omega\|_{L^r(\mathfrak A_R)}
 \left(\int_{|y_j|<2R}\prod_{\substack{1\le i\le m\\i\ne j}}
 \left(\int_{|y_i|<2R}|f_i(z+y_j-y_i)|^{r'}\dd y_i\right)\dd y_j\right)^{1/r'}\\
 &\quad\lesssim R^{-md/r'}\|\Omega\|_r R^{d/r'}
            \prod_{\substack{1\le i\le m\\i\ne j}}R^{d(1/r'-a_i)}\|f_i\|_{p_i}.
\end{align*}
The exponent of $R$ is $-d\sum_{\substack{1\le i\le m\\i\ne j}}a_i=-d(s-1)$. Integrating against $|f_j(z)|\dd z$ on $\R^d$ proves \eqref{conv:annulus} at these vectors.

Apply \Lemref{lem:convexvectors} with $b=r$, writing $a=\sum_{j=1}^m\lambda_j a^{(j)}$ (with zero weights if needed). If some $\lambda_j=1$, the preceding estimate applies to $a$ itself. Otherwise use this convex decomposition. If a factor has zero norm the claim is immediate. Otherwise normalize $\|f_i\|_{p_i}=1$ for $1\le i\le m$. For $j\in J_+\coloneqq\{j\in\{1,\ldots,m\}:\lambda_j>0\}$ set
\[
 s^{(j)}\coloneqq\sum_{i=1}^m a_i^{(j)}\quad\text{and}\quad
 u_i^{(j)}\coloneqq \begin{cases}
 |f_i|^{a_i^{(j)}/a_i},&a_i^{(j)}>0,\\
 1,&a_i^{(j)}=0 .
 \end{cases}
\]
If $a_i^{(j)}>0$, then $a_i\ge\lambda_j a_i^{(j)}>0$ and $\|u_i^{(j)}\|_{1/a_i^{(j)}}^{1/a_i^{(j)}}=\|f_i\|_{p_i}^{p_i}=1$. If $a_i^{(j)}=0$, then $\|u_i^{(j)}\|_\infty=1$. The convex decomposition gives $|f_i|\le\prod_{j\in J_+}(u_i^{(j)})^{\lambda_j}$, with equality for finite $p_i$. H\"older's inequality with respect to $|K_\Omega(\vec y)|\dd \vec y\dd x$ on $\mathfrak A_R\times\R^d$ gives
\[
 \int_{\R^d}V_R(\vec f)(x)\dd x
 \le\prod_{j\in J_+}\left(\int_{\R^d}V_R(\vec u^{(j)})(x)\dd x\right)^{\lambda_j}
 \lesssim\|\Omega\|_r R^{-d\sum_{j\in J_+}\lambda_j(s^{(j)}-1)} .
\]
Since $\sum_{j\in J_+}\lambda_j(s^{(j)}-1)=s-1>0$, we obtain \eqref{conv:annulus} and
\[
 \int_{\R^d}\sum_{k=k_0}^{\infty}V_{2^k}(\vec f)(x)\dd x
 \lesssim \|\Omega\|_r\prod_{i=1}^m\|f_i\|_{p_i}\frac{2^{-k_0d(s-1)}}{1-2^{-d(s-1)}}<\infty .
\]
In particular, summation is performed after interpolation.

\noindent\textit{Integrability at infinity when $p\ge1$.}
For $s\le1$, the global estimate from Minkowski's and H\"older's inequalities gives only
\[
 \|V_R(\vec f)\|_p
 \le |\Sph^{md-1}|(\log 2)\|\Omega\|_1\prod_{i=1}^m\|f_i\|_{p_i}.
\]
The bound is independent of $R$. To gain decay, integrate over $B_M=B(0,M)$, $M\ge1$, and choose $j$ with $p_j<\infty$, possible since $s>0$. For $\theta_j\ne0$ and each $z\in\R^d$, the set $\{\rho\in\R:z+\rho\theta_j\in B_M\}$ is either empty or an interval of length at most $2M/|\theta_j|$. Setting $z=x-\rho\theta_j$ gives
\begin{align*}
 \int_R^{2R}\int_{B_M}|f_j(x-\rho\theta_j)|^{p_j}\dd x\frac{\dd\rho}{\rho}
 &=\int_{\R^d}|f_j(z)|^{p_j}\int_R^{2R}
 \one_{B_M}(z+\rho\theta_j)\frac{\dd\rho}{\rho}\dd z\\
 &\le \min\left(\log2,\frac{2M}{R|\theta_j|}\right)\|f_j\|_{p_j}^{p_j}.
\end{align*}
For $i\ne j$ with $p_i<\infty$ we use only the bound $(\log2)\|f_i\|_{p_i}^{p_i}$. The slots with $p_i=\infty$ are bounded by their essential suprema. The set $\{\theta:\theta_j=0\}$ has spherical measure zero. When $s=1$, the remaining constant factor in H\"older's inequality has exponent zero. Applying H\"older on $B_M\times(R,2R)$ with measure $\dd x\dd\rho/\rho$ gives
\[
 \int_R^{2R}\int_{B_M}\prod_{i=1}^m|f_i(x-\rho\theta_i)|\dd x\frac{\dd\rho}{\rho}
 \le C (|B_M|\log 2)^{1-s}
 \min\left(1,\frac{2M}{R|\theta_j|}\right)^{1/p_j}
 \prod_{i=1}^m\|f_i\|_{p_i}.
\]
The last estimate gives decay once $R>2M/|\theta_j|$. The number of preceding scales accounts for the logarithm. Indeed, with $L=2M/|\theta_j|$, 
\[
 \sum_{k=0}^{\infty}\min(1,2^{-k}L)^{1/p_j}
 \le1+\log_2 L+\sum_{n=0}^{\infty}2^{-n/p_j}
 \lesssim_{M,p_j}1+\log(1/|\theta_j|).
\]
By polar coordinates and Tonelli's theorem,
\begin{equation}\label{conv:tail}
 \sum_{k=0}^{\infty}\int_{B_M} V_{2^k}(\vec f)(x)\dd x
 \lesssim_{M,p_j}
 \prod_{i=1}^m\|f_i\|_{p_i}
 \int_{\Sph^{md-1}}|\Omega(\theta)|\big(1+\log(1/|\theta_j|)\big)\dd\nu(\theta).
\end{equation}
Under $\nu$, the density of $t=|\theta_j|$ on $(0,1)$ is proportional to
$t^{d-1}(1-t^2)^{(m-1)d/2-1}$. In particular, $\int_{\Sph^{md-1}}|\theta_j|^{-d/2}\dd\nu(\theta)<\infty$. Apply $uv\le u\log(e+u)+e^v$ with $u=|\Omega(\theta)|$ and $v=(d/2)\log(1/|\theta_j|)$. After multiplication by $2/d$ and integration, we obtain
\[
 \int_{\Sph^{md-1}}|\Omega(\theta)|\log(1/|\theta_j|)\dd\nu(\theta)
 \le\frac2d\int_{\Sph^{md-1}}\big(|\Omega(\theta)|\log(e+|\Omega(\theta)|)+|\theta_j|^{-d/2}\big)\dd\nu(\theta)<\infty.
\]
Together with $\Omega\in L^1(\Sph^{md-1})$, this proves finiteness of the right side of \eqref{conv:tail}.

The preceding annular bound handles the finitely many terms $k_0\le k<0$. Intersecting the full-measure sets for $M\in\mathbb N$ and $k_0\in\Z$ gives \eqref{conv:outside} simultaneously for all $\epsilon>0$, proving \Lemref{lem:outer}.
\end{proof}

\subsection{\texorpdfstring{Proof of \Lemref{lem:convexvectors}}{Proof of Lemma \ref*{lem:convexvectors}}}\label{sec:convexproof}
\begin{proof}
We derive the vertex representation in \Lemref{lem:convexvectors} from $b\ge r$, first translating this condition into inequalities for the ordered reciprocals and then constructing the convex coefficients. The representation is used for the uniform finite maxima in \Subsecref{sec:vertex} and for the absolute annular integrals in \Subsecref{sec:conv}.
Recall that $a_i=1/p_i$ and $s=\sum_{i=1}^m a_i$, with $p_2>1$ and $s>1$. The threshold in \eqref{eq:r} is
\[
 r=\max\left\{1,\max_{2\le j\le m}\frac{j-1}{j-\sum_{i=1}^j a_i}\right\}.
\]
To see why the convex hull contains $a$, rewrite \eqref{eq:r} as
\begin{align}
 b\ge r
 &\ \Longleftrightarrow\
 \sum_{i\in I}a_i\le |I|-\frac{|I|-1}{b}
 \quad(\varnothing\ne I\subseteq\{1,\ldots,m\})\notag\\
 &\ \Longleftrightarrow\
 \max_{I\subseteq\{1,\ldots,m\}}\sum_{i\in I}(a_i-1/b')
 =\sum_{i=1}^m(a_i-1/b')_+\le1/b .\label{eq:faces}
\end{align}
It is enough to construct a convex combination of the following special form: the $i$th vertex has $i$th coordinate $1$, and all the other vertices have the same $i$th coordinate $c_i\in[0,1/b']$. For weights $\lambda_i$, this requires $a_i=\lambda_i+(1-\lambda_i)c_i \quad\Longrightarrow\quad b(a_i-1/b')_+\le\lambda_i\le a_i .$ Let $L_i\coloneqq b(a_i-1/b')_+$ and $L\coloneqq\sum_{i=1}^m L_i$. Since $0\le a_i\le1$, $b>1$, and \eqref{eq:faces} holds,
\[
 0\le L_i\le a_i\quad(1\le i\le m),\qquad 0\le L\le1<s=\sum_{i=1}^m a_i.
\]
Define $\lambda_i\coloneqq L_i+\frac{1-L}{s-L}(a_i-L_i)$ for $1\le i\le m$. Therefore
\begin{align*}
 0&\le \frac{1-L}{s-L}\le1,\qquad L_i\le\lambda_i\le a_i\quad(1\le i\le m),\\
 \sum_{i=1}^m\lambda_i&=L+\frac{1-L}{s-L}\sum_{i=1}^m(a_i-L_i)=1.
\end{align*}
If $\lambda_j=1$, then $a_j=1$ and $L_i=0$ for $i\ne j$. Hence $a_i\le1/b'$ for $i\ne j$, and $a$ itself is an admissible vector. Otherwise set
\begin{equation}\label{eq:convex}
 c_i\coloneqq \frac{a_i-\lambda_i}{1-\lambda_i}\;\text{and}\;
 a_i^{(j)}\coloneqq \begin{cases}1,& i=j,\\ c_i,& i\ne j.\end{cases}
 \qquad
 \sum_{j=1}^m\lambda_j a_i^{(j)}=\lambda_i+(1-\lambda_i)c_i=a_i .
\end{equation}
For $0\le\lambda_i<1$, the inequalities $\lambda_i\le a_i$ and $b(a_i-1/b')\le\lambda_i$ give $0\le a_i-\lambda_i\le (1-\lambda_i)/b'\quad\text{and}\quad 0\le c_i\le1/b'.$ Thus each $a^{(j)}$ has the required form, proving \Lemref{lem:convexvectors}.
\end{proof}

The convex representation completes the two auxiliary estimates \eqref{eq:closed} and \eqref{conv:outside}. Their use in \Subsecref{sec:upperproof} proves the maximal estimate, convergence and continuity asserted in \Propref{prop:upper}.

\section{\texorpdfstring{Proof of \Propref{prop:lower}}{Proof of Proposition 2.4}}\label{sec:lower}\label{sec:fixed}
As in \Subsecref{sec:aux}, write $a_i=1/p_i$, $s_j=\sum_{i=1}^j a_i$ ($1\le i,j\le m$), and $s=s_m=1/p$. Whenever $p_2>1$, use $r,A_*$ from \eqref{eq:r}.
We prove the three parts of \Propref{prop:lower} in order. The directional, moment and tube tests in \Lemref{lem:tests} yield the two-level lower bounds and the test functions for the finite-class construction in \Lemref{lem:fixedfinite}. Together with the bounded-kernel construction in \Lemref{lem:fixedbounded}, this gives kernels chosen independently of the spatial exponents. The tests satisfying \eqref{eq:divtests} are assembled by \Lemref{lem:divassembly} to force divergence along prescribed radii. Finally, \Propref{prop:upper} gives the matching bounded-kernel upper bound.
Throughout this section the lower estimates concern the test-function quantity
\[
 W_T(\Omega;\vec p)=\sup_{\substack{f_i\in C_c^\infty(\R^d),\ \norm{f_i}_{p_i}=1\\1\le i\le m}}\norm{T_\Omega(\vec f)}_{p,\infty}.
\]
For $L_\Omega\in\{T_\Omega,T_\Omega^*,\TT\}$, \eqref{eq:order} gives $W_T(\Omega;\vec p)\le W_L(\Omega;\vec p)$. Thus $W_T(\Omega;\vec p)=\infty$ implies unboundedness for all three operators, including when some $p_i=\infty$.

\begin{lemma}\label{lem:tests}
Let $m,d\ge2$ and let $\vec p$ satisfy \eqref{eq:exps}.

\noindent\textup{(i)} For a real, even, bounded mean-zero kernel $\Omega$ and $p\ge1$, define $\eta_a\coloneqq(e_a,0,\ldots,0)\in\R^{md}$ for $a=1,2$. Then
\begin{equation}\label{eq:twodirections}
 W_T(\Omega;\vec p)\gtrsim_{m,d}p\,|M_\Omega(\eta_1)-M_\Omega(\eta_2)|,\quad\text{where}\quad
 M_\Omega(\vec\xi)\coloneqq |\Sph^{md-1}|\int_{\Sph^{md-1}}\Omega(\theta)\log\frac{|\vec\xi|}{|\theta\cdot\vec\xi|}\dd\nu(\theta)
 \quad(\vec\xi\ne0).
\end{equation}
\noindent\textup{(ii)} Fix $0\le\varphi\le1$ smooth, equal to one on $B(0,2)$ and supported in $B(0,3)$. For $N\ge2$ set $f_{1,N}(x)=e^{2\pi iNx_1}\varphi(x)$ and $f_{i,N}=\varphi$ for $2\le i\le m$. For every real integrable mean-zero $\Omega$, writing $z=(\theta_1)_1$, we have uniformly for $|x|\le1$,
\begin{equation}\label{eq:moment}
 \Re\big[e^{-2\pi iNx_1}T_\Omega(\vec f_N)(x)\big]
 =|\Sph^{md-1}|\int_{\Sph^{md-1}}\Omega(\theta)\log\min(N,1/|z|)\dd\nu(\theta)+O_{m,d}(\|\Omega\|_1).
\end{equation}
Here $1/0=\infty$.

\noindent\textup{(iii)} For $I\subseteq\{1,\ldots,m\}$ with $j=|I|\ge2$, let $i_0=\min I$. For sufficiently small $0<\delta<1/8$,
\begin{equation}\label{orlicz:tube}
 E_I(\delta)\coloneqq\{\theta\in \Sph^{md-1}:\max_{i\in I}|\theta_i-\theta_{i_0}|<16\delta\}\;\text{and}\;
 \nu(E_I(\delta))\eqsim_{m,d}\delta^{d(j-1)}
\end{equation}
Fix $0\le\psi\le1$ smooth, equal to one on $B(0,1)$ and supported in $B(0,2)$. With $a_i=1/p_i$ define
\begin{equation}\label{eq:smalltest}
 f_{i,\delta}(x)\coloneqq
 \begin{cases}
 \delta^{-da_i}\psi(x/\delta),&i\in I,\\
 \psi(x/3),&i\notin I .
 \end{cases}
\end{equation}
If the real integrable mean-zero kernel satisfies $\Omega\ge L>0$ a.e. on $E_I(\delta)$, then
\begin{equation}\label{eq:tube}
 \inf_{x\in B(e_1,1/8)} T_\Omega(\vec f_\delta)(x)
 \gtrsim_{m,d} L\,\delta^{dj}\prod_{i\in I}\delta^{-da_i}
 =L\,\delta^{d(j-\sum_{i\in I}a_i)} .
\end{equation}
The same estimate holds with $\psi(4x)$ in place of $\psi(x/3)$ for $i\notin I$.
\end{lemma}

For a fixed real integrable mean-zero kernel $\Omega$ and exponent vector $\vec p$, we use a sequence of smooth compactly supported tuples $\vec g_k$ satisfying
\begin{equation}\label{eq:divtests}
 \sup_{k\ge1}\|g_{i,k}\|_{p_i}<\infty\quad(1\le i\le m),\qquad
 \inf_{x\in B(0,1)}|T_\Omega(\vec g_k)(x)|\ge2^{(m+1)k+1}.
\end{equation}
We shall use the following three support conditions, any one of which suffices:
\begin{enumerate}[label=\textup{(\alph*)},leftmargin=*,itemsep=0pt]
\item $\supp g_{i,k}\subseteq B(0,3)$ and $\sup_{k\ge1}\|g_{i,k}\|_\infty<\infty$ for every $i$,
\item $\supp g_{i,k}\subseteq B(-16^ke_1,16^k/2)$ for every $i,k$,
\item $\Omega\in L^\infty$ and $\supp g_{i,k}\subseteq[-5,5]^d$ for every $i,k$.
\end{enumerate}
\begin{lemma}\label{lem:fixedfinite}
Let $X$ be as in \PropPart{prop:lower}{ii}, but exclude $L^\infty$. There is a real, even, block-permutation-invariant, mean-zero kernel $\Omega_X\in L^1\cap X$ with $\|\Omega_X\|_X\le1$, independent of the exponent vector, such that for every excluded $\vec p$ in \PropPart{prop:lower}{ii}, the sequence \eqref{eq:divtests} exists with $\Omega=\Omega_X$ and support condition \textup{(a)} or \textup{(b)}.
\end{lemma}

\begin{lemma}\label{lem:fixedbounded}
There is a real, even, block-permutation-invariant, mean-zero kernel $\Omega_0\in L^\infty(\Sph^{md-1})$ with $\|\Omega_0\|_\infty\le1$ such that
\begin{equation}\label{bd:lower}
 W_T(\Omega_0;\vec p)\gtrsim_{m,d}p+p_2'\qquad(p_2>1).
\end{equation}
When $p_2=1$, the same kernel gives $W_T(\Omega_0;\vec p)=\infty$ and \eqref{eq:divtests} with support condition \textup{(c)}.
\end{lemma}

\begin{lemma}\label{lem:divassembly}
Let $\Omega$ be a real integrable mean-zero kernel and suppose that $\vec g_k$ satisfies \eqref{eq:divtests} and any one of support conditions \textup{(a)--(c)}. For every sequence $0<\epsilon_n<R_n$ with $\epsilon_n\to0$ and $R_n\to\infty$, there exists $\vec f\in\prod_{i=1}^m L^{p_i}(\R^d)$ such that all finite annular integrals exist absolutely and
\[
 \limsup_{n\to\infty}|T_{\Omega,\epsilon_n,R_n}(\vec f)(x)|=\infty\qquad\text{for a.e. }x\in\R^d .
\]
\end{lemma}

\subsection{\texorpdfstring{Proof of \Propref{prop:lower}}{Proof of Proposition \ref*{prop:lower}}}\label{sec:lowerproof}
\begin{proof}
We prove \eqref{eq:loweraux} using the directional and tube tests of \Lemref{lem:tests}. For \eqref{eq:fixed} and the divergence assertion, apply \Lemref{lem:fixedfinite} or \Lemref{lem:fixedbounded} according to the kernel class, followed by \Lemref{lem:divassembly}. For \eqref{eq:bounded}, use the lower bound of \Lemref{lem:fixedbounded} and the upper bound of \Propref{prop:upper}.
\noindent\textit{Part (i).} For $u\ge1$ and $b>0$, we seek even permutation-invariant sets $E,F$ with $\nu(E)=\nu(F)\le1/(2u)$. For such sets write
\begin{equation}\label{eq:test}
 \Omega_u\coloneqq b(\one_E-\one_F),\qquad
 \int_{\Sph^{md-1}}\Omega_u\dd\nu=0,\qquad 2\nu(E)\le1/u .
\end{equation}
For the logarithmic bound use $z_i\coloneqq(\theta_i)_1$, $w_i\coloneqq(\theta_i)_2$, and $\delta\coloneqq c/u$ with $0<c<1/8$. Take
\begin{align*}
 E_i&=\{\theta\in \Sph^{md-1}:|z_i|<\delta,\ |w_i|>3/4\}&\quad\text{and}\quad E&=\bigcup_{i=1}^m E_i,\\
 F_i&=\{\theta\in \Sph^{md-1}:|w_i|<\delta,\ |z_i|>3/4\}&\quad\text{and}\quad F&=\bigcup_{i=1}^m F_i.
\end{align*}
Since $\delta<1/8$ and $2(3/4)^2>1$, the $2m$ sets are pairwise disjoint. The density $C_{md}(1-z_i^2-w_i^2)^{(md-4)/2}$ on the unit disk is bounded above and is bounded below on $|z_i|\le1/8$, $3/4\le|w_i|\le7/8$. Thus $\nu(E)=\nu(F)=m\nu(E_1)\eqsim_{m,d}\delta,\qquad 2\nu(E)\le1/u$ for sufficiently small $c$.
For $i\ge2$, swapping $z_i,w_i$ exchanges $E_i,F_i$ and leaves $z=z_1,w=w_1$ unchanged. Thus
\[
 \int_{\Sph^{md-1}}(\one_{E_i}-\one_{F_i})g(z,w)\dd\nu=0
 \qquad(2\le i\le m)
\]
whenever $g(z,w)$ is integrable on $\Sph^{md-1}$. Swapping $z,w$ on $F_1$ now gives
\[
 M_{\Omega_u}(\eta_1)-M_{\Omega_u}(\eta_2)
 =2b|\Sph^{md-1}|\int_{E_1}\log\frac{|w|}{|z|}\dd\nu(\theta)
 \gtrsim_{m,d} b\delta\log(1/\delta).
\]
Consequently, when $p\ge1$, \eqref{eq:twodirections} gives
\[
 W_T(\Omega_u;\vec p)\gtrsim_{m,d}p\,\frac{b\log(e+u)}u
 .
\]

Take the functions in \LemPart{lem:tests}{ii} with $N=1/\delta$. In \eqref{eq:moment} the contributions from $E_i$ and $F_i$ cancel for $i\ge2$. The logarithm equals $\log(1/\delta)$ on $E_1$ and is at most $\log(4/3)$ on $F_1$. Since $\|\Omega_u\|_1=2mb\nu(E_1)$, decreasing $c$ if necessary gives
\begin{equation}\label{orlicz:equator}
 \inf_{|x|\le1}|T_{\Omega_u}(\vec f_N)(x)|
 \gtrsim b\nu(E_1)\log(1/\delta)\gtrsim b\log(e+u)/u .
\end{equation}
The functions $\vec f_N$ have norms independent of $N$. Estimate \eqref{orlicz:equator} holds throughout the range \eqref{eq:exps}.

For $p<1$ and $p_2>1$, choose $j$ attaining $r>1$ in \eqref{eq:r} and set $I=\{1,\ldots,j\}$. Then $(j-s_j)/(j-1)=1/r$. To obtain $u^{-1/r}$ in \eqref{eq:tube}, take $\delta=(c/u)^{1/[d(j-1)]}$. For symmetry set
\[
 E=\bigcup_{\pi\in\mathfrak S_m}\pi E_I(\delta)\;\text{and}\;
 F=\left\{\theta\in \Sph^{md-1}\setminus E:\sum_{i=1}^m(\theta_i)_1^2\le v\right\}.
\]
By \eqref{orlicz:tube}, $\nu(E)\le m!\,\nu(E_I(\delta))\le1/(2u)$ for sufficiently small $c$. Since $m<md$, the squared projection length has an atomless distribution, also upon restriction to $E^c$. Thus $\nu(F)$ varies continuously from $0$ to $1-\nu(E)$ as $v$ increases from $0$ to $1$. Choose $v$ with $\nu(F)=\nu(E)$.

Both sets are even and invariant under block permutations. Since $\Omega_u=b$ on $E_I(\delta)$, \eqref{eq:tube} gives
\[
 W_T(\Omega_u;\vec p)\gtrsim b\,\delta^{d(j-s_j)}
 \eqsim b\,u^{-1/r}.
\]
This proves part \textup{(i)}.

\noindent\textit{Part (ii).} Choose $\Omega_X$ by \Lemref{lem:fixedfinite} if $X\ne L^\infty$, and by \Lemref{lem:fixedbounded} otherwise. By \eqref{eq:divtests} and \eqref{eq:order}, $W_L(\Omega_X;\vec p)\ge W_T(\Omega_X;\vec p)=\infty$ for all excluded exponent vectors and their permutations (by symmetry). Apply \Lemref{lem:divassembly} to this kernel and these tests for the prescribed radii.

\noindent\textit{Part (iii).}
For the upper bound we apply \eqref{eq:maxaux} and \Propref{prop:upper}. For $\norm{\Omega}_\infty\le1$ we have $\|\Omega\|_{L\log L(\Sph^{md-1})}\le2$. If $s\le1$, the bound is therefore $C_{m,d}(1+p)$. If $s>1$ and $p_2>1$, take $b=\max(2,p_2')$. Since $a_i\le a_2\le 1/b'$ for $i\ge2$, $\sum_{i=1}^m(a_i-1/b')_+=(a_1-1/b')_+\le 1/b .$ By the inequality $r\le p_2'$ from \eqref{eq:r}, we have $b\ge r$. We have $\|\Omega\|_b\le1$ and $\max(b,b')=b\le2p_2'$. By homogeneity, in both cases every $\Omega\in L^\infty$ satisfying \eqref{eq:kernel} obeys
\begin{equation}\label{bd:up}
 \norm{\TT}_{\prod_{i=1}^m L^{p_i}(\R^d)\to L^{p,\infty}(\R^d)}\lesssim_{m,d}(p+p_2')\norm{\Omega}_{L^\infty}.
\end{equation}
By \Lemref{lem:fixedbounded} the bounded kernel $\Omega_0$ has $W_T(\Omega_0;\vec p)\gtrsim_{m,d}p+p_2'$. Combining this with \eqref{bd:up} and \eqref{eq:order} proves \eqref{eq:bounded}. The case $p_2=1$ was included in part \textup{(ii)}, completing \Propref{prop:lower}.
\end{proof}

\subsection{\texorpdfstring{Proof of \Lemref{lem:tests}}{Proof of Lemma \ref*{lem:tests}}}\label{sec:lowertests}
\begin{proof}
We establish \eqref{eq:twodirections} by reducing the multiplier to a directional difference, \eqref{eq:moment} by a localized modulation test, and \eqref{eq:tube} by restricting the original integral to a tube. These estimates give the two-level lower bounds in \Subsecref{sec:lowerproof} and the tests for fixed finite-class kernels in \Subsecref{sec:fixedfinite}.
\noindent\textit{Part (i).} We adapt the frequency separation of Geiss, Montgomery-Smith, and Saksman~\Fullcite[Lemma~3.3]{GMSS} and Ba\~nuelos and Os\k{e}kowski~\Fullcite[Theorem~2.2]{BO}.
For $t=|\theta\cdot\vec\xi|/|\vec\xi|>0$, evenness and cancellation reduce the radial integral in the truncated multiplier to
\[
 \int_A^B\frac{\cos(tr)-\cos r}{r}\dd r
 =\int_{tA}^A\frac{\cos r}{r}\dd r-\int_{tB}^B\frac{\cos r}{r}\dd r
 \longrightarrow\log(1/t),
 \qquad (A,B)=2\pi|\vec\xi|(\epsilon,R).
\]
For $0<t\le1$, the first integral tends to $\log(1/t)$ as $A\downarrow0$, while the second tends to zero as $B\uparrow\infty$ by integration by parts. Both integrals are bounded in modulus by $\log(1/t)$. Since $\nu\{\theta:t<v\}\lesssim_{md}v$ for $0<v<1$, this logarithm is integrable against a bounded kernel, uniformly in the direction of $\vec\xi$. More precisely, the integral of $(\log(1/t)-L)_+$ is at most $C_{md}e^{-L}$ by the layer-cake formula. The truncated logarithm is continuous in the direction of $\vec\xi$, and the uniform tail bound proves continuity of $M_\Omega$ off zero. It also gives a uniform bound on the doubly truncated multipliers for Fourier inversion.

For part (i), Fourier inversion and dominated convergence give, for a separate smooth cutoff $0\le\varphi\le1$ supported in $[-1,2]^d$ and equal to one on $Q=[0,1]^d$,
\[
 T_\Omega(\varphi e^{2\pi i\zeta\cdot x},\varphi,\ldots,\varphi)(x)
 = e^{2\pi i\zeta\cdot x}\big(M_\Omega(\eta_a)\varphi(x)^m+o(1)\big)
 \quad\text{as }|\zeta|\to\infty\;\text{and}\;\zeta/|\zeta|\to\pm e_a .
\]
Set $M_\Omega(0)=0$. By homogeneity, evenness, and continuity off zero, $M_\Omega(\vec\xi+(\zeta,0,\ldots,0))\to M_\Omega(\eta_a)$. The error is uniform in $x$ since $\prod_{i=1}^m|\widehat\varphi(\xi_i)|$ is integrable on $\R^{md}$.

\noindent\textit{Accumulating the difference of the multipliers.}
Choose a smooth $1$-periodic $0\le\rho\le1$ equal to $1$ on $[0,1/4]$ with $\int_0^1\rho(t)\dd t=1/2$. Let $n=2\lceil p\rceil$, $N\in4\mathbb N$, and $r_j=1$ for odd $j$, $r_j=2$ for even $j$. Set
\[
 t_j=N^jx_{r_j},\qquad P_0=1,\qquad P_j=\prod_{k=1}^j\rho(t_k),\qquad
 D_j=2P_j-P_{j-1},\;\text{and}\; U_N=\sum_{j=1}^n(-1)^{j-1}D_j .
\]
Since $1=P_0\ge\cdots\ge P_n\ge0$, the alternating sums of the $2P_j$ and the $P_{j-1}$ have moduli at most $2$ and $1$, respectively. Thus $|U_N|\le3$.
First expand $D_j$ in the independent variables $(t_1,\ldots,t_j)\in(\R/\Z)^j$. Since $D_j=P_{j-1}(2\rho(t_j)-1)$ and $2\int_0^1\rho(t)\dd t=1$, its Fourier coefficients vanish for $\ell_j=0$. Substituting $t_k=N^kx_{r_k}$, we obtain for each fixed nonzero coefficient
\[
 \zeta_N=\sum_{k=1}^j\ell_kN^ke_{r_k}\;\text{and}\;
 N^{-j}\zeta_N=\ell_je_{r_j}+\sum_{k=1}^{j-1}\ell_kN^{k-j}e_{r_k}
 \longrightarrow\ell_je_{r_j}\ne0 .
\]
The coefficients are absolutely summable and independent of $N$. For each frequency $\zeta_N$, Fourier inversion gives $|T_\Omega(\varphi e^{2\pi i\zeta_N\cdot x},\varphi,\ldots,\varphi)(x)|\le\|M_\Omega\|_\infty\|\widehat\varphi\|_1^m$. Dominated convergence for fixed $n$ gives, uniformly on $Q$,
\[
 T_\Omega(\varphi U_N,\varphi,\ldots,\varphi)(x)
 =\sum_{j=1}^n(-1)^{j-1}M_\Omega(\eta_{r_j})D_j(x)+o(1).
\]
Let $E_N=\{x\in Q:0\le t_j-\lfloor t_j\rfloor<1/4,\ 1\le j\le n\}$. On $E_N$ we have $D_j=1$ for $1\le j\le n$. Each restriction allows $N/4$ choices for the $(j+1)$st base-$N$ digit of $x_{r_j}$. The digit positions are distinct even when a coordinate recurs. Hence $|E_N|=4^{-n}$.

The sum on $E_N$ equals $\frac n2(M_\Omega(\eta_1)-M_\Omega(\eta_2))$. Since $\|\varphi U_N\|_{p_1}\prod_{i=2}^m\|\varphi\|_{p_i}\le3^{1+d/p}$, \eqref{eq:dist} gives
\[
 3^{1+d/p} W_T(\Omega;\vec p)\ge
 |E_N|^{1/p}\inf_{x\in E_N}|T_\Omega(\varphi U_N,\varphi,\ldots,\varphi)(x)|
 \ge 4^{-n/p}\left(\tfrac n2|M_\Omega(\eta_1)-M_\Omega(\eta_2)|-o(1)\right).
\]
Fix $p\ge1$ and hence $n=2\lceil p\rceil$, and let $N\to\infty$. Since $2p\le n\le4p$, we have $n/2\ge p$ and $4^{-n/p}\ge4^{-4}$. This proves \eqref{eq:twodirections}.

\noindent\textit{Part (ii).}
When $\rho=|\vec y|<1$, the cutoffs all equal one. On $0<\rho<1/N$, cancellation allows us to subtract $1$ from $\cos(2\pi N\rho z)$, at a cost bounded by $C\int_0^{1/N} N\dd\rho=C$ in the radial integral. For $\rho\ge1$, the support forces $\rho\le4\sqrt m$, giving a contribution of order at most $\|\Omega\|_1$. On the remaining interval,
\[
 \int_{1/N}^1\cos(2\pi N\rho z)\frac{\dd\rho}{\rho}
 =\int_1^N\cos(2\pi t z)\frac{\dd t}{t}
 =\log\min(N,1/|z|)+O(1).
\]
On $t|z|\le1$ the error in replacing the cosine by one is at most $C(t|z|)^2$. On $t|z|\ge1$ one integration by parts gives a bounded integral. This proves \eqref{eq:moment} uniformly for $N\ge2$ and $|x|\le1$.

\noindent\textit{Part (iii).}
Indeed, $\mathcal L_I\theta\coloneqq(\theta_i-\theta_{i_0})_{i\in I\setminus\{i_0\}}$ has rank $h=d(j-1)$. The maximum in \eqref{orlicz:tube} is comparable to the length of the projection of $\theta$ onto $(\ker\mathcal L_I)^\perp$. Under $\nu$ this projection has density $C_{md,h}(1-|v|^2)^{(md-h-2)/2}$ for $v\in\R^h$ with $|v|<1$, bounded above and below near zero.

Each $\|f_{i,\delta}\|_{p_i}$ is independent of $\delta$. Fix $x\in B(e_1,1/8)\subseteq\R^d$, where $e_1=(1,0,\ldots,0)$. For $0<\delta<1/8$ the support of the product in \eqref{eq:ann} satisfies
\[
 1/2<|\vec y|<8\sqrt m,\qquad
 |y_i-y_{i_0}|\le4\delta\quad(i\in I),\quad\text{and}\quad \vec y/|\vec y|\in E_I(\delta).
\]
Indeed, for $i\in I$ we have $|x|>7/8$ and $|x-y_i|<2\delta$, so $|y_i|>5/8$. Also $|y_i-y_{i_0}|<4\delta$, giving $|\theta_i-\theta_{i_0}|<8\delta<16\delta$. Thus the bounded product is supported away from the origin in a finite annulus. The integral converges absolutely, and the assumption $\Omega\ge L>0$ a.e. on $E_I(\delta)$ makes the integrand nonnegative throughout this support, up to a null set. On the smaller product of the balls $B(x,\delta)$ for $i\in I$ and $B(0,1)$ for $i\notin I$, every cutoff equals one. The kernel is at least $L(8\sqrt m)^{-md}$. Therefore
\[
 \inf_{x\in B(e_1,1/8)} T_\Omega(\vec f_\delta)(x)
 \gtrsim_{m,d} L\,\delta^{dj}\prod_{i\in I}\delta^{-da_i}
 =L\,\delta^{d(j-\sum_{i\in I}a_i)} .
\]

If $i\notin I$ and we use $\psi(4x)$ instead, the product support still lies in the same tube and in $1/2<|\vec y|<8\sqrt m$. Restrict $y_i$ to $B(x,1/4)$ for $i\notin I$ instead of $B(0,1)$. These balls have fixed positive volume. Hence \eqref{eq:tube} remains valid, completing \Lemref{lem:tests}.
\end{proof}

\subsection{\texorpdfstring{Proof of \Lemref{lem:fixedfinite}}{Proof of Lemma \ref*{lem:fixedfinite}}}\label{sec:fixedfinite}
\begin{proof}
To prove \Lemref{lem:fixedfinite}, we first reduce the finite Zygmund classes to Young functions and obtain the normalized symmetric kernel \eqref{eq:build}. If the logarithmic ratio is infinite, \LemPart{lem:tests}{ii} gives the tests on a fixed ball. Otherwise we choose the tube sequence using only the kernel class and then use \LemPart{lem:tests}{iii} for every excluded exponent vector. In both cases we verify \eqref{eq:divtests} without using the conclusions of the main theorems.
For a finite Zygmund exponent we first choose the Young function. For $1<q<\infty$, or $q=1$ with $A\ge0$, let $F(t)=t^q[\log(e+t)]^A$. For $q=1$, $A=0$ use $\Phi=F$. Otherwise, differentiation gives, as $t\to\infty$,
\[
 F''(t)\sim\begin{cases}q(q-1)t^{q-2}(\log t)^A,&q>1,\\ A t^{-1}(\log t)^{A-1},&q=1,\ A>0,\end{cases}
 \qquad \frac{tF'(t)}{F(t)}=q+\frac{At}{(e+t)\log(e+t)}.
\]
Thus $F''(t)>0$ and $tF'(t)\ge F(t)$ for all sufficiently large $t$. Choose $t_0>0$ such that both inequalities hold on $[t_0,\infty)$ and define $\Phi(t)=tF(t_0)/t_0$ on $[0,t_0]$ and $\Phi(t)=F(t)$ for $t\ge t_0$. This is a finite Young function, since $F(t_0)/t_0\le F'(t_0)$.
Choose $C_1=C_1(q,A)\ge1$ with $F\le C_1\Phi$ and $\Phi\le C_1(1+F)$. For $c\ge1$ and $t\ge0$, $F(t/c)\le c^{-q}(1+\log c)^{|A|}F(t),$ since $\log(e+t/c)\le\log(e+t)\le(1+\log c)\log(e+t/c)$. Choose $C\ge C_1$ satisfying $C_1 C^{-q}(1+\log C)^{|A|}\le1$. The scaling inequality for $F$ and the convexity of $\Phi$ give $F(t/C)\le\Phi(t)\quad\text{and}\quad \Phi(t/(2C))\le(1+F(t))/2 \quad(t\ge0).$ Integrating on the probability sphere gives
\[
 (2C)^{-1}\norm{\Omega}_{\Phi(L)}\le\norm{\Omega}_{L^q(\log L)^A}\le C\norm{\Omega}_{\Phi(L)} .
\]
For $p_2>1$, $\Phi(t)/\Psi(t)=t^{q-r}[\log(e+t)]^{A-A_*}$ for large $t$ has positive lower limit exactly in \eqref{eq:iff}. Also $B_\Phi<\infty$ gives $\Phi(t)\ge\Psi(t/B_\Phi)$ for $\Phi(t)\ge1$, hence positive lower limit by the two choices of $\Psi$ in \eqref{eq:ratio}. Conversely, positive lower limit implies $\Psi(ct)\le\Phi(t)$ for large $t$ and fixed $c>0$, so $\Phi^{-1}(u)\le c^{-1}\Psi^{-1}(u)$ for large $u$. On compact subintervals of $[1,\infty)$ the ratio is bounded by continuity and $\Psi^{-1}(1)>0$. The ratio criteria give the excluded ranges directly. If $q=1$, $A<0$, choose $\Phi(t)=t$: $\|\Omega\|_{L(\log L)^A}\le\|\Omega\|_1$, and every exponent vector is excluded in this class. In this case the logarithmic ratio for $\Phi$ is infinite. For $X=\Phi(L)$ take its defining Young function $\Phi$.

We now concentrate the kernel near an equator or near partial diagonals. To preserve every lower bound, we add nonnegative functions, average over permutations, and subtract the mean only at the end.
For $\pi\in\mathfrak S_m$, write $\pi\theta=(\theta_{\pi(1)},\ldots,\theta_{\pi(m)})$. Let $E_n=-E_n\subseteq \Sph^{md-1}$ and $u_n\ge1$ satisfy $u_n\nu(E_n)\le1$ for $n\ge1$. Set
\begin{align}
 H(\theta)&\coloneqq\sum_{n=1}^\infty 2^{-n}\Phi^{-1}(u_n)\one_{E_n}(\theta),
 &H_{\rm sym}(\theta)&\coloneqq\frac1{m!}\sum_{\pi\in\mathfrak S_m}H(\pi\theta),\notag\\
 \mu&\coloneqq\int_{\Sph^{md-1}} H(\theta)\dd\nu(\theta)=\int_{\Sph^{md-1}} H_{\rm sym}(\theta)\dd\nu(\theta),
 &\Omega&\coloneqq(H_{\rm sym}-\mu)/2 .\label{eq:build}
\end{align}
The sets $E_n$ may overlap. The coefficients satisfy $\sum_{n=1}^N2^{-n}=1-2^{-N}$, so Jensen's inequality applies pointwise to the first $N$ terms of $H$ with the remaining weight $2^{-N}$ placed at zero. Monotone convergence gives
\[
 \int_{\Sph^{md-1}}\Phi(H)\dd\nu\le\sum_{n=1}^\infty 2^{-n}u_n\nu(E_n)\le1 .
\]
Thus $H\in L^1(\Sph^{md-1})$ since $\Phi(t)\ge t\Phi(1)$ for $t\ge1$. By convexity and invariance of $\nu$,
\[
 \int_{\Sph^{md-1}}\Phi(|\Omega|)\dd\nu
 \le\tfrac12\int_{\Sph^{md-1}}\Phi(H_{\rm sym})\dd\nu+\tfrac12\Phi(\mu)
 \le\int_{\Sph^{md-1}}\Phi(H_{\rm sym})\dd\nu\le\int_{\Sph^{md-1}}\Phi(H)\dd\nu\le1 .
\]
Thus $\norm{\Omega}_{\Phi(L)}\le1$. Set $\Omega_X=C^{-1}\Omega$ for the finite Zygmund classes with the norm comparison above and $\Omega_X=\Omega$ otherwise (including $q=1$, $A<0$). Then $\norm{\Omega_X}_X\le1$, all lower bounds change by at most a fixed positive factor, and the real even mean-zero kernel is block-permutation-invariant. For $\pi\in\mathfrak S_m$, write $\pi\vec f=(f_{\pi(1)},\ldots,f_{\pi(m)})$. Since $H_{\rm sym}\ge H/m!$ and $T_{\Omega,\epsilon,R}(\pi\vec f)=T_{\Omega,\epsilon,R}(\vec f)$ by $\vec y=\pi\vec z$, it suffices to test ordered exponents as in \eqref{eq:exps}.

\noindent\textit{Forcing divergence of the logarithmic moment.}
Suppose first that $\sup_{u\ge1}\Phi^{-1}(u)\log(e+u)/u=\infty$. Write $z\coloneqq(\theta_1)_1$. Choose $u_n\to\infty$ such that
\[
 \Phi^{-1}(u_n)\frac{\log(e+u_n)}{u_n}\ge2^{2n}
 \qquad\text{and set}\qquad E_n\coloneqq\{\theta\in \Sph^{md-1}:|z|<c/u_n\},
\]
where $c$ is small enough that $u_n\nu(E_n)\le1$. Then
\[
 \int_{\Sph^{md-1}} H(\theta)\log(1/|z|)\dd\nu(\theta)
 \gtrsim\sum_{n=1}^{\infty}2^{-n}\Phi^{-1}(u_n)\frac{\log(e+u_n)}{u_n}
 =\infty .
\]
The logarithmic moment of $H_{\rm sym}$ is infinite by $H_{\rm sym}\ge H/m!$, whereas that of the constant $\mu$ is finite. Apply \LemPart{lem:tests}{ii} with $\vec f_N$ and monotone convergence separately to the two terms in \eqref{eq:moment}. The uniform error in $N,|x|\le1$ gives $\inf_{|x|\le1}|T_\Omega(\vec f_N)(x)|\to\infty$. These tests are uniformly bounded, supported in $B(0,3)$, and their norms are bounded independently of $N$ for each $\vec p$. Taking $N=N_k$ sufficiently large gives \eqref{eq:divtests} for $\Omega_X$ with (a).

\noindent\textit{Choosing the test sets before the exponents.}
Assume now that $\sup_{u\ge1}\Phi^{-1}(u)\log(e+u)/u<\infty$. For $\vec p$ satisfying \eqref{eq:exps}, let $a=(1/p_1,\ldots,1/p_m)$ and define
\[
 \zeta(a)\coloneqq\min_{2\le j\le m}\frac{j-s_j}{j-1}\;\text{and}\;
 Z_\Phi\coloneqq\left\{t\in[0,1):\sup_{u\ge1}\Phi^{-1}(u)u^{-t}=\infty\right\}.
\]
The excluded vectors in \PropPart{prop:lower}{ii} for $X=\Phi(L)$ satisfy $\zeta(a)\in Z_\Phi$: if $p_2=1$, then $\zeta(a)=0$ by $s_2=2$. If $p_2>1$ and $s\le1$, the finite logarithmic ratio implies $B_\Phi<\infty$. These exponents are admissible. If $p_2>1$ and $s>1$, then $\zeta(a)=1/r$ and $B_\Phi=\sup_{u\ge1}\Phi^{-1}(u)u^{-\zeta(a)}$. This uses only the definitions and the assumed logarithmic ratio.

Since $\Phi^{-1}$ is unbounded, $0\in Z_\Phi$. Downward closure follows from
\[
 0\le\zeta\le t<1\quad\Longrightarrow\quad
 \sup_{u\ge1}\Phi^{-1}(u)u^{-\zeta}\ge\sup_{u\ge1}\Phi^{-1}(u)u^{-t}.
\] Let $Z_0\coloneqq (Z_\Phi\cap\mathbb Q)\cup\big(\{\sup Z_\Phi\}\cap Z_\Phi\big).$ The set $Z_0$ is countable, depends only on $\Phi$, and is cofinal in $Z_\Phi$: for every $\zeta\in Z_\Phi$ there is $t\in Z_0$ with $\zeta\le t$. If $\zeta<\sup Z_\Phi$, choose $t\in\mathbb Q\cap(\zeta,\sup Z_\Phi)$ and use downward closure. If $\zeta=\sup Z_\Phi\in Z_\Phi$, take $t=\zeta$. Including this last endpoint prevents loss of an excluded exponent at the boundary.

Write $I_j=\{1,\ldots,j\}$. Enumerate $\{2,\ldots,m\}\times Z_0$ as $(j_n,t_n)$, repeating each pair infinitely often. Choose $u_n\ge2^n$ such that
\[
 \Phi^{-1}(u_n)u_n^{-t_n}\ge2^{2n},
 \quad\text{and set}\quad
 \delta_n\coloneqq(c/u_n)^{1/[d(j_n-1)]}\;\text{and}\; E_n\coloneqq E_{I_{j_n}}(\delta_n).
\]
By \eqref{orlicz:tube}, one sufficiently small $c$ gives $u_n\nu(E_n)\le1$ for every $n$. The choices of $(j_n,t_n)$, $u_n$, and $E_n$ depend only on the class through $\Phi$. Thus the kernel in \eqref{eq:build} is fixed before any excluded exponent vector is chosen.

Fix an excluded exponent vector $\vec p$ ordered as in \eqref{eq:exps}. Choose $j$ with $\zeta(a)=(j-s_j)/(j-1)$ and $t\in Z_0$ with $t\ge\zeta(a)$. Along the subsequence $(j_n,t_n)=(j,t)$ we have $2^{-n}\Phi^{-1}(u_n)\ge2^n$. For $2^n\ge2m!\mu$, the identity term in \eqref{eq:build} gives
\[
 \Omega\ge\frac12\left(\frac{2^{-n}\Phi^{-1}(u_n)}{m!}-\mu\right)
 \ge \frac{2^{-n-2}}{m!}\Phi^{-1}(u_n)
 \quad\text{a.e. on }E_{I_j}(\delta_n).
\]
Since $\delta_n^{d(j-s_j)}=c^{\zeta(a)}u_n^{-\zeta(a)}$ and $c^{\zeta(a)}\ge c$ for $0<c<1$, the smaller-support version of \LemPart{lem:tests}{iii} suffices for both unboundedness and the tests in \eqref{eq:divtests}.

On this subsequence take the tube tests $\vec h_n$ with $\psi(4x)$ for $i\notin I_j$. Their $L^{p_i}$ norms are bounded independently of $n$ and their supports lie in $B(0,1/2)$, since $\delta_n<1/8$. By \LemPart{lem:tests}{iii} and the fixed normalization of $\Omega_X$,
\[
 \inf_{z\in B(e_1,1/8)} T_{\Omega_X}(\vec h_n)(z)\gtrsim_X 2^{-n}\Phi^{-1}(u_n)u_n^{-\zeta(a)}\gtrsim_X 2^n.
\]
The uniform test norms and the fixed ball yield $W_T(\Omega_X;\vec p)=\infty$.
For $b_k\coloneqq16^k$ set $g_{i,k}(x)\coloneqq b_k^{-d/p_i}h_{i,n_k}(x/b_k+e_1)$, choosing $n_k$ successively along the infinite subsequence. Then
\[
 \|g_{i,k}\|_{p_i}=\|h_{i,n_k}\|_{p_i},\qquad \supp g_{i,k}\subseteq B(-b_ke_1,b_k/2)\quad(1\le i\le m).
\]
For $|x|\le1$ we have $|x/b_k|\le1/16<1/8$, and
\begin{align*}
 T_{\Omega_X}(\vec g_k)(x)
 &=b_k^{-d/p}T_{\Omega_X}(\vec h_{n_k})(x/b_k+e_1)\\
 &\ge c_{X,\vec p}b_k^{-d/p}2^{n_k}.
\end{align*}
With $b_k$ fixed, choose $n_k>n_{k-1}$ from the infinite subsequence so that $c_{X,\vec p}b_k^{-d/p}2^{n_k}\ge2^{(m+1)k+1}$ (where $n_0=0$). This gives condition \textup{(b)} in \eqref{eq:divtests} and completes \Lemref{lem:fixedfinite}.
\end{proof}

\subsection{\texorpdfstring{Proof of \Lemref{lem:fixedbounded}}{Proof of Lemma \ref*{lem:fixedbounded}}}\label{sec:bounded}
\begin{proof}
We construct one bounded kernel for \eqref{bd:lower} and for \eqref{eq:divtests} when $p_2=1$. Positivity on a quadrant gives the $p$-growth in \eqref{bd:p}, and positivity on thin sets of directions gives the lattice test \eqref{bd:lattice}, adapted from Honz\'ik~\Fullcite[Section~3]{Hon}, for the $p_2'$-growth and the excluded endpoint. Both sets are chosen before the exponents, and their union must leave room to subtract the mean.

\noindent\textit{Choosing the set of directions $E$.}
Write $\theta=(\theta_1,\ldots,\theta_m)$ and $\Pi_{ih}\vec y\coloneqq y_i-y_h$. Set $E_0\coloneqq\bigcup_{i=1}^m\{\theta\in \Sph^{md-1}:(\theta_i)_1(\theta_i)_2>0\}.$ Reflections in the coordinate hyperplanes preserve $\nu$, and all $2^{2m}$ sign patterns of the displayed coordinates have the same measure. Hence $\nu(\Sph^{md-1}\setminus E_0)=2^{-m}$.
For the lattice test $\Omega_0$ must also be positive when $y_i-y_h$ is nearly parallel to an integer vector. At scale $N_J$ we have $O_d(N_J^d)$ vectors and $d-1$ transverse coordinates. We make $N_J^d\eta_J^{d-1}$ summable by the following choice for $J\ge1$.
\begin{equation}\label{bd:width}
 \begin{gathered}
 N_J\coloneqq4^J\quad\text{and}\quad \eta_J\coloneqq c N_J^{-(d+1)/(d-1)},\\
 E_J\coloneqq\bigcup_{1\le i<h\le m}\ \bigcup_{\substack{z\in\Z^d\\0<|z|\le16\sqrt d\,N_J}}
 \{\theta\in \Sph^{md-1}:\dist(\Pi_{ih}\theta,\R z)<32\eta_J\}.
 \end{gathered}
\end{equation}
For each $z\ne0$ choose an orthonormal basis $u_1,\ldots,u_{d-1}$ of $z^\perp$. The linear forms $\theta\mapsto u_\alpha\cdot(\theta_i-\theta_h)/\sqrt2$ have orthonormal coefficient vectors in $\R^{md}$. Thus
\[
 \dist(\Pi_{ih}\theta,\R z)^2
 =\sum_{\alpha=1}^{d-1}|u_\alpha\cdot(\theta_i-\theta_h)|^2
\]
is twice the squared length of a rank $d-1$ orthogonal projection. The projection density used in the proof of \eqref{orlicz:tube} is bounded near zero. Consequently
$\nu(E_J)\lesssim_{m,d} N_J^d\eta_J^{d-1}=c^{d-1}4^{-J}$.
Choose $0<c<1/64$ depending only on $m,d$ with $\sum_{J=1}^{\infty}\nu(E_J)\le2^{-m-1}$. By subadditivity, the measure of the directions left outside the union is at least $2^{-m}-2^{-m-1}=2^{-m-1}$. Define
\begin{equation}\label{bd:kernel}
 E\coloneqq\bigcup_{J\ge0} E_J,\qquad
 \Omega_0\coloneqq\one_E-\nu(E),\quad\text{and}\quad
 \Omega_0|_E=1-\nu(E)\ge 2^{-m-1}.
\end{equation}
Each $E_J$ is even and invariant under permutation of the coordinate blocks. Since $\nu$ is normalized, $\int_{\Sph^{md-1}}\Omega_0\dd\nu=0$ and $\norm{\Omega_0}_\infty\le1$. The lower bound on $E$ is uniform in $J$. We keep this one kernel fixed in both tests.

\noindent\textit{The lower bound in $p$.}
Let $t=e^{-p}/8$ and $X_t\coloneqq\{x\in\R^d:-t<x_1,x_2<-t/2,\ |(x_3,\ldots,x_d)|<1/4\},$ omitting the last condition for $d=2$. Choose $0\le f_i\le1$ in $C_c^\infty(B(0,3))$ with $f_i=1$ on $B(0,2)$ for $i\ge2$. Take $0\le f_1\le1$ in $C_c^\infty(B(0,3)\cap\{z:z_1,z_2>0\})$ equal to one for $|z|\le2$ and $z_1,z_2\ge t$.
For $x\in X_t$, whenever $\prod_{i=1}^m f_i(x-y_i)\ne0$, the first two coordinates of $y_1$ are less than $-t/2$. Hence $|\vec y|\ge t/2$ and $\vec y/|\vec y|\in E_0$. The integral is absolutely convergent and nonnegative throughout its support.

Let $C\coloneqq\{\theta\in \Sph^{md-1}:(\theta_1)_1,(\theta_1)_2<-1/3\}$. For $\theta\in C$ and $e^{-p}<\rho<1$ the first two coordinates of $x-\rho\theta_1$ exceed $e^{-p}/3-t>t$, and all $|x-\rho\theta_i|<2$. Therefore
\[
 \inf_{x\in X_t}T_{\Omega_0}(\vec f)(x)
 \ge 2^{-m-1}|\Sph^{md-1}|\nu(C)\int_{e^{-p}}^1\frac{\dd\rho}{\rho}
 \gtrsim_{m,d} p .
\]
Since $|X_t|\eqsim_d t^2$, $1/p\le m$, and $\prod_{i=1}^m\|f_i\|_{p_i}\le |B(0,3)|^{1/p}$, \eqref{eq:dist} gives
\begin{equation}\label{bd:p}
 W_T(\Omega_0;\vec p)\gtrsim_{m,d}p\,t^{2/p}\gtrsim_{m,d}p .
\end{equation}

\noindent\textit{The lower bound in $p_2'$.}
Use two translated lattices to obtain a positive contribution on each of $J$ disjoint annuli. Fix $J\ge1$ and abbreviate $N\coloneqq N_J$ and $\eta\coloneqq\eta_J$. Write $Q_N\coloneqq[-N,N]^d$, let $e_1$ be the first coordinate vector, and set $\mathcal P_1\coloneqq\Z^d\cap Q_{4N}\quad\text{and}\quad \mathcal P_2\coloneqq(\Z^d+e_1/2)\cap Q_{4N}.$ Choose a nonnegative $\varphi\in C_c^\infty(B(0,1))$ with $\int_{\R^d}\varphi(z)\dd z=1$. Take $0\le\psi\le1$ smooth, supported in $Q_4$ and equal to one on $Q_3$. Define
\[
 f_i(z)\coloneqq\sum_{a\in\mathcal P_i}\eta^{-d}\varphi((z-a)/\eta)\quad(i=1,2)\;\text{and}\;
 f_i(z)\coloneqq\psi(z/N)\quad(3\le i\le m).
\]
For each $i=1,2$ the summands have disjoint supports. With $\delta_i\coloneqq1-a_i$ we obtain
\begin{equation}\label{bd:cost}
 \|f_i\|_{p_i}\lesssim_d N^{da_i}\eta^{-d\delta_i}\quad(i=1,2)\;\text{and}\;
 \prod_{i=1}^m\|f_i\|_{p_i}\lesssim_{m,d} N^{ds}\eta^{-d(\delta_1+\delta_2)} .
\end{equation}
The constants are uniform in $p_i$ since $\|\varphi\|_{p_i}\le\max(\|\varphi\|_1,\|\varphi\|_\infty)$ for our fixed bump.

We first check the sign on the full support of the product. If $x-y_1\in B(a,\eta)$ and $x-y_2\in B(b,\eta)$ with $a\in\mathcal P_1$ and $b\in\mathcal P_2$, then $z\coloneqq2(b-a)\in\Z^d\setminus\{0\},\quad |z|\le16\sqrt d\,N,\quad\text{and}\quad |\Pi_{12}\vec y-z/2|\le2\eta .$ The first coordinate of $z$ is odd. It follows that
\[
 \sqrt2\,|\vec y|\ge|\Pi_{12}\vec y|\ge1/2-2\eta\;\text{and}\;
 \dist\big(\Pi_{12}(\vec y/|\vec y|),\R z\big)\le2\eta/|\vec y|<32\eta .
\]
Thus $\vec y/|\vec y|\in E_J$, and \eqref{bd:kernel} gives $\Omega_0(\vec y/|\vec y|)\ge 2^{-m-1}$ throughout the support of the product. We may therefore restrict the integral to the regions below for a lower bound.

For $x\in Q_N$ and $j_0\le j\le J$, set $R=4^j$ and $B_R\coloneqq B(Re_1,R/4)$. Then $x-B_R\subseteq Q_{3N}$. For $j_0=j_0(d)$ sufficiently large, the ball $B(x-Re_1,R/8)$ contains at least $c_dR^d$ points of each lattice. Indeed, the unit cubes centered at those points cover $B(x-Re_1,R/8-\sqrt d)$. Each corresponding bump has its full mass in $x-B_R$. Thus for every $1\le i\le m$, $\int_{B_R} f_i(x-y_i)\dd y_i\gtrsim_d R^d .$ The products $B_R^m$ for $R=4^j$ lie in the disjoint radial intervals $(3\sqrt m\,R/4,5\sqrt m\,R/4)$. The full-support sign estimate ensures that all contributions outside these products are nonnegative. Consequently, for $J\ge j_0$ we may add the lower bounds for all these disjoint regions:
\[
 T_{\Omega_0}(\vec f)(x)\gtrsim_{m,d}
 \sum_{j=j_0}^J R^{-md}\prod_{i=1}^m\int_{B_R} f_i(x-y_i)\dd y_i
 \gtrsim_{m,d} J-j_0+1\qquad (x\in Q_N),
\]
where $R=4^j$ in each summand. Since $|Q_N|^{1/p}=(2N)^{ds}$, \eqref{eq:dist} and \eqref{bd:cost} give
\begin{equation}\label{bd:lattice}
 W_T(\Omega_0;\vec p)\gtrsim_{m,d}(J-j_0+1)\eta_J^{d(\delta_1+\delta_2)} .
\end{equation}
The gain in \eqref{bd:lattice} grows linearly in $J$, while the norm cost depends on $J(\delta_1+\delta_2)$. For $p_2=1$ both $\delta_i$ vanish. Letting $J\to\infty$ proves $W_T(\Omega_0;\vec p)=\infty$. For the tests in \eqref{eq:divtests}, use $g_i(x)=f_i(Nx)$, with $N=4^J$ and the functions in \eqref{bd:cost}. When $p_2=1$, their norms are bounded independently of $J$, and their supports lie in $[-5,5]^d$. For $x\in B(0,1)$, homogeneity and the preceding pointwise bound give $T_{\Omega_0}(\vec g)(x)=T_{\Omega_0}(\vec f)(Nx)\gtrsim_{m,d}J-j_0+1.$ Choose $J=J_k$ large enough for \eqref{eq:divtests}, proving support condition (c) and completing the case $p_2=1$.

For $p_2>1$, take $J=j_0+\lceil p_2'\rceil$. Since $0\le\delta_1\le\delta_2=1/p_2'$, we have
\[
 J(\delta_1+\delta_2)\le2(j_0+2)\quad\text{and}\quad
 \eta_J^{d(\delta_1+\delta_2)}
 =c^{d(\delta_1+\delta_2)}4^{-Jd(d+1)(\delta_1+\delta_2)/(d-1)}
 \gtrsim_{m,d}1 .
\]
Consequently \eqref{bd:lattice} gives $W_T(\Omega_0;\vec p)\gtrsim_{m,d} p_2'$. Combining the two tests, we have $W_T(\Omega_0;\vec p)\gtrsim_{m,d}\max(p,p_2')\ge (p+p_2')/2 .$ This is \eqref{bd:lower}, completing \Lemref{lem:fixedbounded}.
\end{proof}

\subsection{\texorpdfstring{Proof of \Lemref{lem:divassembly}}{Proof of Lemma \ref*{lem:divassembly}}}\label{sec:divergence}
\begin{proof}
Given the fixed kernel and tests in \eqref{eq:divtests}, we first choose a subsequence of the prescribed truncations and translate the tests to cover every point infinitely often. The three support conditions ensure absolute integrability of the randomized sums. The coefficient identity \eqref{eq:signextract} then gives a uniform conditional probability bound, and a cylinder-event argument and Tonelli's theorem yield divergence for one tuple on a full-measure set.
\noindent\textit{Choosing truncations from the prescribed sequence.}
Set $B=B(0,1)$ and $U_n=T_{\Omega,\epsilon_n,R_n}$. Fix $k$ and choose $M_k$ such that $\supp g_{i,k}\subseteq B(0,M_k)$ for every $i$. If $R_n>\sqrt m(1+M_k)$, the ball of radius $R_n$ contains the entire support of the integrand for $x\in B$. Subtracting $\prod_{i=1}^m g_{i,k}(x)$ on $|\vec y|<\epsilon_n$ as in the proof of \eqref{eq:pv} gives
\[
 \sup_{x\in B}|U_n(\vec g_k)(x)-T_\Omega(\vec g_k)(x)|
 \le C_{\vec g_k,m,d}\|\Omega\|_1\epsilon_n\longrightarrow0 .
\]
For each fixed $k$, the convergence just proved is uniform on $B$. Choose $\ell_0=0$ and successively indices $\ell_k>\ell_{k-1}$ such that $\sup_{x\in B}|U_{\ell_k}(\vec g_k)(x)-T_\Omega(\vec g_k)(x)|\le2^{(m+1)k}.$ By \eqref{eq:divtests}, $\inf_{x\in B}|U_{\ell_k}(\vec g_k)(x)|\ge 2^{(m+1)k}.$ 

\noindent\textit{Covering each point infinitely often.}
Choose $a_k\in\mathbb Q^d$ with $|a_k|\le k$, repeating each rational vector infinitely often. Thus, with $B_k\coloneqq B(a_k,1)$,
$\R^d=\bigcap_{N=1}^{\infty}\bigcup_{k\ge N} B_k$. Replacing $g_{i,k}$ by $g_{i,k}(\,\cdot-a_k)$ preserves its norm and transfers the lower bound for $U_{\ell_k}$ to $B_k$ by translation invariance.

\noindent\textit{Combining the tests by random signs.}
On $\mathcal E\coloneqq\{-1,1\}^{\{1,\ldots,m\}\times\mathbb N}$ with the uniform product probability measure $\mathbb P$, let $\varepsilon_{i,k}$ denote the coordinate Rademacher signs. Set
\[
 f_i^\varepsilon\coloneqq\sum_{k=1}^{\infty}2^{-k}\varepsilon_{i,k}g_{i,k}
 \qquad\text{and}\qquad
 \norm{f_i^\varepsilon}_{p_i}\le\sup_{k\ge1}\norm{g_{i,k}}_{p_i}.
\]
The norm bounds follow from the triangle inequality since $p_i\ge1$ and $\sum_{k=1}^{\infty}2^{-k}=1$. In (a) the sums converge uniformly by the uniform $L^\infty$ bound, and in (b) they are locally finite since translated supports have distance at least $16^k/2-k$ from zero. Thus the functions are locally bounded, and the finite annular integrals converge absolutely for every $x$ and all signs by local integrability of the kernel off zero.

In (c), H\"older's inequality on $a_k+[-5,5]^d$ gives $\sup_k\|g_{i,k}\|_1<\infty$. Hence $G_i\coloneqq\sum_{k=1}^{\infty}2^{-k}|g_{i,k}|\in L^1(\R^d)$. Set $f_i^\varepsilon=0$ on the null set $\{G_i=\infty\}$. For each $x$ its pullback $\{\vec y:x-y_i\in\{G_i=\infty\}\}$ is null in $\R^{md}$, so these values do not affect annular integrals or their expansion. For all signs and partial sums the absolute integral on $1/L<|\vec y|<L$ is at most
\[
 L^{md}\|\Omega\|_\infty \int_{\R^{md}}\prod_{i=1}^m G_i(x-y_i)\dd\vec y
 = L^{md}\|\Omega\|_\infty\prod_{i=1}^m\|G_i\|_1 .
\]
Any finite annulus lies in $1/L<|\vec y|<L$ for some $L>1$. This proves absolute convergence. In all three cases dominated convergence of the finite sums gives joint measurability in $x$ and the signs.

Fix $x\in B_k$ and all signs with index other than $k$. Write $f_i^\varepsilon=2^{-k}\varepsilon_{i,k}g_{i,k}+F_{i,k}$, where $F_{i,k}$ is independent of the remaining signs. Absolute integrability justifies expanding into $2^m$ terms. With $\mathbb E_k$ the average over these $2^m$ sign choices, multilinearity and $\mathbb E_k\varepsilon_{i,k}=0$ give
\begin{equation}\label{eq:signextract}
 \mathbb E_k\!\left[\left(\prod_{i=1}^m\varepsilon_{i,k}\right)
 U_{\ell_k}(\vec f^\varepsilon)(x)\right]
 =2^{-mk}U_{\ell_k}(\vec g_k)(x).
\end{equation}
Indeed, for $I\subseteq\{1,\ldots,m\}$ the signed coefficient has average
\[
 2^{-k|I|}\mathbb E_k\!\left[\prod_{i=1}^m\varepsilon_{i,k}\prod_{i\in I}\varepsilon_{i,k}\right]
 =2^{-k|I|}\prod_{i\notin I}\mathbb E_k\varepsilon_{i,k}
 =\begin{cases}2^{-mk},&I=\{1,\ldots,m\},\\0,&I\subsetneq\{1,\ldots,m\}.\end{cases}
\] For $x\in B_k$, \eqref{eq:signextract} gives
\[
 \max_{\varepsilon_{1,k},\ldots,\varepsilon_{m,k}\in\{-1,1\}}|U_{\ell_k}(\vec f^\varepsilon)(x)|
 \ge2^{-mk}|U_{\ell_k}(\vec g_k)(x)|\ge2^k.
\]
Set $E_k(x)\coloneqq\{\varepsilon:|U_{\ell_k}(\vec f^\varepsilon)(x)|\ge2^k\}$ and let $\mathcal F_k$ be the $\sigma$-algebra generated by the signs with indices $\ell\ne k$. The preceding maximum gives
$\mathbb P(E_k(x)\mid\mathcal F_k)\ge2^{-m}\quad(x\in B_k)$.
The following argument uses this conditional lower bound with all other signs fixed.

\noindent\textit{Almost sure divergence.}
Fix $x\in\R^d$. Let $C$ be a cylinder event depending on finitely many signs. Since $x\in B_k$ for infinitely many $k$, for each $N$ choose such a $k\ge N$ for which none of the signs $\varepsilon_{i,k}$, $1\le i\le m$, occurs in the definition of $C$. Then $C\in\mathcal F_k$ and
\[
 \mathbb P\left(C\cap\bigcup_{j\ge N}E_j(x)\right) \ge\mathbb P(C\cap E_k(x)) =\int_C\mathbb P(E_k(x)\mid\mathcal F_k)\dd\mathbb P \ge2^{-m}\mathbb P(C).
\]
Set $A_x\coloneqq\bigcap_{N=1}^\infty\bigcup_{k\ge N}E_k(x)$. The sets in the intersection decrease with $N$. Thus, for every event $C$ in the algebra of finite-coordinate events,
\[
 \mathbb P(C\cap A_x)=\lim_{N\to\infty}\mathbb P\Big(C\cap\bigcup_{k\ge N}E_k(x)\Big)\ge2^{-m}\mathbb P(C).
\]
The class of events $C$ satisfying the inequality is closed under increasing unions and decreasing intersections, by continuity of probability. It contains the algebra of finite-coordinate events. The monotone class theorem extends the inequality to every event in the product $\sigma$-algebra. Taking $C=A_x^c$ and applying Tonelli's theorem gives
\begin{align*}
 0=\mathbb P(A_x\cap A_x^c)&\ge2^{-m}\mathbb P(A_x^c),\\
 0=\int_{\R^d}\mathbb P(A_x^c)\dd x
 &=\int_{\mathcal E}\big|\{x\in\R^d:\varepsilon\notin A_x\}\big|\dd\mathbb P(\varepsilon).
\end{align*}
Hence for almost every choice of signs the truncations diverge in the asserted sense for a.e. $x\in\R^d$.

Under condition (a), the translated $k$th summand is zero unless $|z|\le k+3$. Thus the uniform $L^\infty$ bound and $\sum_{k\ge\max(1,\lceil|z|-3\rceil)}2^{-k}\lesssim2^{-|z|}$ give $|f_i^\varepsilon(z)|\lesssim2^{-|z|}$. Since some $|y_i|\ge|\vec y|/\sqrt m$, the product is bounded by $C_x2^{-|\vec y|/\sqrt m}$. Hence the absolute outer integral for any $R\ge1$ is bounded by
\[
 C_x|\Sph^{md-1}|\|\Omega\|_1\int_R^\infty 2^{-\rho/\sqrt m}\frac{\dd\rho}{\rho}<\infty .
\] Under condition (c), for every $R\ge1$,
\[
 \int_{|\vec y|>R}|K_\Omega(\vec y)|\prod_{i=1}^m|f_i^\varepsilon(x-y_i)|\dd\vec y
 \le R^{-md}\|\Omega\|_\infty\prod_{i=1}^m\|G_i\|_1.
\]
In (b), local finiteness yields $r_x>0$ with all $f_i^\varepsilon$ smooth near $x$. For $0<u<v<r_x$, subtract the product at $x$ by \eqref{eq:kernel}, as in \eqref{eq:pv}. The annular integral is bounded by $C_{x,\varepsilon}\|\Omega\|_1(v-u)$. Thus the inner limit exists for every fixed outer radius. Replacing $\epsilon_n$ by a fixed $0<r<r_x$ changes the unbounded sequence by bounded terms for large $n$. Divergence in (b) is therefore at infinity. This proves \Lemref{lem:divassembly}.
\end{proof}

The tests in \Lemref{lem:tests}, the two fixed-kernel constructions and the assembly in \Lemref{lem:divassembly} give the lower bounds and divergence in \Subsecref{sec:lowerproof}. Together with \Propref{prop:upper} for the matching bounded-kernel upper bound, they complete \Propref{prop:lower}.

\endgroup
\Needspace{4\baselineskip}
\medskip
\noindent{\bf Funding }
Not applicable.
\medskip

\noindent{\bf Data Availability} This manuscript has no associated data.

\medskip
\noindent{\bf\Large Declarations}\par
\nopagebreak[4]

\noindent\textbf{Conflicts of Interest}\space The author declares no conflicts of interest.

\medskip
\noindent\textbf{AI Use}\par
\noindent\textit{Research questions.} Drawing on years of research in multilinear harmonic analysis and the theory of rough kernels, the author formulated the research objectives and developed the historical account and motivation in \Secref{sec:intro}. Starting from the result for $p_1=1<p_2$ on $\R$ in~\Fullcite[Theorem~1.8]{CenA}, the author pursued Honz\'ik's question~\Fullcite[Section~5]{Hon} in $\R^d$ for $d\ge2$. Within the Zygmund scale, the author asked when bounds for individual kernels imply the uniform estimate \eqref{eq:weak}, whether the same conditions characterize almost everywhere convergence, and how the best constants depend on the exponents.

\smallskip
\noindent\textit{Assistance with the proofs.} The author used OpenAI's ChatGPT and Codex to develop and draft parts of the arguments. In \Secref{sec:upper}, the tools helped derive the convex decomposition \eqref{eq:convex} and justify the passage to the limit in \eqref{eq:limits} as the two radii vary independently. They suggested the symmetric tests for \eqref{eq:two} and the permutation average in \eqref{eq:build}. They also proposed and drafted the divergence argument in \Secref{sec:lower}, including the translated tests and the average over signs in \eqref{eq:signextract}.

\smallskip
\noindent\textit{Calculations and exposition.} ChatGPT and Codex helped the author check the lower bounds in \eqref{eq:joint} and the frequency estimates \eqref{dil:segments} and \eqref{dil:square} in \Subsecref{sec:dilation}. In \Secref{sec:bad}, they helped distinguish complete annuli from those cut by a truncation radius and derive \eqref{bad:ordered} from \eqref{bad:sign}. In \Secref{sec:good}, they helped check the interpolation exponents in \eqref{good:high} and the choice of dual functions $h_I$. The author also used these tools to check the references and the exponents in \hyperref[tab:scope]{Table~\ref*{tab:scope}} and to revise the exposition. Codex helped identify the result proved in each argument and separate auxiliary estimates from the proofs they support. ChatGPT also assisted with the revision of the proof structure, the local restatement of notation, and checks of the intermediate arguments and exposition.

\smallskip
\noindent\textit{Author responsibility.} The author takes full responsibility for the manuscript, including the verification of all mathematical statements and proofs.



\begin{thebibliography}{99}
\raggedright
\urlstyle{tt}
\bibitem{BO}
Ba\~nuelos, R., Os\k{e}kowski, A.: Martingales and sharp bounds for Fourier multipliers. Ann. Acad. Sci. Fenn. Math. \textbf{37}, 251--263 (2012). \doi{10.5186/aasfm.2012.3710}.

\bibitem{BSh}
Bennett, C., Sharpley, R.: Interpolation of Operators. Pure and Applied Mathematics, vol.~129. Academic Press, Boston (1988).

\bibitem{BS}
Bhojak, A., Shrivastava, S.: An alternate approach to bilinear rough singular integrals. Ann. Sc. Norm. Super. Pisa Cl. Sci. (in press). \href{https://arxiv.org/abs/2508.19181v4}{arXiv:2508.19181v4} (2026).

\bibitem{BH}
Buri\'ankov\'a, E., Honz\'ik, P.: Rough maximal bilinear singular integrals. Collect. Math. \textbf{70}, 431--446 (2019). \doi{10.1007/s13348-019-00239-4}.

\bibitem{CZ}
Calder\'on, A.P., Zygmund, A.: On singular integrals. Amer. J. Math. \textbf{78}, 289--309 (1956). \doi{10.2307/2372517}.

\bibitem{CenA}
Cen, X.: Sharp logarithmic bounds and endpoint estimates for multilinear rough singular integral operators. Preprint (2026). \href{https://arxiv.org/abs/2612.01785v1}{arXiv:2612.01785v1}.

\bibitem{CRF}
Christ, M., Rubio de Francia, J.L.: Weak type $(1,1)$ bounds for rough operators, II. Invent. Math. \textbf{93}, 225--237 (1988). \doi{10.1007/BF01393693}.

\bibitem{CM}
Coifman, R.R., Meyer, Y.: On commutators of singular integrals and bilinear singular integrals. Trans. Amer. Math. Soc. \textbf{212}, 315--331 (1975). \doi{10.1090/S0002-9947-1975-0380244-8}.

\bibitem{DX}
Dan, B., Xue, Q.: Endpoint criteria for one-dimensional bilinear rough singular integrals. Preprint (2026). \href{https://arxiv.org/abs/2607.17207v1}{arXiv:2607.17207v1}.

\bibitem{DGHST}
Diestel, G., Grafakos, L., Honz\'ik, P., Si, Z., Terwilleger, E.: Method of rotations for bilinear singular integrals. Commun. Math. Anal., Conf. \textbf{3}, 99--107 (2011).

\bibitem{DPS}
Dosidis, G., Park, B.J., Slav\'ikov\'a, L.: Bilinear rough singular integrals near the critical integrability via sharp Fourier multiplier criteria. Trans. Amer. Math. Soc. (2026). \doi{10.1090/tran/9741}.

\bibitem{DS}
Dosidis, G., Slav\'ikov\'a, L.: Multilinear singular integrals with homogeneous kernels near $L^1$. Math. Ann. \textbf{389}, 2259--2271 (2024). \doi{10.1007/s00208-023-02691-x}. Author version: \href{https://arxiv.org/abs/2212.00487v2}{arXiv:2212.00487v2}.

\bibitem{Fef}
Fefferman, C.: Inequalities for strongly singular convolution operators. Acta Math. \textbf{124}, 9--36 (1970). \doi{10.1007/BF02394567}.

\bibitem{GG}
Gao, X., Grafakos, L.: A.e. convergence versus boundedness. Collect. Math. (2026). \doi{10.1007/s13348-026-00531-0}.

\bibitem{GMSS}
Geiss, S., Montgomery-Smith, S., Saksman, E.: On singular integral and martingale transforms. Trans. Amer. Math. Soc. \textbf{362}, 553--575 (2010). \doi{10.1090/S0002-9947-09-04953-8}.

\bibitem{GHH}
Grafakos, L., He, D., Honz\'ik, P.: Rough bilinear singular integrals. Adv. Math. \textbf{326}, 54--78 (2018). \doi{10.1016/j.aim.2017.12.013}.

\bibitem{GHPInitial}
Grafakos, L., He, D., Honz\'ik, P., Park, B.J.: Initial $L^2\times\cdots\times L^2$ bounds for multilinear operators. Trans. Amer. Math. Soc. \textbf{376}, 3445--3472 (2023). \doi{10.1090/tran/8877}.

\bibitem{GHHP}
Grafakos, L., He, D., Honz\'ik, P., Park, B.J.: Multilinear rough singular integral operators. J. Lond. Math. Soc. (2) \textbf{109}, e12867 (2024). \doi{10.1112/jlms.12867}.

\bibitem{GHHPConv}
Grafakos, L., He, D., Honz\'ik, P., Park, B.J.: On pointwise a.e. convergence of multilinear operators. Canad. J. Math. \textbf{76}, 1005--1032 (2024). \doi{10.4153/S0008414X23000305}.

\bibitem{GHSFail}
Grafakos, L., He, D., Slav\'ikov\'a, L.: Failure of the H\"ormander kernel condition for multilinear Calder\'on--Zygmund operators. C. R. Math. Acad. Sci. Paris \textbf{357}, 382--388 (2019). \doi{10.1016/j.crma.2019.04.002}.

\bibitem{GHSl}
Grafakos, L., He, D., Slav\'ikov\'a, L.: $L^2\times L^2\to L^1$ boundedness criteria. Math. Ann. \textbf{376}, 431--455 (2020). \doi{10.1007/s00208-018-1794-5}.

\bibitem{GL}
Grafakos, L., Li, X.: Uniform bounds for the bilinear Hilbert transforms, I. Ann. of Math. (2) \textbf{159}, 889--933 (2004). \doi{10.4007/annals.2004.159.889}.

\bibitem{Madison}
Grafakos, L., Oliveira e Silva, D., Pramanik, M., Seeger, A., Stovall, B.: Some problems in harmonic analysis. Preprint (2017). \href{https://arxiv.org/abs/1701.06637v1}{arXiv:1701.06637v1}.

\bibitem{GT}
Grafakos, L., Torres, R.H.: Multilinear Calder\'on--Zygmund theory. Adv. Math. \textbf{165}, 124--164 (2002). \doi{10.1006/aima.2001.2028}.

\bibitem{Haar}
Haar, A.: The interplay of shifted square and maximal function estimates in the context of multilinear Fourier multipliers. Preprint (2025). \href{https://arxiv.org/abs/2512.01599v1}{arXiv:2512.01599v1}.

\bibitem{HP}
He, D., Park, B.J.: Improved estimates for bilinear rough singular integrals. Math. Ann. \textbf{386}, 1951--1978 (2023). \doi{10.1007/s00208-022-02444-2}.

\bibitem{Hon}
Honz\'ik, P.: Multilinear rough singular integral operators may not be of the weak type at the endpoint. Preprint (2026). \href{https://arxiv.org/pdf/2610.10856v2}{arXiv:2610.10856v2}.

\bibitem{Lai}
Lai, X.: Weak $(1,1)$ estimate for maximal truncated rough singular integral operator. Preprint (2025). \href{https://arxiv.org/abs/2508.17737v3}{arXiv:2508.17737v3}.

\bibitem{LZ}
Lu, G., Zhang, P.: Multilinear Calder\'on--Zygmund operators with kernels of Dini's type and applications. Nonlinear Anal. \textbf{107}, 92--117 (2014). \doi{10.1016/j.na.2014.05.005}.

\bibitem{MTT}
Muscalu, C., Tao, T., Thiele, C.: Uniform estimates on multi-linear operators with modulation symmetry. J. Anal. Math. \textbf{88}, 255--309 (2002). \doi{10.1007/BF02786579}.

\bibitem{P}
Park, B.J.: Multilinear estimates for maximal rough singular integrals. Ann. Sc. Norm. Super. Pisa Cl. Sci. (2025). \doi{10.2422/2036-2145.202409_020}.

\bibitem{S}
Seeger, A.: Singular integral operators with rough convolution kernels. J. Amer. Math. Soc. \textbf{9}, 95--105 (1996). \doi{10.1090/S0894-0347-96-00185-3}.

\bibitem{SeegerPV}
Seeger, A.: A weak type bound for a singular integral. Rev. Mat. Iberoam. \textbf{30}, 961--978 (2014). \doi{10.4171/RMI/803}.

\bibitem{Stein}
Stein, E.M.: On limits of sequences of operators. Ann. of Math. (2) \textbf{74}, 140--170 (1961). \doi{10.2307/1970308}.

\bibitem{Tao}
Tao, T.: The weak-type $(1,1)$ of $L\log L$ homogeneous convolution operator. Indiana Univ. Math. J. \textbf{48}, 1547--1584 (1999). \doi{10.1512/iumj.1999.48.1784}.

\bibitem{WXD}
Wang, Z., Xue, Q., Duan, X.: Weighted estimates for maximal bilinear rough singular integrals via sparse dominations. Collect. Math. \textbf{73}, 55--73 (2022). \doi{10.1007/s13348-020-00307-0}.

\end{thebibliography}
\end{document}